\documentclass[11pt]{amsart}
\usepackage[margin=1in]{geometry}
\usepackage[T1]{fontenc}
\usepackage{amsmath,amssymb,amsthm,mathtools,booktabs,graphicx}
\usepackage[expansion=false]{microtype}
\usepackage{xcolor,tikz,mdframed,etoolbox,needspace}
\usetikzlibrary{arrows.meta}
\definecolor{navigationred}{RGB}{135,42,48}
\definecolor{citationblue}{RGB}{25,69,133}
\usepackage[colorlinks=true,linktoc=page,linkcolor=navigationred,
 citecolor=citationblue,urlcolor=citationblue,bookmarksnumbered=true,bookmarksdepth=2]{hyperref}
\usepackage{bookmark}
\newmdenv[nobreak=true,backgroundcolor=black!4,linecolor=black!50,linewidth=.4pt,
 innerleftmargin=8pt,innerrightmargin=8pt,innertopmargin=2pt,
 innerbottommargin=2pt,skipabove=9pt,skipbelow=9pt]{mainresult}
\makeatletter

\renewcommand{\@captionheadfont}{\small\bfseries}
\patchcmd{\@makecaption}{.\@captionfont}{\@captionfont}{}{\PackageError{main}{Caption format changed}{}}
\def\l@section{\@tocline{1}{2.5pt}{1pc}{}{\normalfont}}
\def\l@part{\@tocline{-1}{8pt}{0pt}{}{\bfseries}}
\def\l@subsection{\@tocline{2}{0pt}{2.8pc}{3pc}{}}
\makeatother
\apptocmd{\thebibliography}{\small\raggedright\interlinepenalty=10000\setlength{\itemsep}{1.6pt}}{}{}
\allowdisplaybreaks[2]
\newtheorem{theorem}{Theorem}[section]
\newtheorem{proposition}[theorem]{Proposition}
\newtheorem{lemma}[theorem]{Lemma}
\newtheorem*{patchlemma}{Lemma}
\newtheorem{corollary}[theorem]{Corollary}
\theoremstyle{remark}
\newcommand{\R}{\mathbb R}
\newcommand{\E}{\mathbb E}
\newcommand{\dd}{\,\mathrm d}
\newcommand{\supp}{\operatorname{supp}}
\newcommand{\Var}{\operatorname{Var}}

\title[Wall pressure in Riesz gases]{Wall pressure and confinement transitions in Riesz gases}
\makeatletter
\renewcommand{\@setauthors}{%
  \begingroup
  \centering
  \vskip 12pt
  \author@andify\authors
  {\normalsize\scshape\authors\par}
  \vskip 6pt
  \footnotesize
  \def\author##1{\vskip 3pt}%
  \def\address##1##2{\textsuperscript{##1}\,##2\par}%
  \def\email##1##2{\href{mailto:##2}{\texttt{##2}}\par}%
  \addresses
  \vskip 4pt
  \textit{Both authors contributed equally to this work and share first authorship.}\par
  \endgroup
  \global\let\addresses\@empty}
\makeatother
\author[Yu Li]{Yu Li\textsuperscript{1}}
\address[1]{Key Laboratory of Quantum Theory and Applications of MoE, Lanzhou Center for Theoretical Physics, and Key Laboratory of Theoretical Physics of Gansu Province, Lanzhou University, Lanzhou, 730000, Gansu, China}
\email{bosonization@163.com}
\author[Qihang Wang]{Qihang Wang\textsuperscript{2}}
\address[2]{School of Mathematical Sciences, Peking University, Beijing 100871, China}
\email{2501110049@stu.pku.edu.cn}
\hypersetup{pdftitle={Wall pressure and confinement transitions in Riesz gases},pdfauthor={Yu Li and Qihang Wang},pdfsubject={Riesz equilibrium measures with a half-space constraint},pdfkeywords={Riesz gases, wall pressure, equilibrium measures, phase transitions, free boundaries}}
\begin{document}
\begin{abstract}
We study a harmonically confined Riesz gas in dimension $d\ge2$ with pair potential $r^{-s}/s$ for $-2<s<d$ ($s\ne0$) and $-\log r$ at $s=0$. Wall pressure is defined as the first variation of the minimum energy under local normal perturbations of a flat hard wall, and its integral equals the total normal force. For $s\le d-2$, the pressure is supported on the wall component of the equilibrium measure. For $d-2<s<d$, the wall carries zero mass, and the pressure density is quadratic in the amplitude of a singular boundary layer whose prefactor converges to the Maxwell coefficient as $s\downarrow d-2$.

When the free equilibrium measure fills a ball ($d-4<s<d$), the leading energy increase at first contact is a sum of independent contributions from normal columns. Advancing the wall by a distance $w$ requires work of order $w^{(d+5)/2}$, and in rescaled tangential coordinates $Y=y/\sqrt w$ the normalized pressure converges to a probability measure with density proportional to $(1-|Y|^2/2)_+^2$. For $d-5<s<d-4$, the free equilibrium measure is supported on a sphere and the limiting pressure fills a disk. At $s=d-5$, the limiting pressure concentrates on a sphere strictly inside that disk, although the work exponent remains $(d+3)/2$.

For $-2<s<d-2$, a maximization along the normal axis determines the threshold for complete confinement to the wall, even when off-axis points are favored at small heights. As the wall approaches this threshold from below, the remaining interior mass concentrates at a single point at positive distance from the wall. In terms of the distance $\delta$ to the threshold, the energy deficit relative to complete confinement is of order $\delta^2$, $\delta^2/\log(1/\delta)$, or $\delta^{2+s/2}$ according to whether $s<0$, $s=0$, or $s>0$.
\end{abstract}
\maketitle
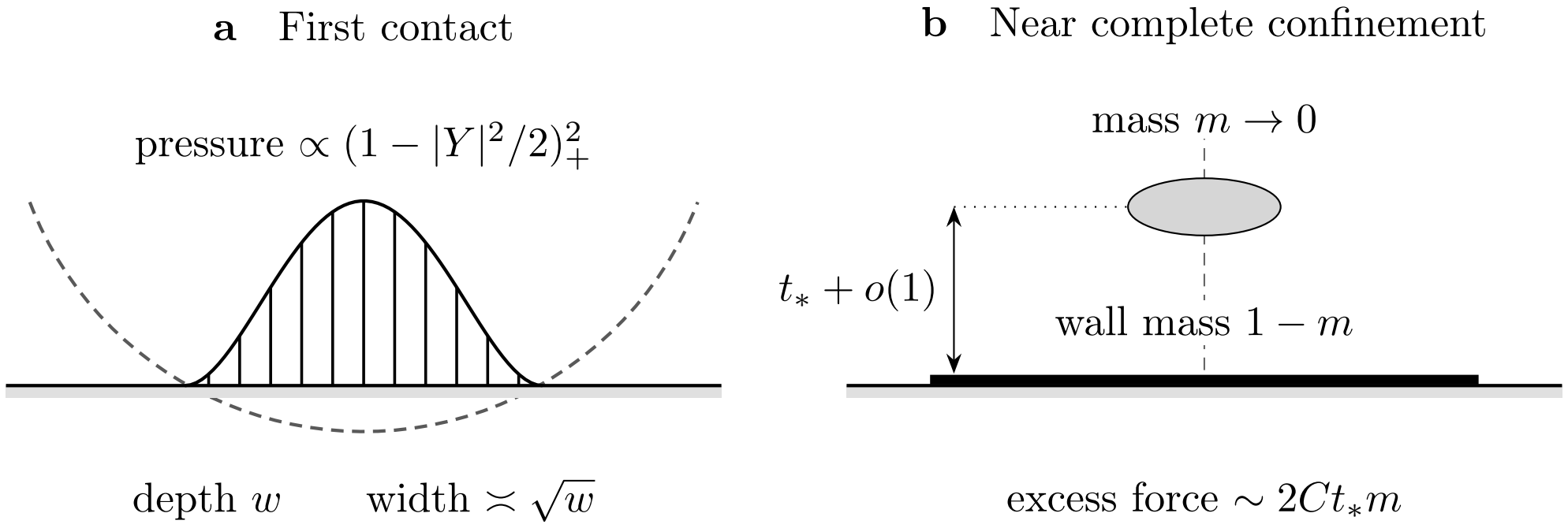
\begin{figure}[h!]
\centering
\begin{tikzpicture}[x=1cm,y=1cm,>=Stealth,font=\small]
 \begin{scope}
 \node at (0,3.02) {\textbf{a}\quad First contact};
 \draw[black!65,densely dashed,thick] (-2.8,1.54) arc[start angle=201,end angle=339,radius=3];
 \fill[black!12](-3,-.10) rectangle (3,0);
 \draw[thick](-3,0)--(3,0);
 \foreach \x in {-1.3,-1.04,-.78,-.52,-.26,0,.26,.52,.78,1.04,1.3}{
  \pgfmathsetmacro{\ht}{1.55*(1-(\x/1.5)^2)^2}
  \draw[line width=.68pt] (\x,0)--(\x,\ht);}
 \draw[thick,domain=-1.50:1.50,samples=64] plot(\x,{1.55*(1-(\x/1.50)^2)^2});
 \node[fill=white,inner sep=1pt] at (0,2.01) {pressure $\propto (1-|Y|^2/2)_+^2$};
 \node at (0,-.96) {depth $w$\qquad width $\asymp\sqrt w$};
 \end{scope}
 \begin{scope}[xshift=7.05cm]
 \node at (0,3.02) {\textbf{b}\quad Near complete confinement};
 \fill[black!12](-3,-.10) rectangle (3,0);
 \draw[thick](-3,0)--(3,0);
 \draw[line width=2.3pt](-2.3,.05)--(2.3,.05);
 \draw[densely dashed,black!60](0,.13)--(0,2.2);
 \draw[dotted](-2.1,1.50)--(-.63,1.50);
 \draw[<->](-2.1,.10)--node[midway,left] {$t_*+o(1)$}(-2.1,1.50);
 \filldraw[fill=black!16,draw=black] (0,1.50) ellipse (.64 and .24);
 \node[fill=white,inner sep=1.5pt] at (0,2.24) {mass $m\to0$};
 \node[fill=white,inner sep=1.5pt] at (0,.53) {wall mass $1-m$};
 \node at (0,-.96) {excess force $\sim 2Ct_*m$};
 \end{scope}
\end{tikzpicture}
\caption{Compression by a flat wall for $d-4<s<d-2$ (schematic). \textbf{a}~The dashed curve marks the unperturbed free boundary, and the vertical bars depict the limiting pressure density in the rescaled tangential coordinate $Y=y/\sqrt w$, with the free radius normalized to $1$. \textbf{b}~The interior mass tends to zero while its mean height above the wall tends to $t_*>0$.}\label{fig:release}
\end{figure}

\clearpage
\setcounter{tocdepth}{1}
\tableofcontents
\bigskip
\begin{center}
\small
\textsc{Units and observables}\par\smallskip
\begin{tabular}{@{}lll@{}}
\toprule
& First contact & Complete confinement\\
\midrule
Unit of length & Free radius & Radius of the gas on the wall\\
Distance to transition & $w=1+a$ & $\delta=A-a$\\
Force of interest & $\mathsf e'(w)$ & $e'(a)-2Ca$\\
Main result & Theorem~\ref{thm:cap} & Theorems~\ref{thm:main} and~\ref{thm:detachment}\\
\bottomrule
\end{tabular}
\end{center}
\clearpage
\section{Introduction}

We investigate what the force exerted on a hard wall reveals about a gas of repelling particles. Consider a flat hard wall advancing through a gas confined by a quadratic trap (Fig.~\ref{fig:release}). At first contact, the wall truncates a shallow cap from the free equilibrium measure, and we determine how the resulting force grows and how it is distributed along the wall. In the opposite regime of strong compression, sufficiently long-range repulsion allows the entire gas to be confined to the wall. Just below this transition, we examine whether a force measurement can locate the remaining interior particles or determine their mass.

We study the continuum equilibrium problem in dimension $d\ge2$ with confining potential $C|X|^2$ and half-space constraint $X_d\ge a$. The pair potential is $r^{-s}/s$ for $-2<s<d$ ($s\ne0$) and $-\log r$ at $s=0$, with each unordered pair counted twice. Denote the minimum energy by $e(a)$. Perturbing the wall locally to the graph $X_d=a+h f(y)$, where $f\in C_c^\infty(\R^{d-1})$, defines a pressure measure $\Pi_a$ via the first variation in $h$. Its total mass equals the normal force $e'(a)$, while its spatial distribution can distinguish transitions that share the same force exponent.

The half-space constraint corresponds to the event $\min_{1\le i\le N} X_{i,d}\ge a$ in the underlying particle system. Whenever the free and constrained log partition functions, divided by the large-deviation speed, converge to the respective negative minimum energies, the ratio of the constrained to the free partition function yields the rate $e(a)-e(-R_{\rm free})$. Here we work directly with the continuum problem; for the macroscopic large-deviation principle, see Chafa\"i, Gozlan, and Zitt \cite[Theorems~1.1 and~1.2]{CGZ}.\footnote{For works with a linked preprint in the bibliography, numbered results refer to that version.} For general background, see Lebl\'e and Serfaty \cite{LebleSerfaty}, Lewin \cite{Lewin}, and Serfaty \cite[Chapters~2 and~3]{SerfatyBook}.

\subsection{Force transmission at the wall}

At positive temperature, the contact theorem for a Coulomb fluid next to a charged plane without image forces expresses the bulk pressure as a thermal contact term minus a quadratic electrostatic stress \cite[Eq.~(3.33)]{Martin}. Our continuum equilibrium has no kinetic term. For $s\le d-2$, every active wall carries a positive mass component $\mu_a^{\rm w}$ that sustains the normal force. At the Coulomb exponent $s=d-2$, the pressure density contains the Maxwell term $|\mathbb S^{d-1}|\sigma_a(y)^2$ together with a reaction term determined by the interior normal derivative. For $d-2<s<d$, by contrast, the wall carries zero mass, raising the question of how force is transmitted to the boundary.

Theorem~\ref{thm:phases} identifies a singular boundary layer as the mechanism responsible for this force. Set $p=(d-s)/2\in(0,1)$. The mass within distance $h$ of the wall, projected onto the wall and divided by $h^{1-p}$, converges weakly to $q_a(y)\dd y$, and the rescaled normal profile is proportional to $t^{-p}$. Pairwise interactions across this layer produce the pressure density $\gamma\Gamma(2-p)^2 q_a(y)^2$, whose prefactor converges smoothly to $|\mathbb S^{d-1}|$ as $p\uparrow1$.

This change in the force-transmission mechanism does not alter the leading behavior at first contact. For $d-4<s<d$, the free equilibrium measure fills a ball \cite{FrankMatzke}. Normalizing its radius to $1$, let $w$ be the distance by which the wall penetrates beyond the tangent plane. At tangential coordinate $y=\sqrt w\,Y$, the wall truncates a normal column of depth $wH_+(Y)+O(w^2)$, where
\[
 H(Y)=1-|Y|^2/2 .
\]
After rescaling to $Y$ and normalizing by the total force, the limiting pressure has density
\[
 \frac{H_+(Y)^2}{\int_{\R^{d-1}}H_+(V)^2\dd V}.
\]
Both this limiting profile and the work exponent $\chi=(d+5)/2$ persist across the Coulomb threshold $s=d-2$.

Because the cap has depth of order $w$ and lateral width of order $\sqrt w$, rescaling the two directions separately eliminates the tangential frequency from the leading interaction energy, and the normal columns decouple. A one-dimensional Riemann--Liouville fractional integral maps the free column density to a linear profile, and the optimal admissible replacement incurs a cost proportional to the cube of the local depth for every $d-4<s<d$. Integrating over a cross-sectional area of order $w^{(d-1)/2}$ yields the work exponent $3+(d-1)/2$.

The energy asymptotics alone do not justify differentiation. In Section~\ref{sec:worktopressure}, we employ weighted transport of the difference between the constrained and free measures: for the total force, we use projective maps preserving the free sphere as a set, whereas for the local pressure we use shears fixing the free sphere pointwise. In both cases, the excess energy controls the second derivative along the deformation.

For $s\le d-4$, the free equilibrium measure is supported on a sphere, and tangential redistribution becomes essential. At $s=d-4$, the half-Laplacian couples the columns; the work exponent is $(d+4)/2$, and the limiting pressure extends beyond the projected cap to fill a disk of radius $R_0=\sqrt{2d/(d-1)}$.

For $d-5<s<d-4$, the limiting pressure density is proportional to $H_+$ on the projected cap. At $s=d-5$, the work exponent remains $(d+3)/2$, yet the rescaled pressure concentrates on a sphere of radius $\sqrt{2x_-}<\sqrt2$. In the limiting tangential projection, a second spherical component appears beyond the cap at radius $\sqrt{2x_+}$, followed by the unperturbed background (Theorem~\ref{thm:tworings}). Only the inner sphere carries pressure, while the outer one determines the leading gap $h(w)\sim(x_+-1)w$ between the wall and the interior support (Theorem~\ref{thm:wallonset}). For $s<d-5$, the limiting pressure concentrates on the rim and the work exponent is $d-1-s/2$. Theorem~\ref{thm:cap} summarizes all five regimes.

\subsection{Complete confinement, axial reduction, and detachment laws}

For $-2<s<d-2$, there exists a finite critical wall position $A$. For $a\ge A$, the entire mass is supported on the wall and the normal force equals $2Ca$. Below $A$, the excess force depends on the interior mass $m_a$ and its mean height above the wall through the identity
\begin{equation}\label{eq:introforce}
 e'(a)-2Ca=2C\,m_a\,\E[X_d-a\mid X_d>a].
\end{equation}
In principle, a small mass at finite height could produce the same force as a much larger mass close to the wall. We prove, however, that as $a\uparrow A$ the entire interior support shrinks to a single axial point at height $t_*>0$. Consequently, $(e'(a)-2Ca)/b_*$ recovers the interior mass to leading order, where $b_*=2Ct_*$.

As an illustration, consider logarithmic repulsion in $d=3$ with lengths measured in units of the free radius. Then $C=2/3$, $A=0.4677387\ldots$, and $t_*=0.5067175\ldots$, and the two force asymptotics read
\[
 e'(-1+w)\sim\frac{64}{81}w^3,\qquad
 e'(A-\delta)-2C(A-\delta)\sim
 (2Ct_*)^2\frac{\delta}{\log(1/\delta)}
\]
as $w\downarrow0$ and $\delta=A-a\downarrow0$, respectively (Section~\ref{sec:geometry}). At first contact, a pressure of order $w^2$ acts over an area of order $w$, producing work of order $w^4$. Near complete confinement, logarithmic self-repulsion reduces the quadratic energy deficit by a factor of order $\log(1/\delta)$.

To determine $A$ and $t_*$, consider the equilibrium measure $\nu$ constrained to the wall, which coincides with the free minimizer in dimension $d-1$ \cite{FrankMatzke}. Let $G_a(r,t)$ denote the first-variation cost of transferring mass from $\nu$ to tangential radius $r$ and height $t$. The wall position enters solely through the linear tilt term $2Cat$, and complete confinement is equivalent to $G_a\ge0$ throughout the closed half-space.

For $d-3<s\le d-2$, the wall density is radially decreasing, so rearrangement favors the normal axis \cite[Lemma~4.2 and proof of Theorem~2.2]{ByunLeeYoo}. At $s=d-3$, the density is uniform, while for $d-5<s<d-3$ it diverges at the boundary as $(1-|y|^2)^{-\beta}$ with $\beta=(d-3-s)/2$. We treat these latter two regimes, together with the limiting sphere at $s=d-5$, by representing the potential as a Laplace--Gaussian integral with a moving lower limit (Lemma~\ref{lem:potential}). Lifting the test charge removes a positive contribution to the outward radial force, and the confining trap then forces $G_a(r,t)$ to be strictly increasing in $r$ for each $t>0$.

For $s<d-5$, the completely confined equilibrium measure lies on a $(d-2)$-sphere, and at small heights off-axis points above the rim are energetically favorable compared with the axis. Section~\ref{sec:sphere} therefore analyzes $\Gamma_a(t)=\min_{r\ge0}G_a(r,t)$. The minimizing radius decreases strictly from $1$ to $0$, reaching the axis at a finite height $T>0$. A two-sided variance bound for tilted spherical measures (Appendix~\ref{app:moment}) implies strict concavity of $\Gamma_a$ on $[0,T]$. At the critical tilt, the graph of $\Gamma_A$ lies above the chord joining $\Gamma_A(0)=0$ to $\Gamma_A(T)>0$ (Fig.~\ref{fig:envelope}). Hence $t_*>T$, and nonnegativity along the axis suffices to guarantee global nonnegativity (Theorem~\ref{thm:main}).

To control the actual interior support, we average the potential over small spheres centered at interior support points. The resulting force balance yields $t\ge a(d-2-s)/(s+2)$ for $a>0$ (Proposition~\ref{prop:globalgap}), ruling out a second layer arbitrarily close to the wall near complete confinement.

At $a=A-\delta$, the linear tilt term for a cloud of mass $m$ centered at the critical point contributes $-b_*\delta m$, while the adjustment of the wall measure contributes $L_*m^2$. We compute $L_*$ by varying the radius in the spherical regime and by Abel inversion in the ball regime (Section~\ref{sec:wall}). The detached cloud has spatial scale $\varepsilon=m^{1/(s+2)}$ about its center. For $s\ne0$, its local energy contributes $J_*m^{1+2/(s+2)}$, where $J_*$ is the minimum energy in the quadratic trap governed by the Hessian $\mathcal H$. By \eqref{eq:virial}, $J_*$ has the same sign as $s$; thus for $s<0$ this contribution is negative and of smaller order than $L_*m^2$. At $s=0$, the leading local term is $\tfrac12 m^2\log(1/m)$.

Theorem~\ref{thm:detachment} establishes three regimes for the detached mass $m_a$ and the energy deficit $D(a)=e_{\rm sat}(a)-e(a)$:
\begin{itemize}
\item For $-2<s<0$, wall relaxation dominates: $m_a\asymp\delta$, $D(a)\asymp\delta^2$, and $e^{\prime\prime}_-(A)-e^{\prime\prime}_+(A)=-b_*^2/(2L_*)$.
\item At $s=0$ ($d\ge3$), $m_a\asymp\delta/\log(1/\delta)$ and $D(a)\asymp\delta^2/\log(1/\delta)$. Hence $e''(A)=2C$, yet $e$ fails to be $C^{2,\alpha}$ near $A$ for every $0<\alpha\le1$.
\item For $0<s<d-2$, the local droplet energy dominates: $m_a\asymp\delta^{1+s/2}$ and $D(a)\asymp\delta^{2+s/2}$.
\end{itemize}
Rearrangement of the wall measure can dominate a local pressure measurement even when its energy contribution is subleading. Corollary~\ref{cor:resolution} compares $\Pi_a$ with the fully confined reference $2Ca\,\nu$: every fixed smooth, compactly supported test function detects a change of at most order $m_a$, whereas a subset resolving the moving rim can detect a change of order $m_a^{1-\beta}$ for $0<\beta<1$, or of order $1$ for $\beta\ge1$ ($s\le d-5$), where $\beta=(d-3-s)/2$.

\subsection{Relation to earlier work}

A cubic free-energy onset at a pushed spectral or droplet edge is classical for the largest eigenvalue of Gaussian random matrices \cite{Dean,MajumdarSchehr} and for Coulomb gases compressed uniformly by a shrinking ball \cite{CFLV}. In one-dimensional trapped Riesz gases \cite{Agarwal}, Kethepalli et al.\ \cite[Table~1]{KEdge} reported the same cubic left-tail exponent across $-2<s<1$. For a screened Coulomb gas in a ball, Cunden, Facchi, Ligab\`o, and Vivo \cite[Section~1.4.1, Eq.~(1.83)]{CFLVpressure} linked this third-order transition to a uniform boundary pressure quadratic in the surface charge density. A flat wall, by contrast, first contacts a ball at a single point; the growing area of contact accounts for the additional power $(d-1)/2$ in our work exponent for $s>d-4$.

On the line ($d=1$), the Coulomb gas ($s=-1$) retains a uniform bulk up to the wall, where the displaced mass forms an atom \cite[Eqs.~(17)--(18)]{Dhar}. For $-2<s<-1$, Kethepalli et al.\ \cite[Fig.~3 and Eq.~(15)]{KKKMMS} proposed an ansatz combining a wall atom, an empty gap, and a bulk interval.

In higher dimensions, Armstrong, Serfaty, and Zeitouni \cite[Proposition~3.1]{ASZ} proved complete confinement for the planar Ginibre ensemble ($d=2,s=0$): in units of the free radius, the gas collapses onto a semicircle on the wall at $a=\sqrt2$. Byun, Forrester, Majumdar, and Schehr \cite[Theorem~2.7, Conjecture~2.8 and Appendix~A]{BFMS} studied Coulomb gases ($s=d-2$, writing $d+1$ for the ambient dimension); they proved necessity of an explicit threshold, established sufficiency in dimension four, and conjectured sufficiency in all dimensions. Frank, Ivanisvili, and Torres-Latorre \cite[Theorems~1.1 and~1.2]{Coulomb} proved this conjecture and analyzed the coexistence phase by obstacle methods.

For the planar Ginibre ensemble, Charlier \cite[Theorem~2.5 and Proposition~2.9]{Charlier} used balayage to characterize hole probabilities when the hole boundary lies inside the droplet; an infinite line cutting the disk lies outside this setting. Byun \cite[Theorems~2.1 and~2.2, Remark~1]{ByunGinibre} solved the mixed half-plane equilibrium by one-sided quadratic regularization and obtained the energy exponent $7/2$ at both transitions. Our column calculation recovers his first-contact constant $64\sqrt2/(105\pi)$. Section~\ref{sec:coulomblimit} discusses the possible crossover as $s\uparrow d-2$ and $t_*\downarrow0$.

For Riesz gases, Byun, Lee, and Yoo \cite[Theorem~2.2]{ByunLeeYoo} proved that complete confinement is impossible for $d-2<s<d$ and occurs above an explicit threshold for $d-3<s\le d-2$; their Remark~2 also treats $-2<s<-1$ on the line. Theorem~\ref{thm:main} covers the remaining range $-2<s\le d-3$ for $d\ge2$. Together, these results show that a finite threshold exists if and only if $s\le d-2$.

The numerical findings of Byun, Lee, and Yoo \cite[Remark~3 and Figs.~3--4]{ByunLeeYoo} motivate two further questions. First, we determine how far the wall travels between first contact and complete confinement. In units of the confined radius, this distance is $R_{\rm free}+A$, which equals one free diameter precisely when $\mathcal T_d(s)=A/R_{\rm free}=1$. Both $A$ and $\mathcal T_d$ are strictly increasing in $s$ on $(-2,d-2)$, and the unique solution $s_*(d)$ lies below $d-3$ for $d\ge9$, below $d-4$ for $d\ge17$, and below $d-5$ for $d\ge24$ (Appendix~\ref{sec:crossing}, Theorem~\ref{thm:cross}).

Second, we analyze the separation between the wall mass and the interior cloud, as well as the geometry of the latter. For $s<d-2$, we establish a uniform gap at mixed wall positions $a\ge0$ and slightly below zero; for $s\le d-5$, a gap persists throughout the mixed phase (Theorem~\ref{thm:slices}). Near complete confinement, the cloud lies in a hyperplane parallel to the wall if and only if $s<d-5$, in which case it forms a second $(d-2)$-sphere. At $s=d-5$, the rescaled limit remains spherical, but mixed curvature prevents the pre-limit cloud from lying in a plane (Theorem~\ref{thm:two}).

Finally, at $s=0$, the scale $\sqrt{\delta/\log(1/\delta)}$ also governs the half-width of a newly born spectral interval in logarithmic potential theory with varying mass. Mart\'inez-Finkelshtein, Orive, and Rakhmanov \cite[Section~4.1]{MOR} analyzed this phenomenon in connection with the birth of a cut in random matrices \cite{Eynard}; for microscopic double-scaling limits of the first few eigenvalues, see \cite{BL,Claeys,MoBirth}.

\section{Pressure and the two transitions}\label{sec:main}

\subsection{The constrained gas}

Let $d\ge2$, $C>0$, and $-2<s<d$. The confining potential is centered at the origin, and the gas is restricted to the half-space $X_d\ge a$. We write $X=(y,X_d)$ in trap coordinates and $x=(y,t)$ in wall coordinates, where $y\in\R^n$, $n=d-1$, and $t=X_d-a\ge0$. In wall coordinates, the admissible domain is $H_0=\R^n\times[0,\infty)$. We set
\begin{align}
 g_s(r)&=\begin{cases}r^{-s}/s,&s\ne0,\\-\log r,&s=0,\end{cases}
 &V_a(y,t)&=C\big(|y|^2+(a+t)^2\big),\label{eq:kernel}\\
 \mathcal E_s(\mu)&=\iint g_s(|x-z|)\dd\mu(x)\dd\mu(z),
 &I_a[\mu]&=\mathcal E_s(\mu)+\int V_a\dd\mu .\label{eq:energy}
\end{align}
Here each unordered pair is counted twice, and we adopt the convention $g_s(0)=0$ for $s<0$ and $g_s(0)=+\infty$ for $s\ge0$. We denote by $\mathcal P(D)$ the set of Borel probability measures on $D$ with finite second moment and finite interaction energy. Minimizing $I_a$ over $\mathcal P(H_0)$, we denote the minimizer and its energy by $\mu_a$ and $e(a)$, respectively, and we identify measures on $\R^n$ with measures supported on the wall $\{t=0\}$.
Throughout, we use three related exponents:
\[
 \lambda=s+2,\qquad k=\lambda/2,\qquad p=(d-s)/2 .
\]
The pair force scales as distance to the power $-\lambda$ times the displacement vector; the parameter $k$ is convenient when working with squared distances; and $p$ is the order of the negative Sobolev norm associated with the interaction energy.

Write $R_{\rm free}$ for the outer radius of the unconstrained equilibrium measure, and decompose $\mu_a$ into its wall component $\mu_a^{\rm w}(\dd y)=\mu_a(\dd y,\{0\})$ and its interior component $\mu_a^\circ=\mu_a|_{\{t>0\}}$. To define the wall pressure, we perturb the wall in trap coordinates to the graph $X_d=a+h f(y)$, where $f\in C_c^\infty(\R^n)$. The derivative of the minimum energy with respect to $h$ at $h=0$ is written as $\int f\dd\Pi_a$, so that $\Pi_a$ represents the local normal force per unit wall area required to displace the boundary.

\begin{theorem}[Pressure and contact mass]\label{thm:phases}
For $-2<s<d$, the minimizer $\mu_a$ is unique. The pressure exists as a finite nonnegative Radon measure, $e$ has a locally Lipschitz derivative, and
\begin{equation}\label{eq:forcephase}
 \Pi_a(\R^n)=e'(a)=2C\left(a+\int t\dd\mu_a\right),\qquad
 e'(a)>0\ \Longleftrightarrow\ a>-R_{\rm free}.
\end{equation}
For $s\le d-2$, the pressure is absolutely continuous with respect to $\mu_a^{\rm w}$, with density given in \eqref{eq:wallpressure}. In particular, every active wall carries positive mass.

For $d-2<s<d$, the wall carries zero mass. There exists a bounded, nonnegative, compactly supported function $b_a$ such that, as $h\downarrow0$,
\begin{equation}\label{eq:layerlaw}
 h^{p-1}\mu_a(\dd y,(0,h))\ \rightharpoonup\
 \frac{b_a(y)}{1-p}\dd y,\qquad
 \dd\Pi_a(y)=\gamma\Gamma(1-p)^2 b_a(y)^2\dd y,
 \qquad \gamma=\frac{2^{2p-1}\pi^{d/2}\Gamma(p)}{\Gamma(k)} .
\end{equation}
\end{theorem}

At an active wall with $0<p<1$, a boundary layer of thickness $h$ contains mass of order $h^{1-p}$. In terms of the limiting layer density $q_a(y)=b_a(y)/(1-p)$, the pressure density in \eqref{eq:layerlaw} takes the form $\gamma\Gamma(2-p)^2q_a(y)^2$; as $s\downarrow d-2$, its prefactor tends smoothly to $|\mathbb S^{d-1}|$, the coefficient of the Maxwell term in the Coulomb pressure (Section~\ref{sec:carriers}). The amplitude $b_a$ also governs the isotropic blow-up limit about a point on the wall, as in \eqref{eq:tangentmu}.

Sections~\ref{sec:variational}--\ref{sec:carriers} prove Theorem~\ref{thm:phases}. The strict positivity in \eqref{eq:forcephase} requires a separate argument, since even a strictly increasing function may have a vanishing derivative at an isolated point. We show that zero force would force invariance under every infinitesimal rotation about the trap center, implying radial symmetry even in the presence of an active wall.

\subsection{First contact}

We now measure lengths in units of $R_{\rm free}$, placing the wall at $X_d=-1+w$, and write $\mathsf e(w)$ and $\Pi^{\rm f}_w$ for the minimum energy and pressure in these units. Define
\[
 Y=y/\sqrt w,\qquad H(Y)=1-|Y|^2/2,\qquad
 \widehat\Pi_w=\frac{(y\mapsto y/\sqrt w)_\#\Pi^{\rm f}_w}{\mathsf e'(w)} ,
\]
where $\#$ denotes the pushforward measure. Where $H>0$, the depth truncated from a vertical column is $wH+O(w^2)$. Thus $\widehat\Pi_w$ is a probability measure. For any nonzero integrable function $q\ge0$, let $[q]$ denote the probability measure with density $q/\int q$, and let $\sigma_r$ denote the uniform probability measure on the sphere $\{|Y|=r\}$.

\begin{mainresult}
\begin{theorem}[Work and pressure at first contact]\label{thm:cap}
For $-2<s<d$, as $w\downarrow0$,
\begin{equation}\label{eq:firstlaw}
 \mathsf e(w)-\mathsf e(0)\sim K_{d,s}w^\chi,\qquad
 \mathsf e'(w)\sim \chi K_{d,s}w^{\chi-1},\qquad
 \widehat\Pi_w\rightharpoonup\Pi_* .
\end{equation}
For $s\ge d-2$, the pressure convergence holds in total variation. The work exponent and limiting pressure measure are given by
\begin{equation}\label{eq:footprintlaw}
\begin{array}{c|c|c}
 \text{Range}&\chi&\Pi_*\\ \hline
 d-4<s<d &(d+5)/2 &\left[H_+^2\right]\\
 s=d-4 &(d+4)/2 &\left[(R_0^2-|Y|^2)_+^{3/2}\right]\\
 d-5<s<d-4 &(d+3)/2 &\left[H_+\right]\\
 s=d-5 &(d+3)/2 &\sigma_{\sqrt{2x_-}}\\
 -2<s<d-5 &d-1-s/2 &\sigma_{\sqrt2}
\end{array}
\end{equation}
Here $R_0^2=2(n+1)/n$, and $0<x_-<1$ is determined in Theorem~\ref{thm:tworings}. The positive finite coefficients $K_{d,s}$ are given by \eqref{eq:Kball}, \eqref{eq:Kfour}, \eqref{eq:Ksoft}, and \eqref{eq:Kcell}.
\end{theorem}
\end{mainresult}

Only rows compatible with the stated range of $s$ apply. In the first row, the free equilibrium measure fills a ball, and the normalized pressure profile remains unchanged as $s$ crosses the Coulomb exponent in Theorem~\ref{thm:phases}. In all remaining rows, the free equilibrium measure is supported on a sphere. At $s=d-4$, the limiting pressure extends \emph{outside} the projected cap of radius $\sqrt2$, whereas at $s=d-5$ it concentrates on a sphere strictly \emph{inside} that cap; the work exponent alone does not detect this latter transition. Theorem~\ref{thm:cap} is proved in Sections~\ref{sec:contact}--\ref{sec:caprings}.

\subsection{Complete confinement}

For $s<d-2$, a second finite transition occurs. In this subsection, we normalize lengths by the radius of the equilibrium measure constrained to the wall, denoted by $\nu$, which coincides with the free minimizer in dimension $d-1$. The exact trap coefficients for both length scales are recorded in Section~\ref{sec:units}.

For $r=|y|$, define
\begin{align}
 U(r,t)&=\int g_s\big(\sqrt{|y-y'|^2+t^2}\big)\dd\nu(y'),\qquad
 F_0(r,t)=2U(r,t)+C(r^2+t^2),\label{eq:F}\\
 P(r)&=F_0(r,0),\qquad \ell=\min_{r\ge0}P(r),\qquad
 G_a(r,t)=F_0(r,t)-\ell+2Cat.\label{eq:gap}
\end{align}
We also write $G_a(x)=G_a(|y|,t)$. The function $G_a$ represents the first variation at $\nu$, measured relative to its constant value on $\supp\nu$; integrating $G_a$ against a test probability measure gives the energy cost per unit mass of transferring a small fraction of $\nu$ to that measure. This interpretation remains valid even when a point charge has infinite self-energy.

\begin{mainresult}
\begin{theorem}[Complete confinement and the critical height]\label{thm:main}
For every $d\ge2$ and $-2<s<d-2$, define
\begin{equation}\label{eq:threshold}
 A=\max_{t>0}\frac{\ell-F_0(0,t)}{2Ct}.
\end{equation}
Then $0<A<\infty$, and $\mu_a=\nu$ if and only if $a\ge A$. The maximizing height $t_*$ is unique. Moreover, the critical cost $G_A$ is nonnegative, has a unique zero $x_*=(0,t_*)$ in the open half-space $\{t>0\}$, and has positive definite Hessian $\mathcal H=\operatorname{diag}(\kappa_r I_n,\kappa_t)$ there.
\end{theorem}
\end{mainresult}

For $d-3<s<d-2$, the threshold and the uniqueness of the maximizing height are due to Byun, Lee, and Yoo \cite[Theorem~2.2 and Lemma~3.1]{ByunLeeYoo}; the new range covered here is $-2<s\le d-3$. Sections~\ref{sec:beta}--\ref{sec:response} prove Theorem~\ref{thm:main}. The uniqueness and nondegeneracy of the contact point enable us to analyze the equilibrium just below threshold across the entire range.

\subsection{Mass, force, and energy at detachment}

Let $m_a=\mu_a(\{t>0\})$ and $e_{\rm sat}(a)=I_a[\nu]=e_{\rm sat}(0)+Ca^2$. The normal force exerted by the wall is $e'(a)$, which equals $2Ca$ in the completely confined phase. Set $b_*=2Ct_*$, the marginal energy gain per unit mass and unit wall displacement at the critical point. Two constants enter the leading asymptotics: the coefficient $L_*$ in \eqref{eq:Lstar} accounts for the adjustment of the wall measure, and $J_*$ is the minimum energy in the local quadratic trap \eqref{eq:localproblem}. Formulas \eqref{eq:sphereL} and \eqref{eq:ballL} determine $L_*$ solely from the completely confined state.

\begin{mainresult}
\begin{theorem}[Detachment laws]\label{thm:detachment}
Fix $d\ge2$ and $-2<s<d-2$. As $\delta=A-a\downarrow0$, the interior support is contained in a ball centered at $x_*$ whose radius tends to zero, and the interior mass satisfies
\begin{equation}\label{eq:critical-laws}
 m_a\sim
 \begin{cases}
 \dfrac{b_*}{2L_*}\delta,&-2<s<0,\\[2mm]
 \dfrac{b_*\delta}{\log(1/\delta)},&s=0,\\[2mm]
 \left(\dfrac{b_*\delta}{(1+2/\lambda)J_*}\right)^{\lambda/2},&s>0 .
 \end{cases}
\end{equation}
The constants in the denominators are strictly positive in the indicated ranges. The force and energy satisfy
\begin{equation}\label{eq:gain}
 e'(a)-2Ca\sim b_*m_a,\qquad
 e_{\rm sat}(a)-e(a)\sim\frac{b_*\delta m_a}{1+\max\{1,\lambda/2\}} .
\end{equation}
For $s<0$, the left and right derivatives of $e'$ at $A$ are $2C-b_*^2/(2L_*)$ and $2C$, respectively; for $s\ge0$, both equal $2C$.
\end{theorem}
\end{mainresult}

The mass asymptotics are proved in Sections~\ref{sec:wall} and~\ref{sec:detachment}. The two transitions probe qualitatively different features of the equilibrium: at first contact the entire pressure is localized on the scale $\sqrt w$, whereas near complete confinement a vanishing interior component at height $t_*+o(1)$ acts across the entire occupied wall. In fact, \eqref{eq:wallpressure} yields a spatially resolved version of \eqref{eq:gain}:
\begin{equation}\label{eq:excessprofile}
 \frac{\Pi_a-2Ca\,\mu_a^{\rm w}}{m_a}
 \ \rightharpoonup\ \frac{2t_*}{(|y|^2+t_*^2)^k}\,\nu(\dd y).
\end{equation}
The subtraction in \eqref{eq:excessprofile} requires knowledge of the actual wall measure $\mu_a^{\rm w}$, whose total mass is $1-m_a$. For measurements of pressure alone, Corollary~\ref{cor:resolution} compares $\Pi_a$ with the known reference $2Ca\,\nu$: when the confined wall density diverges at the boundary, a boundary shift of order $m_a$ can redistribute a much larger fraction of the force.

For $s<d-2$ and $-R_{\rm free}<a<A$, the equilibrium measure assigns positive mass both to the wall and to the open half-space, and satisfies $e'(a)>\max(0,2Ca)$, while for $a\ge A$ we have $e'(a)=2Ca$. At the Coulomb exponent, the finite threshold and the mixed phase were established in \cite[Theorems~1.1 and~1.2]{Coulomb}; above it, complete confinement is impossible by \eqref{eq:layerlaw}, in agreement with \cite[Theorem~2.2]{ByunLeeYoo}.

\subsection{The free and confined length scales}\label{sec:units}

We record the normalization constants used at the two transitions. Throughout, $\sigma_R$ denotes the uniform probability measure on the sphere of radius $R$ in the ambient dimension under consideration. In dimension $n$, set
\begin{equation}\label{eq:constants}
 c_{n,s}=\int|\mathbf e_1-y|^{-s}\dd\sigma_1(y)
 =\frac{\Gamma(n/2)\Gamma(n-s-1)}
 {\Gamma((n-s)/2)\Gamma(n-s/2-1)}
 \quad(n\ge2,\ s<n-1).
\end{equation}
Indeed, $(1-y_1)/2$ under $\sigma_1$ follows the $\operatorname{Beta}((n-1)/2,(n-1)/2)$ distribution; integrating $(4u)^{-s/2}$ against this distribution and applying the Legendre duplication formula \cite[Sections~5.5 and~5.12]{DLMF} gives \eqref{eq:constants}.

For $s<d-2$, we normalize the outer radius of the completely confined gas to $1$, and set $N=n/2$ and $\beta=N-k=p-3/2$, so that $0<\lambda<d$ and $\beta>-1/2$. The wall equilibrium measure $\nu$ and the corresponding trap coefficient $C$ are given by
\begin{equation}\label{eq:walllaw}
 \begin{array}{c|c|c}
 &\nu&C\\ \hline
 \beta<1&
 \displaystyle\frac{\Gamma(k+1)}{\pi^N\Gamma(1-\beta)}
 (1-|y|^2)^{-\beta}\mathbf1_{|y|<1}\dd y
 &\displaystyle\frac{\Gamma(1+\beta)\Gamma(k+1)}{\Gamma(N+1)}
 \\[3mm]
 \beta\ge1&\sigma_1&c_{n,s}/2
 \end{array}
\end{equation}
At $\beta=1$, the two expressions for $C$ agree and equal $2/n$. We refer to the first row as the ball measure and to the second as the spherical measure. These are the explicitly known minimizers of the quadratic-trap problem in dimension $n$ \cite[Theorems~1 and~2]{FrankMatzke}. In the notation of Frank and Matzke, one takes attraction exponent $2$ and repulsion exponent $-s$; for centered probability measures, twice their energy equals $\mathcal E_s(\mu)+\int |y|^2\dd\mu$ (with the logarithmic kernel at $s=0$), and a dilation yields \eqref{eq:walllaw}. For the one-dimensional minimization within the wall, see Agarwal et al.\ \cite{Agarwal} and Frank \cite[Theorem~2]{Frank1}. Carrillo and Huang \cite{CarrilloHuang} studied the ball profiles, and Carrillo and Shu \cite[Theorem~5.1]{CarrilloShu} obtained minimization results covering the range of integrable divergent edge densities. For condensation onto a sphere at the borderline and for more general radial potentials, see \cite{CSWthreshold,Sphere}. Sections~\ref{sec:beta} and~\ref{sec:sphere} also provide a direct verification.

For the free equilibrium measure, one replaces $n$ by $d$ and $\beta$ by $p-1$ in \eqref{eq:walllaw}. To compare the two length scales, define
\begin{equation}\label{eq:C}
 C_{d,s}=\frac{\Gamma((d-s)/2)\Gamma(2+s/2)}{\Gamma(1+d/2)},\qquad
 C_{\rm f}=\begin{cases}
 C_{d,s},&s\ge d-4,\\
 c_{d,s}/2,&s<d-4 .
 \end{cases}
\end{equation}
Here $C_{\rm f}$ corresponds to unit free radius. The convention $C_{d,s}$ of \cite[Eq.~(2.2)]{ByunLeeYoo} extends to the entire range $-2<s<d$, but in the spherical regime $s<d-4$ the two coefficients must be distinguished.

For a prescribed confining potential $\widetilde C|X|^2$, rescaling lengths by $R$ transforms the trap coefficient in unit coordinates to $\widetilde C R^\lambda$ after factoring out $R^{-s}$ from the energy (while for $s=0$, the energy also acquires the additive constant $-\log R$). Hence, in the original length units, the confined radius, threshold, and critical height are
\[
 R_{\rm sat}=(C/\widetilde C)^{1/\lambda},\qquad
 A_{\widetilde C}=R_{\rm sat} A,\qquad t_{*,\widetilde C}=R_{\rm sat} t_*,
\]
with $C$ as in \eqref{eq:walllaw}. In particular, one may take $\widetilde C=C_{d,s}$ even for $s<d-4$. In units of the confined radius, $R_{\rm free}=(C_{\rm f}/C)^{1/\lambda}$.

The maximum in \eqref{eq:threshold} can be evaluated by quadrature. In the ball regime, $\ell=2U(0,0)$ and
\begin{equation}\label{eq:centerbeta}
 U(0,t)=\frac{1}{B(N,1-\beta)}\int_0^1
 g_s(\sqrt{u+t^2})u^{N-1}(1-u)^{-\beta}\dd u ,
\end{equation}
where $B$ denotes the beta function. In the spherical regime, $U(0,t)=g_s(\sqrt{1+t^2})$ and $\ell=2U(1,0)+C$, with
\begin{equation}\label{eq:logsurface}
 U(1,0)=
 \begin{cases}
 c_{n,s}/s,&s\ne0,\\
 [\psi(n/2)-\psi(n-1)]/2,&s=0 ,
 \end{cases}
\end{equation}
where the logarithmic expression follows by differentiating \eqref{eq:constants} at $s=0$, with $\psi=\Gamma'/\Gamma$. For $\beta>1$, replacing $\ell$ by $P(0)$ would yield an incorrect threshold.

\Needspace{13\baselineskip}
\part{Pressure at a fixed wall}
\section{First variations and the force on the wall}\label{sec:variational}

\subsection{The equilibrium inequalities}

Throughout Part~1, we return to a general confining coefficient $C>0$ as in \eqref{eq:kernel}. For a Borel measure $\rho$, we define its potential $U^\rho(x)=\int g_s(|x-z|)\dd\rho(z)$ and its effective potential $\Phi^\rho_a=2U^\rho+V_a$. For general background on continuous energy minimization on compact sets, see Borodachov, Hardin, and Saff \cite[Chapter~4]{BHS}. A useful distinction here is that a continuous candidate effective potential can be tested pointwise, whereas we initially know considerably less about the true minimizer.

\begin{lemma}\label{lem:wellposed}
There exists a unique minimizer $\mu_a$, whose support remains contained in a fixed compact set as $a$ varies over any bounded interval. Writing $\Phi_a=\Phi^{\mu_a}_a$ and $\ell_a=\int\Phi_a\dd\mu_a$, we have
\begin{equation}\label{eq:frostman}
 \Phi_a\le\ell_a\ \text{on }\supp\mu_a,\qquad
 \Phi_a=\ell_a\ \ \mu_a\text{-a.e.},\qquad
 \Phi_a\ge\ell_a\ \text{Lebesgue-a.e.\ in }H_0 .
\end{equation}
For a probability measure $\rho$ with continuous effective potential $\Phi^\rho_a$, it is necessary and sufficient for minimality that $\Phi^\rho_a$ attain its global minimum over $H_0$ everywhere on the support of $\rho$.
\end{lemma}

\begin{proof}
A probability measure with a smooth, compactly supported density in the open half-space has finite energy. Since $s>-2$, for any $\epsilon>0$ the negative part of the kernel is bounded above by $K_\epsilon+\epsilon r^2$. Absorbing this term into the confining potential yields a uniform second-moment bound on bounded energy sublevels for $a$ in any bounded interval. Moreover, the kernel augmented with half of the confining potential at each endpoint is bounded below and lower semicontinuous. Existence therefore follows from tightness and weak lower semicontinuity.

For a difference $\zeta=\rho_1-\rho_2$ of finite-energy probability measures with finite second moments, Gaussian integration yields
\begin{equation}\label{eq:gaussianpositivity}
 2\mathcal E_s(\zeta)=\frac{1}{\Gamma(k)}
 \int_0^\infty q^{k-2}\iint e^{-q|x-z|^2}\dd\zeta(x)\dd\zeta(z)\dd q .
\end{equation}
Indeed, substitute \eqref{eq:gaussdifference} from Section~\ref{sec:beta} with unit reference distance. As $q\to0$, the difference of the two exponentials is $O(q(1+|x-z|^2))$. As $q\to\infty$, the self-interaction Gaussian integrals against $\dd\rho_i(x)\dd\rho_i(z)$ ($i=1,2$) are integrable with respect to the weight $q^{k-2}$ by finite energy, while the mixed integral is controlled by the Cauchy--Schwarz inequality for the positive semidefinite Gaussian form. Because this form is strictly positive on nonzero finite signed measures by the Gaussian Fourier transform, $\mathcal E_s$ is strictly positive on nonzero differences, and therefore the minimizer is unique. In particular, $\mu_a$ inherits all orthogonal symmetries in $y$.

For any two admissible probability measures $\rho$ and $\xi$, we have the exact expansion
\begin{equation}\label{eq:mixture}
 I_a[(1-\theta)\rho+\theta\xi]-I_a[\rho]
 =\theta\int\Phi^\rho_a\dd(\xi-\rho)+\theta^2\mathcal E_s(\xi-\rho).
\end{equation}
Taking first variations at $\mu_a$ against normalized restrictions of $\mu_a$ yields equality $\mu_a$-almost everywhere. More generally, the set where $\Phi_a<\ell_a$ cannot carry a compactly supported, finite-energy probability measure, since such a competitor would produce a strictly negative first variation. This establishes the quasi-everywhere lower bound, and testing on bounded sets of positive volume yields the Lebesgue-a.e.\ inequality above. By the negative-part bound on $g_s$, the effective potential $\Phi_a$ is lower semicontinuous, so it is at most $\ell_a$ on $\supp\mu_a$. The equilibrium levels $\ell_a=2e(a)-\int V_a\dd\mu_a$ are uniformly bounded above on bounded intervals of $a$ by comparison with a fixed test measure. The same moment bound as above gives uniform quadratic growth of $\Phi_a$ from below, hence uniform compactness of the supports. When $\Phi^\rho_a$ is continuous, the Lebesgue-a.e.\ lower bound extends pointwise to all of $H_0$; conversely, the pointwise minimum property and \eqref{eq:mixture} imply minimality.
\end{proof}

The proof of strict positivity holds in any dimension for which the measures in question have finite energy; it applies without change to any two positive measures of equal mass and to minimization on a compact set.

For any smooth compactly supported test function $f$ and any difference $\zeta$ of compactly supported, finite-energy probability measures,
\begin{equation}\label{eq:dualtest}
 \left|\int f\dd\zeta\right|\le K_f\sqrt{\mathcal E_s(\zeta)} .
\end{equation}
Indeed, under the Fourier convention $e^{-ix\cdot\xi}$, identity~\eqref{eq:gaussianpositivity} and Tonelli's theorem give
\begin{equation}\label{eq:fourier}
 \mathcal E_s(\zeta)=
 \frac{\Gamma((d-s)/2)}{2^{s+1}\pi^{d/2}\Gamma(k)}
 \int|\widehat\zeta(\xi)|^2|\xi|^{s-d}\dd\xi ,
\end{equation}
and applying the Cauchy--Schwarz inequality after Fourier inversion of $f$ yields the bound. In particular, inserting a fixed smooth cutoff makes the estimate uniform for polynomials of fixed degree with bounded coefficients on a common compact set.

\subsection{The normal force as an energy derivative}

Let $\bar t(a)=\int t\dd\mu_a$. Since a common translation leaves the interaction energy invariant,
\[
 e(a)-Ca^2=\min_{\rho\in\mathcal P(H_0)}
 \left\{I_0[\rho]+2Ca\int t\dd\rho\right\}
\]
is concave and nondecreasing. As $a_j\to a$, uniform compactness and lower semicontinuity, followed by comparison with $\mu_a$, give $e(a_j)\to e(a)$ and $\mu_{a_j}\rightharpoonup\mu_a$ by uniqueness. Both $\ell_a$ and $\bar t(a)$ are therefore continuous. For $h>0$, comparing the two minimizers at $a$ and $a+h$ bounds the difference quotient of $e(a)-Ca^2$ between $2C\bar t(a+h)$ and $2C\bar t(a)$. We conclude that
\begin{equation}\label{eq:allresponse}
 e\in C^1(\R),\qquad e'(a)=2C[a+\bar t(a)],\qquad
 \bar t(a)\ \text{is nonincreasing}.
\end{equation}
In our energy units, $e'(a)$ is the normal force on the wall. For a measure supported entirely on the wall, this force equals $2Ca$; the excess over $2Ca$ measures the product of the mass away from the wall and its mean height conditional on lying in $\{t>0\}$.

The force is locally Lipschitz, as follows from a comparison in the energy norm. For minimizers $\rho_1$ and $\rho_2$ associated with external potentials $V_1$ and $V_2$ on a common admissible set, adding the two first-variation inequalities yields
\begin{equation}\label{eq:comparefields}
 2\mathcal E_s(\rho_1-\rho_2)\le\int(V_1-V_2)\dd(\rho_2-\rho_1).
\end{equation}
On a common compact support, applying \eqref{eq:dualtest} to the right-hand side of the preceding inequality bounds it by a constant times $\|V_1-V_2\|_{C^j}\sqrt{\mathcal E_s(\rho_1-\rho_2)}$, where the $C^j$ norm is taken over a fixed neighborhood for a sufficiently large $j$ (for example, $j=2d+4$, after inserting a cutoff and exploiting $|\xi|^{-j}$ decay in Fourier inversion). Consequently, the square root of the energy on the left-hand side is bounded by a constant times $\|V_1-V_2\|_{C^j}$. Specializing to $V_a$ and $V_{a'}$ and applying the same dual estimate once more to the coordinate function $t$ yields
\[
 \sqrt{\mathcal E_s(\mu_a-\mu_{a'})}+|\bar t(a)-\bar t(a')|
 \le K |a-a'|
\]
on bounded intervals. For $s\le d-2$, the force is globally Lipschitz, since it vanishes identically before first contact and is affine once the equilibrium measure is completely confined to the wall.

\subsection{Local pressure as a first variation}\label{sec:pressure}

We introduce coordinates $X=(y,a+t)$ centered at the minimum of the confining potential; for transport variations of Coulomb and Riesz energies, see also Serfaty \cite[Chapter~9]{SerfatyBook}. Denote by $\mu$ the translated equilibrium measure and by $\mathcal I$ the energy functional in these coordinates. For any smooth vector field $v$ with bounded first derivatives, the derivative of $\mathcal I$ at $h=0$ under the map $X\mapsto X+h v(X)$ is
\begin{equation}\label{eq:work}
 \mathcal L(v)=2C\int X\cdot v(X)\dd\mu
 -\iint\frac{(X-X')\cdot(v(X)-v(X'))}{|X-X'|^\lambda}\dd\mu(X)\dd\mu(X'),
\end{equation}
where the integrand is set to zero on the diagonal for $s<0$. Indeed, the two points in a pair move relative to each other by at most $O(|h|)$ times their separation, so the derivative of the pair interaction is dominated by a constant times $|X-X'|^{-s}$ (interpreted as $1$ at $s=0$). This cancellation will remain essential even for a measure carrying no mass on the wall.

If $v_d(y,a)\ge0$, the image remains admissible for sufficiently small $h>0$, since its height above the wall is at least $(1-|h|\|Dv\|_\infty)t$; thus $\mathcal L(v)\ge0$. If the normal trace vanishes identically, both signs of $h$ are admissible and $\mathcal L(v)=0$. Consequently, the functional $\mathcal L$ depends only on the normal trace $v_d(\cdot,a)$ and is nonnegative on nonnegative traces. Hence there exists a unique positive Radon measure $\Pi_a$ on $\R^n$ such that
\begin{equation}\label{eq:trace}
 \mathcal L(v)=\int v_d(y,a)\dd\Pi_a(y),\qquad
 \Pi_a(\R^n)=2C\int X_d\dd\mu=e'(a).
\end{equation}
The support of $\Pi_a$ is contained in $\{y:(y,a)\in\supp\mu\}$, since traces supported away from this compact set admit extensions vanishing in a neighborhood of $\supp\mu$. This also justifies choosing the constant vector field $\mathbf e_d$ to compute the total mass.

In particular, $\Pi_a$ represents the pressure in the sense of work against an infinitesimal deformation of the wall. For $f\in C_c^\infty(\R^n)$, let $E(h)$ denote the minimum energy subject to the constraint $X_d\ge a+hf(y)$. Then
\begin{equation}\label{eq:shape}
 E'(0)=\int f\dd\Pi_a .
\end{equation}
To establish this identity, take $v=f\mathbf e_d$ and pull the constrained minimizers back by the inverse of $X\mapsto X+hv(X)$. By comparison with a common competitor and the proof of Lemma~\ref{lem:wellposed}, the supports of these minimizers are uniformly bounded. On bounded energy sublevels, the same pairwise estimate shows that the deformed energy differs from $\mathcal I$ by $O(|h|)$. Consequently, the pulled-back minimizers converge weakly to $\mu$, with convergence of their interaction energies. The linear term \eqref{eq:work} converges as well: for $s<0$, the integrand is continuous; for $s=0$, it is bounded and the limit measure has no atoms; and for $s>0$, convergence of the energies provides uniform integrability upon truncating the positive kernel. The second-order remainder is $O(h^2)$ times the integral of $1+|X-X'|^{-s}$. Comparing the pulled-back minimizer with $\mu$ in both directions yields \eqref{eq:shape}.

\subsection{Strict positivity of the normal force}\label{sec:rotation}

One might be tempted to infer a positive force from a strict increase in the minimum energy, yet a strictly increasing function can have a vanishing derivative. We prove instead that zero force implies rotational symmetry, adapting the infinitesimal rotations of Carrillo and Shu \cite[Theorem~3.1]{CarrilloShu}. Two difficulties arise here: a rotation may cross the wall, and the Hessian of the potential need not exist on $\supp\mu$.

Suppose that $e'(a)=0$, so that $\mathcal L=0$ by \eqref{eq:trace}. Set $g(X)=g_s(|X|)$, and let $\mu_h$ be the image of $\mu$ under $X\mapsto X+h v(X)$. The coefficient of $h^2$ in $\mathcal I[\mu_h]-\mathcal I[\mu]$ is
\begin{equation}\label{eq:displacement}
 Q(v)=C\int |v|^2\dd\mu+
 \tfrac12\iint (v-v')^\mathsf T\nabla^2 g(X-X')(v-v')\dd\mu\dd\mu',
\end{equation}
where $v'=v(X')$; the integrand is again set to zero on the diagonal and satisfies the same integrability bound. For any inward vector field, meaning one with $v_d(y,a)\ge0$, the first-variation inequality \emph{in the measure} gives $\mathcal I[\mu_h]-\mathcal I[\mu]\ge\mathcal E_s(\mu_h-\mu)$ for sufficiently small $h>0$. Dividing by $h^2$ and applying Fatou's lemma in \eqref{eq:fourier}, whose prefactor we denote by $c_{d,s}^{\rm F}$, we obtain
\begin{equation}\label{eq:rotationnorm}
 Q(v)\ \ge\ \mathcal D(v):=c_{d,s}^{\rm F}\int
 |\xi\cdot\widehat{v\mu}(\xi)|^2|\xi|^{s-d}\dd\xi ,
\end{equation}
since $h^{-1}(\widehat\mu_h-\widehat\mu)\to-i\xi\cdot\widehat{v\mu}$ pointwise. In particular, $\mathcal D(v)$ is finite for every smooth vector field on $\supp\mu$, because after applying a cutoff each such vector field is the difference of two inward vector fields.

The key observation is that $Q-\mathcal D$ is local, although neither term is local individually. Let $g_R$ be the Gaussian integral in \eqref{eq:gaussdifference} of Section~\ref{sec:beta} with unit reference distance and integration truncated at $q=R$. Substituting $g_R$ into \eqref{eq:displacement} gives functionals $Q_R\to Q$ as $R\to\infty$, since scaling $q$ by $|X|^{-2}$ yields $|\nabla^2 g_R(X)|\le K|X|^{-\lambda}$ uniformly away from the origin. Moreover,
\[
 -\iint v^\mathsf T\nabla^2 g_R(X-X')v'\dd\mu\dd\mu'
 \ \uparrow\ \mathcal D(v)
\]
by Gaussian Fourier inversion as in \eqref{eq:fourier}, with the additional multiplier $\xi\xi^\mathsf T$. Expanding the square at finite $R$ then gives
\begin{equation}\label{eq:localform}
 Q(v)-\mathcal D(v)=\lim_{R\to\infty}
 \int v^\mathsf T\big(CI+\nabla^2g_R*\mu\big)v\dd\mu .
\end{equation}
For any constant vector $b\in\R^d$, choose its sign so that $b_d\ge0$. Testing with $v=\sqrt{f+\epsilon}\,b$ for a nonnegative function $f\in C_c^\infty(\R^d)$, subtracting the contribution of $\sqrt\epsilon\,b$, and letting $\epsilon\downarrow0$ shows that the limit of the matrix integral against $f b b^\mathsf T$ exists and is nonnegative. By linearity and polarization, the matrix integrals converge on smooth compactly supported test functions to a matrix-valued Radon measure. Testing against a countable dense set of vectors $b$ and nonnegative functions, and taking densities with respect to the trace measure, shows that this matrix measure is positive semidefinite. Thus \eqref{eq:rotationnorm} holds for \emph{every} smooth vector field $v$ with bounded first derivatives.

For any skew-symmetric matrix $B$, the rotation $\exp(hB)$ preserves the unconstrained energy exactly, so the coefficient of $h^2$ satisfies $Q(BX)+\tfrac12\mathcal L(B^2X)=0$. We deduce that $\mathcal D(BX)=0$. By continuity and \eqref{eq:rotationnorm}, all infinitesimal rotations annihilate $\widehat\mu$, and hence $\mu$ is radially symmetric.

Finally, $a\le0$ by \eqref{eq:allresponse}. The normalized restriction of the free equilibrium measure to $\{X_d\ge0\}$ is admissible and has the same radial distribution as the free equilibrium itself. Since the effective potential of $\mu$ is radial, the first-variation inequality against this restriction coincides with the inequality against the free equilibrium. Strict positivity of the quadratic difference forces equality of the two equilibria, which is possible precisely when $a\le-R_{\rm free}$. We have proved
\begin{equation}\label{eq:strictpressure}
 e'(a)>0\qquad\text{for every }a>-R_{\rm free},\qquad -2<s<d .
\end{equation}

\section{Carriers of the pressure}\label{sec:carriers}

\subsection{Force balance below the Coulomb exponent}

We now assume $-2<s<d-2$, so that $\lambda<d$. To evaluate \eqref{eq:work} by summing the forces acting on individual particles, we need a bound that remains valid arbitrarily close to the wall.

Write $x=(y,t)$ and $z=(y',w)$ in wall coordinates. The effective potential of the minimizer is
\[
 \Phi_a(x)=2U^{\mu_a}(x)+C(|y|^2+(a+t)^2),
\]
and its equilibrium level $\ell_a$ includes the additive constant $Ca^2$.

\begin{lemma}\label{lem:force}
Every $x\in\supp\mu_a$ with $t>0$ satisfies
\begin{align}
 \int |x-z|^{-\lambda}\dd\mu_a(z)&\le\frac{d C}{d-\lambda},\label{eq:interiorbound}\\
 C(a+t)&=\int(t-w)|x-z|^{-\lambda}\dd\mu_a(z).\label{eq:interiorforce}
\end{align}
\end{lemma}

\begin{proof}
The Laplacian estimate adapts the local averaging argument of Balagu\'e, Carrillo, Laurent, and Raoul \cite[Lemma~3]{BCLR} for interaction energies; the directional average below then yields the force balance at every interior support point.

Let $\langle\cdot\rangle$ denote the normalized volume average over the unit ball in $\R^d$ with variable $\xi$. For $0<\rho<t$, Section~\ref{sec:variational} yields
\[
 \Phi_a(x)\le\ell_a\le\Phi_a(x+\rho\xi)\quad\text{for almost every }\xi .
\]
The kernel $g_s$ is superharmonic: in the sense of distributions, $-\Delta g_s=(d-\lambda)|\,\cdot\,|^{-\lambda}$, with no mass at the origin because the flux there is $O(\rho^{d-\lambda})$. Equivalently, convolution with a smooth approximate identity preserves the mean inequality, and passage to the limit is justified by local integrability and continuity away from the origin (and at the origin when $s<0$). Thus,
\[
 0\le \langle\Phi_a(x+\rho\xi)-\Phi_a(x)\rangle
 \le C\rho^2 d/(d+2).
\]
In particular, $\Phi_a(x)=\ell_a$. For $z\ne x$, the quotient
\[
 \frac{g_s(|x-z|)-\langle g_s(|x+\rho\xi-z|)\rangle}{\rho^2}
\]
is nonnegative and converges to $(d-\lambda)|x-z|^{-\lambda}/[2(d+2)]$ as $\rho\downarrow0$ by Taylor's formula. For $s<0$, its limit at $z=x$ is infinite, whereas for $s\ge0$ an atom is already excluded by finite energy. Since the integrated potential drop divided by $\rho^2$ is bounded above by $Cd/[2(d+2)]$, applying Fatou's lemma proves \eqref{eq:interiorbound}.

To extract the first derivative without assuming regularity of the support, we average the same nonnegative increment of $\Phi_a$ against $\xi_d/\rho$. The absolute value of this weighted average is bounded by $C\rho d/(d+2)$. For $|x-z|\ge2\rho$, the kernel difference divided by $\rho$ is bounded by a constant times $|x-z|^{1-\lambda}$, which is integrable by \eqref{eq:interiorbound} and compactness. For $|x-z|<2\rho$, the constant term integrates to zero against $\xi_d$; rescaling the remaining term to the unit ball bounds its weighted average after division by $\rho$ by $O(\rho^{1-\lambda})$, uniformly in $z$ (in the logarithmic case, the constant $-\log\rho$ likewise cancels). Since the mass of this ball is $O(\rho^\lambda)$ by \eqref{eq:interiorbound}, the contribution from $|x-z|<2\rho$ vanishes as $\rho\downarrow0$. The contribution from $|x-z|\ge2\rho$ converges by dominated convergence, and the identity $\langle\xi_i\xi_d\rangle=\delta_{id}/(d+2)$ yields \eqref{eq:interiorforce}.
\end{proof}

\subsection{The force on the wall component}

Choosing $v=f(y)\mathbf e_d$ in \eqref{eq:work}, we observe that pairs of particles lying on the wall $\{t=0\}$ contribute zero. By \eqref{eq:interiorbound} and compactness, all remaining terms are absolutely integrable even after splitting the difference. The coefficient of $f(y)$ at every interior particle then vanishes by \eqref{eq:interiorforce}, leaving
\begin{equation}\label{eq:wallpressure}
 \dd\Pi_a(y)=
 2\left(Ca+\int\frac{t'}{(|y-y'|^2+(t')^2)^k}\dd\mu_a^\circ(y',t')\right)
 \dd\mu_a^{\rm w}(y).
\end{equation}
The factor in parentheses is nonnegative $\mu_a^{\rm w}$-almost everywhere by \eqref{eq:trace}; hence \eqref{eq:strictpressure} forces positive wall mass for every active wall.

Formula~\eqref{eq:wallpressure} also holds at $s=d-2$. In this case, after dilation to their units, Frank, Ivanisvili, and Torres-Latorre \cite[Theorem~1.1(b)]{Coulomb} obtain a bounded volume density in the interior $\{t>0\}$ and a bounded surface density $\sigma_a=\dd\mu_a^{\rm w}/\dd y$ on the wall $\{t=0\}$. Thus the force kernel $|x-z|^{1-d}$ is integrable over all pairs with at least one interior point, as seen by integrating that point first. Testing \eqref{eq:work} with vertical vector fields compactly supported in the open half-space yields \eqref{eq:interiorforce} almost everywhere for $\mu_a^\circ$, and the same cancellation establishes \eqref{eq:wallpressure}. At Lebesgue points of $\sigma_a$, the jump relation for the normal derivative of the single-layer potential across $\{t=0\}$ gives
\[
 \partial_t\Phi_a(y,0^+)
 =2Ca+2\int\frac{t'}{(|y-y'|^2+(t')^2)^{d/2}}\dd\mu_a^\circ(y',t')
  -|\mathbb S^{d-1}|\sigma_a(y),
\]
which is nonnegative wherever $\sigma_a(y)>0$ by \eqref{eq:frostman}. Combining this identity with \eqref{eq:wallpressure} yields the electrostatic contact-stress decomposition
\[
 \frac{\dd\Pi_a}{\dd y}(y)
 =\big(|\mathbb S^{d-1}|\sigma_a(y)+\partial_t\Phi_a(y,0^+)\big)\sigma_a(y)
 \ \ge\ |\mathbb S^{d-1}|\sigma_a(y)^2
\]
almost everywhere on $\R^n$, with equality wherever the normal ray meets the bulk arbitrarily close to the wall, since $\Phi_a$ then attains the same equilibrium value along a sequence $t\downarrow0$ and at $t=0$; compare the Maxwell surface-stress balance in the planar-wall contact theorem for charged fluids \cite[Eq.~(3.33)]{Martin}.

\subsection{Pressure without mass on the wall}\label{sec:layer}

Assume $d-2<s<d$, so that $0<p=(d-s)/2<1$. At a fixed wall position, we ask how much mass lies within distance $h$ of a small patch on the wall $\{t=0\}$. The relevant density in the normal direction scales as $t^{-p}$: it is integrable down to the wall, yet singular enough for the pairwise term in \eqref{eq:work} to produce a nonzero pressure.

Boundary traces enter quadratically in the fractional integration-by-parts formula of Ros-Oton and Serra \cite[Theorem~1.9]{ROS}, as well as in the Hadamard formulas for Sobolev constants \cite[Theorem~1.1]{DFW} and Riesz capacity \cite[Theorem~1.1]{Zhang}. Note the contrast between two types of boundary behavior: at a regular interior free boundary point of the fractional obstacle problem, the potential detaches from the obstacle as distance to the power $1+p$ \cite{CSS} and exerts no localized force, whereas at a rigid geometric boundary the exterior potential drop scales as distance to the power $p$, as in the fractional Dirichlet problem \cite[Theorem~1.2]{ROSDirichlet}. Here the equilibrium measure sits in an external potential and even its contact set on the wall $\{t=0\}$ is unknown. We derive the boundary trace directly from the obstacle inequality and compute the force from the thin layer near the wall, without assuming regularity of the boundary of the support.

\subsubsection*{A bound on the mass of small balls}

Working in wall coordinates, we abbreviate $U=U^{\mu_a}$ and $\psi=(\ell_a-V_a)/2$. By \eqref{eq:frostman}, $U\ge\psi$ almost everywhere in $H_0$ and $U\le\psi$ on $\supp\mu_a$. Moreover, $U$ is bounded everywhere: for any $x\in\R^d$, choosing a nearest point $x_0\in\supp\mu_a$ gives $|x_0-z|\le2|x-z|$ for every source point $z\in\supp\mu_a$, and since $g_s$ is positive and decreasing for $s>0$, it follows that $U(x)\le2^s U(x_0)\le2^s\psi(x_0)$. Choose a smooth compactly supported function $\phi$ equal to $\psi$ on a large ball containing $\supp\mu_a$ in its interior, cutting off in the region where $\psi<0$; then $U\ge\phi$ almost everywhere in $H_0$.

The following sweeping identities go back to Riesz \cite[Sections~14--17 and~20--21]{Riesz}; see also Landkof \cite[Chapter~IV]{Landkof}. In our normalization, with $A_p=2/(|\mathbb S^{d-1}|B(p,1-p))$, the probability densities
\begin{align*}
 P_r(y,t)&=A_p\frac{r^p t^{-p}\mathbf1_{t>0}}{(|y|^2+(t+r)^2)^{d/2}},\\
 Q_r(x)&=A_p\frac{r^{2p}\mathbf1_{|x|>r}}{|x|^d(|x|^2-r^2)^p}
\end{align*}
satisfy
\begin{equation}\label{eq:sweeping}
 U(y,-r)=\int U(y+z,t)P_r(z,t)\dd z\dd t,\qquad
 g*Q_r\le g,\quad g*Q_r=g\ \text{on }|x|\ge r ,
\end{equation}
where $g(x)=|x|^{-s}/s$. We recall the calculation to fix the normalization. The density $(R^2-|x|^2)^{-p}\mathbf1_{|x|<R}$ has potential $1/A_p$ for the kernel $|x|^{-s}$ throughout the ball and smaller potential outside. Indeed, consider the unnormalized potential difference in the proof of Lemma~\ref{lem:potential} in Section~\ref{sec:beta} with $l=d$, $b=p-1$, and $D=I$. Differentiating with respect to $u=R^2$ replaces $(u-|x|^2)_+^{1-p}$ by $(1-p)(u-|x|^2)_+^{-p}$, while the derivative of $-\min\{u,|x|^2/(1+\tau)\}$ vanishes for $|x|<R$ and is nonpositive otherwise. Differentiation of the density is valid in the sense of distributions in $u$, and the resulting potentials are continuous for $R>0$ because balls of radius $h$ carry mass $O(h^{d-p})$ for this density. Evaluation at the origin gives the constant.

We next invert about the source, placed at the origin. Under $x^*=x/|x|^2$, distances transform according to $|x^*-z^*|=|x-z|/(|x||z|)$. The density $\rho$ of a swept unit mass is obtained by evaluating $A_p$ times the above ball density at $x^*$ and multiplying by $|x|^{s-2d}$, since its potential at $z$ equals $g(z)$ times the normalized ball potential at $z^*$. The exterior of radius $r$ maps to the ball centered at the origin with radius $1/r$, whereas the half-space at distance $r$ maps to the ball centered at $\mathbf e_d/(2r)$ with radius $1/(2r)$. These yield $Q_r$ and $P_r$, respectively, the latter expressed in coordinates based at the wall $\{t=0\}$. Both densities have total mass $1$ by beta integration. Integrating the half-space identity against $\mu_a$ yields the first formula in \eqref{eq:sweeping}.

It follows that $U(y,-r)\ge\phi(y,-r)-K r^p$: indeed, after subtracting the constant $\phi(y,-r)$, the error divided by $r^p$ is bounded by the integral of $K\min(1,|(z,t)|)\,t^{-p}|(z,t)|^{-d}$ over $\{t>0\}$. At $x\in\supp\mu_a$, this gives
\[
 c r^{-s}\mu_a(B_{\epsilon r}(x))\le U(x)-(Q_r*U)(x)
 \le \phi(x)-(Q_r*\phi)(x)+K\int |z|^p Q_r(z)\dd z
 \le K' r^p .
\]
For the lower bound, $g-g*Q_1$ is nonnegative and bounded below by a positive constant near the origin; for the upper bound, $Q_1$ has a finite moment of order $p$. Thus, enlarging the ball so that it is centered on the support if necessary,
\begin{equation}\label{eq:growth}
 \mu_a(B_h(x))\le K h^{d-p},\qquad |U(x)-U(x')|\le K |x-x'|^p .
\end{equation}
The second bound follows by summing over dyadic annuli, using the kernel within twice the separation and its gradient farther out; both series converge since $0<p<1$. Covering the bounded portion of the wall $\{t=0\}$ by $O(h^{-n})$ balls of radius $h$ shows that the wall carries zero mass. By continuity, $U=\psi$ on $\supp\mu_a$ and $U\ge\phi$ everywhere in $H_0$.

\subsubsection*{The tangent measure at a wall point}

Fix $y_0$ with $(y_0,0)\in\supp\mu_a$, and translate $y_0$ to the origin throughout the following argument. The difference $U(0,0)-U(0,-r)$ is nonnegative because all sources lie in $H_0$. Dividing by $r^p$ and applying \eqref{eq:sweeping}, we see that the term involving $\phi(0,0)-\phi(z,t)$ converges by the integrable bound above, while the remaining term equals minus
\[
 A_p\int_{t>0}\frac{(U-\phi)(z,t)t^{-p}}{(|z|^2+(t+r)^2)^{d/2}}\dd z\dd t .
\]
This integral increases to a finite limit as $r\downarrow0$, and consequently $b_0(y_0)=\lim_{r\downarrow0}r^{-p}[U(0,0)-U(0,-r)]$ exists. Moreover, $U-\phi=o(r^p)$ uniformly on $B_r\cap H_0$; otherwise, \eqref{eq:growth} implies that a half-ball of radius comparable to $r$ would contribute a fixed positive amount to the limiting integral arbitrarily close to the origin, contradicting its finiteness.

Returning to the original coordinates, we have the locally uniform convergence
\begin{equation}\label{eq:tangentU}
 h^{-p}\big[U(y_0+hY,hT)-U(y_0,0)\big]\ \longrightarrow\
 -b_0(y_0)(-T)_+^p .
\end{equation}
Indeed, for $T<0$, apply \eqref{eq:sweeping} with pole $(hY,hT)$ in the translated coordinates; for fixed $Y$ and $T$, the denominator is comparable to $(|(z,t)|+h)^d$, so dominated convergence yields the same integral times $(-T)^p$, and uniformity follows from \eqref{eq:growth}. At wall points outside the support, the limit vanishes by smoothness.

With $S_h(y,t)=((y-y_0)/h,t/h)$, this implies
\begin{equation}\label{eq:tangentmu}
 h^{-(d-p)}(S_h)_\#\mu_a\ \longrightarrow\
 b_a(y_0)\mathbf1_{T>0}T^{-p}\dd Y\dd T
 \quad\text{vaguely},\qquad
 b_a=\frac{\Gamma(1+p)}{\gamma\Gamma(1-p)}b_0 .
\end{equation}
Indeed, under the Fourier convention of \eqref{eq:fourier} and with $\gamma$ from \eqref{eq:layerlaw}, the Gaussian transform of $g$ gives $(-\Delta)^p U=\gamma\mu_a$. Applying this operator to the left-hand side of \eqref{eq:tangentU} yields $\gamma$ times the rescaled measure. We may pass to the limit against smooth compactly supported test functions supported in $\{T>0\}$, since their fractional Laplacians decay as $O((1+|X|)^{-d-2p})$ while the rescaled potentials grow at most as $K|X|^p$. For the limit profile, the singular integral \cite[Theorem~1.1 and Definition~2.5]{Kwa} reduces to the one-dimensional integral
\[
 (-\Delta)^p[-(-T)_+^p]=
 \frac{4^p p\Gamma(p+1/2)}{\sqrt\pi\,\Gamma(1-p)}
 \int_0^\infty \frac{v^p}{(T+v)^{1+2p}}\dd v
 =\frac{\Gamma(1+p)}{\Gamma(1-p)}T^{-p}\quad(T>0).
\]
Every vague subsequential limit inherits the uniform growth bound in \eqref{eq:growth} and hence assigns no mass to the boundary hyperplane $\{t=0\}$. This establishes \eqref{eq:tangentmu} everywhere.

The coefficient $b_a$ is bounded, measurable, and supported in a compact set. Integrating \eqref{eq:tangentmu} over $|Y|<1$, $0<T<1$ against a continuous compactly supported function of $y_0$ and dividing by the volume of the unit $n$-ball, we apply dominated convergence using \eqref{eq:growth}. Interchanging the order of integration on the left-hand side replaces the test function by its average on an $n$-ball of radius $h$. These averages converge uniformly, while $h^{p-1}\mu_a\{0<t<h\}$ remains bounded by the covering argument. This yields the layer limit in \eqref{eq:layerlaw}.

\subsubsection*{The force in the layer}

To measure the pressure near $y_0$, choose $v=\mathbf e_d f(Y)\eta(T)$ in \eqref{eq:work} via the rescaling $S_h$, with $f$ and $\eta$ smooth and compactly supported, $\eta(0)=1$, and $\eta$ nonincreasing on $[0,\infty)$, and divide by $h^n$. The confining term is $O(h^{1-p})$, whereas the pairwise term has scale
\[
 h^{2(d-p)+1-\lambda-n}=1.
\]
We may therefore pass to the tangent measure in both variables: one point lies in a fixed compact set; in rescaled coordinates, the paired integrand is bounded by $K|X-X'|^{-s}$ for separations below $\epsilon$, contributing $O(\epsilon^p)$, and by $K|X-X'|^{-s-1}$ for separations above $R$, contributing $O(R^{p-1})$, where both bounds follow by summing \eqref{eq:growth}. In particular, choosing $f\ge1$ on the unit ball and nonnegative elsewhere gives $\Pi_a(B_h(y_0))\le K h^n$ uniformly, so that $\Pi_a$ has a bounded density.

In the limit, integrating first in the common tangential translation of the two points while keeping their difference fixed replaces $f(Y)\eta(u)-f(Y')\eta(t)$ by $(\eta(u)-\eta(t))\int f$; the paired integral is absolutely convergent by the preceding estimates. Hence $h^{-n}\int f((y-y_0)/h)\dd\Pi_a$ converges to $D_{d,p}\,b_a(y_0)^2\int f$, where
\begin{align}
 D_{d,p}
 &=2\int_{\R^n}(1+|z|^2)^{-k}\dd z
 \int_0^1\int_1^\infty (t-u)^{2p-2}(ut)^{-p}\dd t\dd u\notag\\
 &=\gamma\Gamma(1-p)^2 .\label{eq:squareconstant}
\end{align}
Indeed, for $u<t$, write $\eta(u)-\eta(t)=\int_u^t(-\eta'(v))\dd v$ and rescale both heights by $v$. Setting $x=u/t$, the last double integral becomes $\int_0^1(-\log x)x^{-p}(1-x)^{2p-2}\dd x$, which for $p>1/2$ equals $-\pi\cot(\pi p) B(1-p,2p-1)$ by differentiating the beta integral. Multiplying by $2\pi^{n/2}\Gamma(3/2-p)/\Gamma(k)$ and applying the reflection and duplication formulas yields \eqref{eq:squareconstant}. Since both sides are real analytic for $0<p<1$, as seen from the logarithmic integral representation, the identity extends to the entire interval $(0,1)$ by analytic continuation.

Lebesgue differentiation now proves the pressure formula in \eqref{eq:layerlaw}. In terms of the limiting layer mass density $q_a(y)=b_a(y)/(1-p)$, this density reads $\gamma\Gamma(2-p)^2 q_a(y)^2$, whose prefactor continues smoothly to $|\mathbb S^{d-1}|$ as $p\uparrow1$ ($s\downarrow d-2$). In terms of the exterior potential trace in \eqref{eq:tangentU}, the pressure density is $\Gamma(1+p)^2 b_0^2/\gamma$. For $d=2$ and $s=1$, this equals $b_0^2/8$, the coefficient found for the variation of the minimum Coulomb energy of a smooth conducting flat drop by Muratov, Novaga, and Ruffini \cite[Theorem~7, Eq.~(2.20)]{MNR} (their normal points out of the conductor, whereas positive wall motion here shrinks the admissible region).

By \eqref{eq:strictpressure}, any active wall satisfies $\int b_a^2>0$. Thus the boundary layer of thickness $h$ has mass asymptotic to a strictly positive multiple of $h^{1-p}$, even though the wall $\{t=0\}$ itself carries none.

\begin{proof}[Proof of Theorem~\ref{thm:phases}]
Lemma~\ref{lem:wellposed} provides the unique equilibrium measure. Equations~\eqref{eq:allresponse}, \eqref{eq:trace}--\eqref{eq:shape}, and \eqref{eq:strictpressure} identify its pressure and the parameter values for which the wall is active. For $s\le d-2$, the claim follows from \eqref{eq:wallpressure}. For $s>d-2$, the covering estimate after \eqref{eq:growth} excludes mass on the wall, \eqref{eq:tangentmu} gives the layer limit, and the evaluation of \eqref{eq:squareconstant} yields its pressure.
\end{proof}

\subsection{Single-sphere wall support in the coexistence phase}\label{sec:coexistence}

The lower end of the range $s<d-2$ possesses an additional rigidity property: when $s\le d-5$, the pressure on an active wall is uniformly distributed over a single sphere in the wall $\{t=0\}$, even during coexistence. We establish this fact before passing to the first-contact limit, where the distinction between a sphere and a thin annulus will matter.

\subsubsection*{A bound along a horizontal slice}

When $\lambda<n$, we may also average in the tangential directions alone. This remains valid even at a point on the wall $\{t=0\}$ and will rule out an atom on the symmetry axis.

\begin{lemma}\label{lem:tangential}
Let $\rho$ be a compactly supported equilibrium measure for the interaction $\mathcal E_s$ and a continuous external potential $V$ that is smooth near a support point $x$. Suppose that a small horizontal $n$-disk centered at $x$ is admissible and that $\lambda<n$. Then, writing $x=(y,t)$ and $z=(y',w)$,
\begin{equation}\label{eq:tangentbound}
 2\int\left(n-\lambda+\lambda\frac{(t-w)^2}{|x-z|^2}\right)
              |x-z|^{-\lambda}\dd\rho(z)
 \ \le\ \Delta_y V(x).
\end{equation}
In particular, $\mu_a$ has no atoms, even on the wall $\{t=0\}$, when $\lambda<n$.
\end{lemma}
\begin{proof}
Consider the uniform probability measure on a horizontal $n$-disk of radius $h$ centered at $x$ as a competitor in the first variation; it has finite energy since $s<n$. Thus the average of $2U^\rho+V$ over this disk is at least the equilibrium level, which in turn is at least its value at $x$ by lower semicontinuity. For each fixed $z$, the negative tangential Laplacian of $g_s(|x-z|)$ is precisely the integrand in \eqref{eq:tangentbound} without the factor of $2$; it is nonnegative, with no point mass when $t=w$ since $\lambda<n$. Hence the potential drop under averaging is nonnegative for each $z$. Dividing by $h^2/[2(n+2)]$ and applying Fatou's lemma as in Lemma~\ref{lem:force} yields the bound. On the diagonal, the same argument rules out atoms.
\end{proof}

\subsubsection*{Separation throughout the mixed phase}

When $\lambda\le n-2$, a single geometric fact allows us to extend the gap all the way back to first contact: the wall can transmit force only through a single sphere, so positive total force implies positive normal force at every point of contact with the wall. Write $A_C=R_{\rm sat}A$ for the threshold \eqref{eq:threshold} in the units of $C$ (Section~\ref{sec:units}).

\begin{theorem}\label{thm:slices}
Suppose that $-2<s\le d-5$ and $-R_{\rm free}<a<A_C$. At each occupied height $t$, the support of $\mu_a$ consists of a single sphere $|y|=r(t)$, possibly of radius zero. The radius $r(t)$ is continuous on the set of occupied heights and, at each positive radius, agrees locally with a $C^1$ function of height. In particular,
\[
 \mu_a|_{\{t=0\}}=p_a\sigma_{r(0)},\qquad p_a>0,\quad r(0)>0.
\]
Moreover, there is a positive gap between this sphere and all mass off the wall, uniform for $a$ in compact subintervals of $(-R_{\rm free},A_C)$.
\end{theorem}

\begin{proof}
We first note, without appealing to Part~3, that $A_C>0$ and that $\mu_a$ carries positive mass both on $\{t=0\}$ and in $\{t>0\}$. Indeed, for $\beta\ge1$ the wall minimizer in \eqref{eq:walllaw} is $\nu=\sigma_1$, and strict convexity of $w\mapsto g_s(\sqrt w)$ yields $\ell>2g_s(\sqrt2)+C=F_0(0,1)$, so $A>0$ in \eqref{eq:threshold}. For $-R_{\rm free}<a<A_C$, Theorem~\ref{thm:phases} guarantees $\mu_a\{t=0\}>0$; if $\mu_a\{t>0\}$ vanished, then $\mu_a$ would coincide with $\nu$ dilated by $R_{\rm sat}$, whose continuous effective potential violates \eqref{eq:frostman} on the symmetry axis when $a<A_C$ by \eqref{eq:threshold}.

Fix a height $t$ and regard $\Phi_a$ as a function of $u=|y|^2$. By rotational invariance, we may average each source over a sphere of radius $R\ge0$ at height $w$. We claim that the resulting function of $u$ is strictly convex. For $w\ne t$, let $V(r)$ denote the contribution of the averaged kernel, and set $q=(t-w)^2>0$. The standalone kernel calculation \eqref{eq:J}--\eqref{eq:lapJ} in Section~\ref{sec:sphere} shows that $\Delta_y V$ increases strictly with $r>0$; this argument remains valid for every $R\ge0$ and at $\lambda=n-2$, since the term $n(n+2)q^2$ in \eqref{eq:lapJ} remains positive. In fact, integration of the strict Laplacian inequality gives $(\Delta_y V)'(r)>0$. Hence
\[
  2\partial_u V(\sqrt u)=V'(r)/r
       =\int_0^1 z^{n-1}\Delta_y V(rz)\dd z,\qquad r=\sqrt u,
\]
has a strictly positive derivative in $u>0$. For $w=t$, letting $q\downarrow0$ shows that the contribution is convex, possibly taking the value $+\infty$ at $u=0$. The confining potential is affine in $u$. Since $\mu_a$ carries mass at more than one height, a strictly convex contribution is present for every $t$.

On compact sets away from the symmetry axis, the effective potential $\Phi_a$ is of class $C^2$, even at the wall $\{t=0\}$. Indeed, by the angular-cap estimate on spheres with $R$ bounded below, any ball of radius $h$ there has mass $O(h^{n-1})$, and since $\lambda<n-1$, the second derivatives of the kernel are integrable uniformly for $x$ in compact sets. By weak continuity and truncation, this also yields $C^2$ convergence on such compact sets as $a$ varies. In particular, $\partial_{uu}\Phi_a>0$ for $u>0$, where the pointwise equilibrium inequality holds by continuity. If two distinct radii at the same height belonged to $\supp\mu_a$, the effective potential would be at most $\ell_a$ at both and hence strictly smaller in between, which is impossible even if one of the radii is zero. Compactness yields continuity of the unique radius on the set of occupied heights, and at positive radii the implicit function theorem applied to $\partial_u\Phi_a=0$ gives the local $C^1$ regularity.

By Theorem~\ref{thm:phases}, the wall $\{t=0\}$ carries positive mass, and Lemma~\ref{lem:tangential} excludes a point mass at the origin; thus $r(0)>0$. Integrating \eqref{eq:interiorforce} over the interior component and canceling interior pairs yields
\begin{equation}\label{eq:wallforce}
 e'(a)=p_a\partial_t\Phi_a(r(0),0)>0,
\end{equation}
since the wall component exerts no normal force on itself and the normal derivative is constant along its sphere. To establish uniform separation, suppose that $a_j\to a$ in the mixed phase and that support points at positive heights converge to $(y,0)$. Lower semicontinuity under weak convergence, obtained by truncating the kernel from above, implies $\Phi_a(y,0)\le\ell_a$, and strict convexity forces $|y|=r(0)>0$. However, the normal derivative vanishes at those interior support points and converges to the strictly positive value in \eqref{eq:wallforce}, a contradiction.
\end{proof}

\Needspace{13\baselineskip}
\part{First contact}
\section{First contact with a ball}\label{sec:contact}

We now start from the free equilibrium and advance the wall a distance $w$ into its support. Three length scales enter the problem: the free radius is $1$, the cap depth is $w$, and the cap radius is asymptotic to $\sqrt{2w}$. In the ball case, one may rescale the depth and the radius separately, whereupon the interaction decouples along normal lines. On a sphere, however, even an infinitesimal normal displacement affects other points of the cap at leading order in the borderline case $s=d-4$, so a different rescaling will be needed there.

\subsection{The excess above the free energy}

We adopt trap coordinates $X=(y,z-1)$, so that the tangent plane at first contact is $z=0$ and admissibility means $z\ge w$. Throughout this section, we set
\[
 p=(d-s)/2,\quad L=\sqrt w,\quad H(Y)=1-|Y|^2/2,\qquad Y=y/L .
\]
In particular, $p$ may satisfy $p\le1$. We write $\omega$ for the free equilibrium probability measure of radius $1$, $C_{\rm f}$ for its trap coefficient as in Section~\ref{sec:units}, and
\[
 G(|X|)=2U^\omega(X)+C_{\rm f}|X|^2-\min_{\R^d}(2U^\omega+C_{\rm f}|\cdot|^2).
\]
The following properties of the unconstrained potential come from the standalone calculations in Sections~\ref{sec:beta} and~\ref{sec:sphere}, applied in source dimension $d$. For $0<p\le2$, setting $b=p-1$ in Lemma~\ref{lem:potential} shows that $G$ vanishes on $[0,1]$ and, near $r=1$, equals $(r^2-1)_+^{p+1}$ times a smooth positive factor by \eqref{eq:ballradial}. For $p>2$, the function $G$ is $C^2$ and has a unique, nondegenerate minimum at $r=1$ by the radial argument of Lemma~\ref{lem:branch}. The probability measure $\omega$ fills the ball for $p<2$ and is uniform on the sphere for $p\ge2$.

Let $\mu$ minimize the constrained energy. The existence, compactness, and force formula of Section~\ref{sec:variational} apply for all $-2<s<d$, and the exact expansion about $\omega$ reads
\begin{equation}\label{eq:capdecomp}
 \mathsf e(w)-\mathsf e(0)=\gamma\|\mu-\omega\|_{-p}^2+\int G(|X|)\dd\mu(X),
 \qquad
 \gamma=\frac{2^{2p-1}\pi^{d/2}\Gamma(p)}{\Gamma(k)} .
\end{equation}
The same formula gives the excess energy for any competitor. Here and below, in dimension $j$,
\[
 \|\zeta\|_{-b}^2=(2\pi)^{-j}\int_{\R^j}|\widehat\zeta(\xi)|^2|\xi|^{-2b}\dd\xi
\]
requires the Fourier transform to be a function with finite norm as written. This convention defines a Hilbert space of distributions for $b>0$; in particular, no nonzero polynomial belongs to this space, since its Fourier transform is supported at the origin. Formula \eqref{eq:capdecomp} follows from \eqref{eq:fourier}. By Cauchy--Schwarz, boundedness in this norm yields weakly convergent subsequences converging on all smooth compactly supported test functions. For positive measures, distributional convergence then implies vague convergence upon testing against smooth cutoffs supported on compact sets.

\subsection{A ball separates into normal columns}\label{sec:capball}

Suppose $0<p<2$. In the coordinates introduced above, the free equilibrium measure is
\[
 \dd\omega=B_p\left(z-\frac{|y|^2+z^2}{2}\right)_+^{1-p}\dd y\dd z,
 \qquad B_p=\frac{2^{1-p}\Gamma(k+1)}{\pi^{d/2}\Gamma(2-p)} .
\]
Here, a truncated power is understood to vanish when its argument is nonpositive. We set
\[
 S_w(y,z)=(y/L,z/w)=(Y,Z),\quad M_w=w^{n/2+2-p},\quad
 \omega_w=(S_w)_\#\omega/M_w,\quad \mu_w=(S_w)_\#\mu/M_w .
\]
The rescaled free measures converge vaguely to
$\dd\omega_0=B_p(Z-|Y|^2/2)_+^{1-p}\dd Y\dd Z$.
Indeed, the lower root of $Z-|Y|^2/2-w Z^2/2$ converges locally uniformly to $|Y|^2/2$, the derivative with respect to $Z$ at this root tends to $1$, and the edge power is integrable.

The first term in \eqref{eq:capdecomp} takes a particularly simple form. Changing Fourier variables, with $\eta$ dual to $Z$, yields
\begin{align}
 \frac{\mathcal E_s(\mu-\omega)}{w^{n/2+3}}
 &=\gamma\|\mu_w-\omega_w\|_{p,w}^2,\label{eq:colnorm}\\
 \|\zeta\|_{p,w}^2
 &:=(2\pi)^{-d}\int
 \frac{|\widehat\zeta(\xi,\eta)|^2}{(\eta^2+w|\xi|^2)^p}\dd\xi\dd\eta .\notag
\end{align}
The mass, the Fourier volume element, and the multiplier contribute factors of $M_w^2$, $w^{-n/2-1}$, and $w^{2p}$, respectively; their product accounts for the cancellation of $p$ in the exponent.

\begin{figure}[tb]
\centering
\includegraphics[width=.98\linewidth]{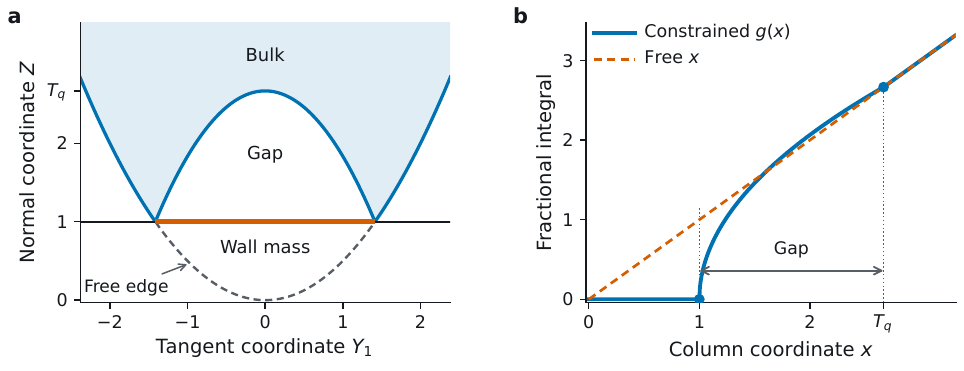}
\caption{First contact for $d=3$ and $s=0$, so that $q=1/2$ and $T_q=8/3$. \textbf{a} A section of the limiting measure through the normal axis. The dashed parabola marks the free boundary, and the heavy segment on $Z=1$ carries the wall mass. \textbf{b} The normalized fractional integral of an affected column. A single atom generates the curved segment from $1$ to $T_q$, beyond which the integral agrees with the unperturbed straight line.}\label{fig:columns}
\end{figure}

\subsubsection*{The limit problem}
Consider any sequence with bounded rescaled excess. Since $\|\cdot\|_{p,w}\ge\|\cdot\|_{-p}$ for $w\le1$, we may extract a subsequence converging to a limit $\mu_0-\omega_0$, where $\mu_0\ge0$ is supported on $\{Z\ge1\}$. Applying weak lower semicontinuity first with $w$ in the multiplier replaced by a fixed larger constant, and then passing to the limit via monotone convergence, gives
\begin{equation}\label{eq:collower}
 \liminf_{w\downarrow0}\|\mu_w-\omega_w\|_{p,w}^2
 \ge\|\mu_0-\omega_0\|_{p,0}^2
 =\|\mathcal I^p(\mu_0-\omega_0)\|_{L^2(\R^d)}^2 .
\end{equation}
The fractional integral $\mathcal I^p$ acts only in $Z$; on a single line it is given by
\[
 \mathcal I^p\tau(x)=\frac{1}{\Gamma(p)}\int_{u<x}(x-u)^{p-1}\dd\tau(u).
\]
For distributions supported on $\{Z\ge0\}$ with finite norm in \eqref{eq:collower}, inserting the damping factor $e^{-\epsilon(x-u)}$ in the kernel produces the multiplier $(\epsilon+i\eta)^{-p}$, which yields $L^2$ convergence by dominated convergence and Plancherel's theorem. Locally, this damped convolution converges to the stated one since both supports are bounded below. Conversely, for a compactly supported signed measure $\zeta$ with $\mathcal I^p\zeta\in L^2$, the equality of norms follows by taking the Fourier transform away from $\eta=0$.

Thus, it suffices to determine the optimal adjustment in a single column. For $h=H(Y)>0$, set $x=(Z-|Y|^2/2)/h$. In these coordinates, the wall lies at $x=1$ and the free column, per unit $\dd Y$, is $B_p h^{2-p}\dd\tau(x)$, where
\[
 \dd\tau(x)=x_+^{1-p}\dd x,\qquad
 \mathcal I^p\tau(x)=\Gamma(2-p)x_+ .
\]
Figure~\ref{fig:columns} illustrates this reduction for a three-dimensional logarithmic gas. We seek a nonnegative replacement $\tau_*$ supported on $[1,\infty)$ whose fractional integral $\mathcal I^p\tau_*$ is closest in squared $L^2$ distance to the profile $\Gamma(2-p)x_+$.

\begin{lemma}[The one-dimensional profile]\label{lem:column}
Write $g=\mathcal I^p\tau_*/\Gamma(2-p)$. The minimizer is unique and satisfies $g=0$ for $x<1$.
For $p\le1$, we have $g(x)=x$ for $x>1$, and the corresponding measures are
\[
 \dd\tau_*(x)=
 \begin{cases}
 [(x-1)_+^{1-p}+(1-p)(x-1)_+^{-p}]\dd x,&p<1,\\
 \dd\delta_1(x)+\mathbf1_{x>1}\dd x,&p=1 .
 \end{cases}
\]
For $1<p<2$, set $q=p-1$. Then
\begin{equation}\label{eq:Tcol}
 T_q=\frac{1+2q}{1-q^2},\qquad b_q=\frac{T_q}{(T_q-1)^q},\qquad
 g(x)=\begin{cases}
 b_q(x-1)^q,&1<x<T_q,\\
 x,&x\ge T_q .
 \end{cases}
\end{equation}
The minimizing column has an atom of mass $\Gamma(2-p)\Gamma(p)b_q$ at $x=1$, no mass in $(1,T_q)$, and density
\begin{equation}\label{eq:columndensity}
 (x-T_q)^{-q}\left(1-\frac{qT_q}{x-1}\right),\qquad x>T_q .
\end{equation}
In all three cases, the minimum squared error is
\begin{equation}\label{eq:Jcol}
 J_p:=\int_\R (g(x)-x_+)^2\dd x=
 \begin{cases}
 1/3,&0<p\le1,\\
 (1+2q)/[3(1-q)(1+q)^3],&1<p<2 .
 \end{cases}
\end{equation}
\end{lemma}

\begin{proof}
The portion of the line on $(0,1)$ is lost in any case. For $p\le1$, a beta integral verifies that the stated measures reproduce $x$ identically for $x>1$. For $p>1$, an atom at $x=1$ produces a power $(x-1)^q$; to match this power to the line up to their last intersection $T>1$, the coefficient must satisfy $b=T/(T-1)^q$. Minimizing the squared error with respect to $T$ (with $b$ given by this relation) requires
\begin{equation}\label{eq:colbalance}
 \int_1^T (x-1)^q[b(x-1)^q-x]\dd x=0 ,
\end{equation}
since the boundary contribution from the moving endpoint $x=T$ vanishes. Dividing by $(T-1)^{q+1}$ yields $T/(2q+1)=1/(q+1)+(T-1)/(q+2)$, and hence \eqref{eq:Tcol}.

We now verify that this fit arises from a positive measure and minimizes the functional among \emph{all} competitors. Define $v=(x-b_q(x-1)^q)\mathbf1_{x>T_q}$, extended by zero to the left. Since $qT_q<T_q-1$, the right derivative at $T_q$ is positive and $v$ is convex. By the beta integral, the semigroup identity for $\mathcal I^p$ gives
\[
 \tau_*=\Gamma(2-p)\big[\Gamma(p)b_q\delta_1+\mathcal I^{2-p}v''\big],
\]
where the second derivative is taken in the distributional sense. The measure $v''$ has an atom at $T_q$ of mass $1-qT_q/(T_q-1)>0$, which $\mathcal I^{2-p}$ maps to an integrable singularity. For the continuous part of $v''$, we evaluate
\[
 \int_{T_q}^x (x-y)^{-q}(y-1)^{q-2}\dd y
 =\frac{1}{(1-q)(x-1)}\left(\frac{x-T_q}{T_q-1}\right)^{1-q}
\]
via the substitution $z=(x-y)/(y-1)$. Combining the two contributions yields \eqref{eq:columndensity}.

Set $f=g-x_+$. On $(1,T_q)$, $f$ changes sign once from negative to positive by strict concavity and the fact that its left derivative at $T_q$ is negative. For $1<u<T_q$, the ratio $(x-u)_+^q/(x-1)^q$ is nondecreasing on $(1,\infty)$ and strictly increasing on $(u,\infty)$. Inserting this weight into \eqref{eq:colbalance} yields
\[
 \int_u^\infty (x-u)^q f(x)\dd x>0 .
\]
The integral vanishes at $u=1$ and throughout $[T_q,\infty)$. This is precisely the first-variation inequality for adding mass anywhere on $[1,\infty)$, with equality on the support of $\tau_*$. For $p\le1$, the corresponding integral vanishes identically on $[1,\infty)$. Pairing with any nonnegative competitor proves minimality by expanding the square. Equality of the fractional integrals $\mathcal I^p$ implies equality of the measures upon applying $\mathcal I^{2-p}$ and differentiating twice. Finally, \eqref{eq:colbalance} gives $J_p=T_q^3/3-T_q^2(T_q-1)/(2q+1)$ for $p>1$, which simplifies to \eqref{eq:Jcol}.
\end{proof}

Define $\mu_*$ from $\omega_0$ by making these replacements in every column with $h>0$ and leaving all other columns unchanged. Then $\mathcal I^p(\mu_*-\omega_0)$ equals $B_p\Gamma(2-p)h f(x)$ in the affected columns and vanishes elsewhere; in particular, it is bounded and compactly supported. The same first-variation inequality remains valid even for competitors that are singular in $Y$. Indeed, the one-sided integrals of the two positive measures $\mu_0$ and $\mu_*$ are locally finite measures obtained by convolution in $Z$, and their difference has an $L^2$ density by \eqref{eq:collower} and the construction of $\mu_*$. Pairing $\mathcal I^p(\mu_*-\omega_0)$ with $\mathcal I^p(\mu_0-\mu_*)$ transfers the one-sided operator to the first factor as its formal adjoint, acting in the reverse direction in $Z$. Fubini's theorem applies on compact sets since $\mu_0$ and $\mu_*$ are supported on $\{Z\ge1\}$ and the kernel is locally integrable in $Z$. The resulting function is nonnegative on $\{Z\ge1\}$ and vanishes $\mu_*$-almost everywhere. Expanding the square and applying the same inversion argument establishes uniqueness. Consequently, \eqref{eq:collower} yields the lower bound with coefficient
\begin{equation}\label{eq:Kball}
 K_{d,s}=\gamma [B_p\Gamma(2-p)]^2 J_p\int_{\R^n}H_+^3\dd Y,\qquad
 \int_{\R^n}H_+^j\dd Y=(2\pi)^{n/2}\frac{\Gamma(j+1)}{\Gamma(j+1+n/2)}
 \quad(j>0).
\end{equation}
For $d=2$ and $s=0$, this gives $64\sqrt2/(105\pi)$ at exponent $7/2$, in agreement with the exact planar solution \cite[Remark~1, Eq.~(2.7)]{ByunGinibre}.
\subsubsection*{Returning the columns to the ball}
Two issues remain: the limiting column has infinite mass, and the true lower boundary is curved. We first localize the \emph{perturbation} of the measure while keeping its low moments fixed, which prevents an energy penalty at low frequencies in \eqref{eq:colnorm}.

Write $\theta=\tau_*-\tau=\Gamma(2-p)(\mathcal I^{2-p} f)''$. Beyond twice the support radius of $f$, differentiating the kernel shows that the density of $\theta$ is $O(x^{-1-p})$, while the primitive $\mathcal I^{2-p} f$ and its derivative are $O(x^{1-p})$ and $O(x^{-p})$, respectively. Integration by parts therefore shows that $\theta$ has zero total mass and, for $p>1$, zero first moment. When $p=1$, the perturbation $\theta$ is already compactly supported.

For $p\ne1$, we truncate $\theta$ at a large radius $R$ and restore these vanishing moments by adding smooth densities supported on $[R,3R]$: a single fixed bump function in $x/R$ for $p<1$, and two with distinct means for $p>1$. By the tail estimate, their amplitudes are $O(R^{-1-p})$. Since the unperturbed density on $[R,3R]$ has order $R^{1-p}$, the resulting perturbation $\theta_R$ satisfies $\tau+\theta_R\ge0$ for sufficiently large $R$. Moreover,
\begin{equation}\label{eq:tailcol}
 \|\mathcal I^p(\theta_R-\theta)\|_2^2=O(R^{-1}) .
\end{equation}
Indeed, the error has density $R^{-1-p}W_R(x/R)$, where $|W_R(u)|\le K\mathbf1_{u\ge1}u^{-1-p}$ and $W_R$ shares the same vanishing moments. For $x>2$, the contribution to $\mathcal I^p W_R(x)$ from $u>x/2$ is $O(1/x)$. On $u\le x/2$, expanding $(x-u)^{p-1}$ around $u=0$ to degree $j=0$ for $p<1$ and $j=1$ for $p>1$ bounds the integrated remainder by
\[
 K x^{p-2-j}\int_1^{x/2}u^{j-p}\dd u=O(x^{-1}).
\]
The polynomial terms satisfy the same bound upon replacing their moments with the negatives of the tail moments. Thus $\mathcal I^p W_R$ is bounded in $L^2(\R)$ uniformly in $R$, which yields \eqref{eq:tailcol} by scaling. For $p=1$, we simply set $\theta_R=\theta$.

Now fix $R$. In every column intersected by the wall, we replace $|Y|^2/2$ and $h$ by
\[
 e_w(Y)=(1-\sqrt{1-w|Y|^2})/w,\qquad h_w=1-e_w(Y)>0 .
\]
In the coordinate $x=(Z-e_w)/h_w$, and after factoring out $B_p h_w^{2-p}$, the unperturbed density for $0<x<4R$ is
\[
 x^{1-p}\left(\sqrt{1-w|Y|^2}-w h_w x/2\right)^{1-p}.
\]
We replace this density on $(0,4R)$ by $\tau+\theta_R$, and match the mass (and, if $p>1$, the first moment) of this replacement to those of the unperturbed column on $(0,4R)$ using the same bump construction supported on $[3R,4R]$. These corrections are of size $O_R(w)$ uniformly in $Y$. For sufficiently small $w$, the resulting column remains nonnegative, lies above the wall, and is supported inside the ball. Outside the modified region, we keep the free equilibrium measure unchanged.

In these coordinates, the perturbation differs from $\theta_R$ by a density bounded by $K_R w x^{1-p}$ on $(0,4R)$ with the indicated vanishing moments. Its fractional integral $\mathcal I^p$ has $L^2$ norm $O_R(w)$ by beta integration on bounded intervals and the same Taylor estimate on the tail (using only the zero-mass condition when $p=1$). The resulting probability measure incurs zero $G$-cost. By \eqref{eq:colnorm}, we may bound its interaction energy from above by setting $w=0$ in the multiplier. Integrating over columns bounds the rescaled excess by
\[
 \gamma B_p^2\int_{\{h_w>0\}}h_w^3
 \left(\|\mathcal I^p\theta_R\|_2+O_R(w)\right)^2\dd Y .
\]
Here the integration domain $\{h_w>0\}$ is restricted to the projection of the ball. The finiteness of this norm also ensures that the competitor has finite energy, since the Gaussian integrals of the perturbation and the free equilibrium measure control those of their sum by the triangle inequality at high frequencies in \eqref{eq:gaussianpositivity}. Letting $w\downarrow0$ and then $R\to\infty$ proves the upper bound in \eqref{eq:Kball}. Finally, uniqueness in the limit problem implies that $\mu_w\to\mu_*$ vaguely for the full family.

\section{First contact with a spherical gas}\label{sec:capsphere}

Let $p\ge2$ and $c=1/|\mathbb S^{d-1}|$. In the rescaled coordinates $Y=y/L$ and $Z=z/L$, the lower hemisphere has height and mass element
\begin{equation}\label{eq:oldcap}
 Z=b_L(Y)=\frac{1-\sqrt{1-L^2|Y|^2}}{L},\qquad
 L^n c_L(Y)\dd Y=\frac{L^n c}{\sqrt{1-L^2|Y|^2}}\dd Y .
\end{equation}
The wall lies at $Z=L$. Shifting this surface vertically by a physical distance $w u_L(Y)$ produces an admissible configuration whenever $u_L\ge 1-b_L/L$; in particular, $u_L\ge H$ suffices. For uniformly bounded displacements $u_L$ supported on a common compact set and converging to $u$ almost everywhere, the displaced measure $\widetilde\mu$ satisfies
\begin{equation}\label{eq:liftcost}
 \lim_{L\downarrow0}\frac{\mathcal E_s(\widetilde\mu-\omega)}{L^{2n-s+2}}
 = c^2\iint \frac{u(Y)u(Y')}{|Y-Y'|^{s+2}}\dd Y\dd Y' .
\end{equation}
Indeed, expanding the square yields a mixed difference of four kernels. After factoring out the length scale $L^{-s}$ (the additive logarithmic constant cancels), the two displacement increments are $L u_L$ and $L u_L'$. Dividing by $L^2$ and applying the fundamental theorem of calculus twice, we see that the mixed derivative converges to $-\partial_{ZZ}g_s(|(Y-Y',0)|)=|Y-Y'|^{-s-2}$. Its absolute value along the increments is bounded by $K|Y-Y'|^{-s-2}$, which is integrable because $s+2\le n-1$.

\subsubsection*{The first spherical exponent, $p=2$}
The free potential remains constant inside the ball, so the interaction on the right-hand side of \eqref{eq:liftcost} selects the optimal displacement. Write $\Lambda=(-\Delta_Y)^{1/2}$ and set
\[
 R_0^2=\frac{2(n+1)}n,\qquad
 a_n=\frac{3\sqrt\pi\,\Gamma((n+1)/2)}{2\Gamma(n/2)},\qquad
 \varphi(Y)=\frac{(R_0^2-|Y|^2)_+^{3/2}}{a_n R_0^2}.
\]
Then the leading coefficient at order $L^{n+5}$ is
\begin{equation}\label{eq:Kfour}
 K_{d,s}=\frac{\gamma c^2}{4}\int\varphi H\dd Y .
\end{equation}

To see how this function arises, set $u=\Lambda\varphi$. The power formula of Dyda \cite[Theorem~1, Eq.~(5)]{Dyda}, with the opposite sign convention for the operator and parameters $1$ and $3/2$, gives
\[
 u(Y)=1-\frac{n+1}{n}\frac{|Y|^2}{R_0^2}=H(Y)\quad (|Y|<R_0).
\]
Outside this disk, $u$ is a negative constant multiple of $\int\varphi(V)|Y-V|^{-n-1}\dd V$; hence it increases radially to $0$ and satisfies $u(Y)=O(|Y|^{-n-1})$. By the symmetric difference representation of $\Lambda$ and the regularity $\varphi\in C^{1,1/2}$, the function $u$ is continuous across the boundary $\{|Y|=R_0\}$. Consequently, $u\ge H$ everywhere.
We choose $u_L=u\mathbf1_{|Y|\le B}$ in \eqref{eq:liftcost} for a fixed $B>R_0$, replacing $u_L$ on $\{|Y|<R_0\}$ by $1-b_L/L=H+O_B(L^2)$. This places those particles directly on the wall without changing the limit; it raises the excluded cap and lowers an adjoining annulus, so the contact disk in this comparison is larger than the cap cut by the wall. The potential cost from $G$ is $O_B(L^n w^3)=o(L^{n+5})$. Letting $B\to\infty$ in the interaction using the decay of $u$, and noting that the Fourier transform of $|Y|^{1-n}$ is $(\gamma/4)|\xi|^{-1}$ by Gaussian integration, we obtain the upper bound $(\gamma c^2/4)\int u\varphi\dd Y$, which equals \eqref{eq:Kfour}.

A lower bound must also allow tangential motion and splitting of the mass. We center the normal coordinate at the wall and set
\[
 S_L(y,z)=(y/L,(z-w)/L),\qquad \zeta_L=L^{-n-1}(S_L)_\#(\omega-\mu).
\]
The interaction in \eqref{eq:capdecomp} becomes $\gamma L^{n+5}\|\zeta_L\|_{-2}^2$. For any nonnegative $\psi\in C_c^\infty(\R^n)$, we introduce the odd extension
\[
 F(Y,Z)=-Z\,e^{-|Z|\Lambda}\psi(Y).
\]
Because the Poisson kernel is positive, $F\le0$ on $\{Z\ge0\}$. Since $\Delta F=2\operatorname{sgn}(Z)\Lambda e^{-|Z|\Lambda}\psi$ with no jump in the first derivative across $Z=0$, Plancherel's theorem gives
\[
 \|\Delta F\|_2^2=4\int\psi\Lambda\psi\dd Y .
\]
Multiplying $F$ by a nonnegative smooth cutoff equal to $1$ on the ball $B_B$ of radius $B$ and vanishing outside $B_{2B}$ produces a function $F_B$ such that $\Delta F_B\to\Delta F$ in $L^2$ as $B\to\infty$. Indeed, at large distance $r$, the Poisson formula yields $F=O(r^{1-n})$ and $\nabla F=O(r^{-n})$, where $n\ge2$. Smooth approximation in both the uniform and second-order Sobolev norms justifies the duality pairing with the continuous test function $F_B$.

For fixed $B$ such that $\supp\psi\subset B_B$, the unperturbed sphere in this window satisfies $Z=-LH(Y)+O_B(L^3)$. Since $F_B\le0$ on the support of the constrained minimizer,
\[
 \liminf_{L\downarrow0}\|\zeta_L\|_{-2}\|\Delta F_B\|_2
 \ \ge\ \liminf_{L\downarrow0}\int F_B\dd\zeta_L
 \ \ge\ c\int H\psi\dd Y .
\]
First letting $B\to\infty$ and then choosing $\psi$ to be nonnegative mollifications of $\varphi$, we obtain the lower bound \eqref{eq:Kfour}, since $\int H\varphi\dd Y=\int\varphi\Lambda\varphi\dd Y>0$.

\subsubsection*{A radial restoring force, $p>2$}
Set $D=G''(1)/2>0$, define $S_L(y,z)=(y/L,z/L)$, and let
$\mu_L=L^{-n}(S_L)_\#\mu$ and $\omega_L=L^{-n}(S_L)_\#\omega$. Then
\begin{equation}\label{eq:capiso}
 \mathcal E_s(\mu-\omega)=\gamma L^{n+2p-1}\|\mu_L-\omega_L\|_{-p}^2,
 \qquad \omega_L\ \longrightarrow\ c\dd Y\,\delta_0(\dd Z)
 \quad\text{vaguely}.
\end{equation}
On compact sets, expanding about the lower hemisphere yields $G(|X|)\ge c_0 L^2(Z-b_L)^2$ for some $c_0>0$ and sufficiently small $L$. For $Z\ge L$, this refines to
\begin{equation}\label{eq:verticalpenalty}
 G(|X|)\ \ge\ (D-o(1))L^4(H(Y)-o(1))_+^2 ,
\end{equation}
since $|X|-1=-(1+o(1))L(Z-b_L)$ there.

For $2<p<5/2$, we choose $u_L=(1-b_L/L)_+$ in \eqref{eq:liftcost}, extended by zero outside the projected sphere. The interaction is $O(L^{n+2p+1})=o(L^{n+4})$, while the expansion of $G$ yields the upper bound at order $L^{n+4}$ with coefficient
\begin{equation}\label{eq:Ksoft}
 K_{d,s}=Dc\int H_+^2\dd Y .
\end{equation}
Conversely, an excess of order $L^{n+4}$ forces $\|\mu_L-\omega_L\|_{-p}^2=O(L^{5-2p})\to0$, so the limit in \eqref{eq:capiso} holds for $\mu_L$ as well. Integrating \eqref{eq:verticalpenalty} against $\mu_L$ over a compact neighborhood of $\{|Y|\le\sqrt2,\,Z=0\}$ yields the matching lower bound.
\subsection{Opening a hole in the tangent plane}\label{sec:capcell}

For $p\ge5/2$, the two terms in \eqref{eq:capdecomp} allow the tangential density to vary at leading order. Set
\[
 \alpha=p-\tfrac12=(n-s)/2,\qquad
 b_p=\frac{\Gamma(p-1/2)}{2\sqrt\pi\,\Gamma(p)} .
\]
For a nonnegative Radon measure $\rho$ on $\R^n$, write $\theta=\rho-c\dd Y$ and require $\|\theta\|_{-\alpha}<\infty$. At order $L^{n+2p-1}$, the leading coefficient is
\begin{equation}\label{eq:Kcell}
 K_{d,s}=\min_\rho
 \left\{\gamma b_p\|\theta\|_{-\alpha}^2+\mathcal V_p(\rho)\right\},\qquad
 \mathcal V_p(\rho)=
 \begin{cases}
 D\int H_+^2\dd\rho,&p=5/2,\\
 0,&p>5/2,\ \rho\{H>0\}=0,\\
 +\infty,&\text{otherwise}.
 \end{cases}
\end{equation}
Thus, at the critical exponent $p=5/2$, particles retained in the projected cap incur a quadratic penalty, whereas for $p>5/2$ the projected cap must be vacated completely. This formula characterizes the leading coefficient through a lower-dimensional minimization problem.

The minimum exists and is strictly positive. Indeed, a feasible competitor is obtained by transporting the constant density from the disk $\{H>0\}$ to a bounded density on a surrounding annulus; the resulting difference has zero total mass and finite norm because $\alpha<n/2+1$. Any minimizing sequence admits a weakly convergent subsequence in the normed distribution space, so the corresponding measures converge vaguely along that subsequence. Both terms are lower semicontinuous, strict convexity ensures uniqueness, and the trivial configuration $\theta=0$ has strictly positive cost.

\subsubsection*{Lower bound}
A bounded excess after division by $L^{n+2p-1}$ yields weak compactness in \eqref{eq:capiso} together with $\int G\dd\mu_L=O(L^{2p-1})$, where $G$ is evaluated in the original coordinates. The lower bound $c_0 L^2(Z-b_L)^2$ implies that any limit point of $\mu_L$ is supported on $\{Z=0\}$, so it takes the form $\rho\otimes\delta_0$. Fourier integration in the normal variable gives
\[
 \|\theta\otimes\delta_0\|_{-p}^2=b_p\|\theta\|_{-\alpha}^2,\qquad
 \frac1{2\pi}\int_\R\frac{\dd\eta}{(|\xi|^2+\eta^2)^p}=b_p|\xi|^{-2\alpha}.
\]
In particular, $\widehat\theta$ is a function because $\widehat\theta\otimes 1$ is. Inequality \eqref{eq:verticalpenalty} yields the penalty in \eqref{eq:Kcell} when $2p-1=4$ and forces $\rho\{H>0\}=0$ when $2p-1>4$, which proves the lower bound.

\subsubsection*{Localizing a change of density}
We now justify restricting \eqref{eq:Kcell} to compactly supported perturbations of zero total mass, a step that is needed when the weight is singular at zero frequency. Let $\chi\in C_c^\infty(\R^n)$ satisfy $0\le\chi\le1$, $\chi=1$ on the unit ball, and $\chi=0$ outside the ball of radius $2$, and let $\psi$ be a smooth probability density supported in $\{3<|Y|<4\}$. Set $\chi_R=\chi(\cdot/R)$, $\psi_R=R^{-n}\psi(\cdot/R)$, and
\[
 \theta_R=\chi_R\theta-m_R\psi_R\dd Y,\qquad
 m_R=\langle\theta,\chi_R\rangle .
\]
Duality and scaling yield $|m_R|\le K R^{n/2-\alpha}\|\theta\|_{-\alpha}$. Thus $\rho_R=c\dd Y+\theta_R$ is nonnegative for sufficiently large $R$, as the density correction on the outer annulus tends uniformly to $0$. Moreover, $\theta_R$ agrees with $\theta$ on $B_R$ and has zero total mass.

We claim that $\|\theta_R-\theta\|_{-\alpha}\to0$ as $R\to\infty$. Write $T_R\theta=\theta_R$ and introduce the homogeneous norm $\|f\|_{\dot H^\alpha}^2=(2\pi)^{-n}\int |\xi|^{2\alpha}|\widehat f(\xi)|^2\dd\xi$. The adjoint operator is
\[
 T_R^*f=\chi_R\left(f-\int f\psi_R\dd Y\right).
\]
Since $(T_R^*f)(R\,\cdot)=T_1^*(f(R\,\cdot))$, the scaling factors on both sides of the norm estimate cancel, and it suffices to bound $T_1^*$ uniformly on test functions.

Split $f=f_<+f_>$ at frequency $|\xi|=1$. For $|\xi|\le1$, the expression
\[
 e^{iY\cdot\xi}-\int e^{iV\cdot\xi}\psi(V)\dd V
\]
is $O(|\xi|)$ on $\supp\chi$, as are its $Y$-derivatives of any fixed positive order. Thus, for an integer $j>\alpha$,
\[
 \|T_1^*f_<\|_{H^j}
 \le K\int_{|\xi|\le1}|\xi|\,|\widehat f(\xi)|\dd\xi
 \le K\left(\int_{|\xi|\le1}|\xi|^{2-2\alpha}\dd\xi\right)^{1/2}
       \|f\|_{\dot H^\alpha}.
\]
The integral converges because $\alpha=(n-s)/2<n/2+1$. At high frequencies, multiplication by $\chi$ is bounded on $H^\alpha$ and $\bigl|\int f_>\psi\dd Y\bigr|\le\|f_>\|_2\|\psi\|_2$, whence
\[
 \|T_1^*f_>\|_{\dot H^\alpha}\le K\|f_>\|_{H^\alpha}
 \le K2^{\alpha/2}\|f\|_{\dot H^\alpha}.
\]
Duality therefore yields $\|T_R\theta\|_{-\alpha}\le K\|\theta\|_{-\alpha}$ with a constant $K$ independent of $R$.

It remains to verify convergence on a dense subclass. Distributions whose Fourier transforms are smooth and supported in compact annuli are dense by truncation and approximation in the weighted Fourier space. For any such $\theta$, the inverse transform is rapidly decaying and has integral zero, so $m_R=-\int(1-\chi_R)\theta\dd Y$ decays faster than any power of $R$. Consequently, the error $e_R=T_R\theta-\theta$ tends to zero in $L^2$ and in absolute first moment, as the compensating bump contributes only $O(R|m_R|)$ to that moment. Since $\int e_R\dd Y=0$, we have $|\widehat e_R(\xi)|\le|\xi|\,\||Y|e_R\|_1$, and splitting again at frequency $|\xi|=1$ gives
\[
 \|e_R\|_{-\alpha}^2\le K\left(\||Y|e_R\|_1^2+\|e_R\|_2^2\right)\longrightarrow0 .
\]
The uniform operator bound on $T_R$ extends the convergence to every $\theta$ of finite norm.

\subsubsection*{Recovery on the sphere}
Fix such a truncation and choose $B>4R+2$. On the lower hemisphere, we replace $c_L\dd Y$ on $\{|Y|\le B\}$ in \eqref{eq:oldcap} by
\[
 \dd\rho_R+\left(\int_{|Y|\le B}(c_L-c)\dd Y\right)\psi_R\dd Y,
 \qquad Z=\max\{b_L(Y),L\},
\]
retaining the common mass factor $L^n$ and leaving the remainder of the sphere unchanged. In these coordinates, the added mass is nonnegative, of order $O_B(L^2)$, and restores the exact total mass. For $p>5/2$, the modified measure remains on the sphere because $b_L\ge L$ for $|Y|\ge\sqrt2$. For $p=5/2$, the radial cost divided by $L^{n+4}$ converges to $D\int H_+^2\dd\rho_R$ by uniform expansion on the patch.

The rescaled interaction converges to $\gamma b_p\|\theta_R\|_{-\alpha}^2$. To verify this, we express it as the signed pair integral over the fixed patch $\{|Y|\le B\}$, on which the perturbation has zero total mass. For $s<0$, the kernel is continuous. For $s\ge0$, observe that the Euclidean distance between points lifted to the sphere is at least $|Y-Y'|$, and that the positive part of the planar kernel is integrable with respect to the product measure $(\rho_R+\mathbf1_{|Y|\le B}\dd Y)^{\otimes 2}$. Indeed, by \eqref{eq:gaussianpositivity} and Fourier integration in dimension $n$, the signed norm controls the positive Gaussian forms of $\theta_R$; adding a bounded background on the patch preserves integrability for Gaussian parameters above $1$ by Cauchy--Schwarz. This yields the required local integrability, including in the logarithmic case $s=0$, so dominated convergence applies to the pair integral. Letting $R\to\infty$ establishes \eqref{eq:Kcell} and the energy assertion of Theorem~\ref{thm:cap}. Finally, the uniqueness argument implies that the rescaled equilibrium measures converge vaguely to $\rho\otimes\delta_0$, where $\rho$ is the minimizer of \eqref{eq:Kcell}.

\section{From work to pressure at first contact}\label{sec:worktopressure}

Sections~\ref{sec:contact} and~\ref{sec:capsphere} establish the work asymptotics in \eqref{eq:firstlaw} across the entire range $-2<s<d$. We now deduce the total-force asymptotics for all $-2<s<d$ and identify the spatial pressure limit for $p\le2$ ($s\ge d-4$), leaving the spherical pressure regimes $p>2$ to Section~\ref{sec:caprings}.

\subsection{The total force}\label{sec:cappressure}

An asymptotic equivalence for the energy alone does not justify differentiation. To recover the force, we compare nearby wall positions via maps that preserve the free surface. The crucial point is to transport the \emph{difference} from the free equilibrium, whose energy is small.

In coordinates $X=(y,x_d)$, we parametrize the wall position as $x_d=\tanh t=-1+w$ and define
\[
 q_h(X)=\cosh h+x_d\sinh h,\qquad
 F_h(X)=\frac{(y,x_d\cosh h+\sinh h)}{q_h(X)}.
\]
For small $|h|$, the map $F_h$ is smooth on a common neighborhood of all supports and sends the wall at $t$ to that at $t+h$. It satisfies
\[
 1-|F_h(X)|^2=\frac{1-|X|^2}{q_h(X)^2},\qquad
 \det DF_h=q_h^{-d-1},\qquad
 (F_h)_\#(a_h\omega)=\omega ,
\]
where $a_h=q_h^{-(s+3)}$ for $p<2$ and $a_h=q_h^{-n}$ for $p\ge2$; the last identity follows from the explicit ball density when $p<2$ and from the surface Jacobian $q_h^{-n}$ on the sphere when $p\ge2$.

Set $\mathcal B(t)=\mathsf e(1+\tanh t)-\mathsf e(0)$ and $\zeta=\mu-\omega$. A competitor at wall position $t+h$ is given by
\[
 \widetilde\mu_h=\frac{(F_h)_\#(a_h\mu)}{1+m_h},\qquad
 m_h=\int a_h\dd\zeta,\qquad
 \widetilde\mu_h-\omega=\frac{(F_h)_\#\big(a_h(\zeta-m_h\omega)\big)}{1+m_h}.
\]
We show that the excess energy of $\widetilde\mu_h$ has a second $h$-derivative bounded in absolute value by $K\mathcal B(t)$ for $|h|\le h_0$ and all sufficiently negative $t$. For the field term in \eqref{eq:capdecomp}, the first two $h$-derivatives of $G(|F_h(X)|)$ are bounded by $K G(|X|)$: near the sphere, this follows from the factorization of $1-|F_h|^2$ and the vanishing orders of $G$ established above, while away from the sphere it follows by compactness since the free ball is preserved. Moreover, the factors $a_h$ and $(1+m_h)^{-1}$ and their derivatives in $h$ are uniformly bounded.

For the interaction term, we use the inhomogeneous norm $H^{-p}$ with squared weight $(1+|\xi|^2)^{-p}$, which satisfies
\[
 \|\zeta\|_{H^{-p}}\le\|\zeta\|_{-p},\qquad
 \|\omega\|_{H^{-p}}<\infty,\qquad
 |\partial_h^j m_h|\le K\|\zeta\|_{-p}\quad(0\le j\le2).
\]
The middle assertion follows from the Gaussian representation at high frequencies and finite mass at low frequencies, while the last follows by testing against a smooth cutoff. It therefore suffices to bound the bilinear forms with kernels
\begin{equation}\label{eq:transportkernel}
 \partial_h^j\left[a_h(X)a_h(X')g_s(|F_h(X)-F_h(X')|)\right],
 \qquad 0\le j\le2,
\end{equation}
by $K\|\sigma\|_{H^{-p}}\|\eta\|_{H^{-p}}$ for pairs of measures supported on the common compact set.

We now prove this bilinear estimate. Insert smooth cutoffs in both variables and change to coordinates $X$ and $v=X'-X$. On $\{|v|\asymp r\le1\}$, the derivatives of the kernel of any fixed orders in $X$ and order $l$ in $v$ are $O(r^{-s-l})$ for $s\ne0$, uniformly in $h$, since $|F_h(X+v)-F_h(X)|/|v|$ is smooth and strictly positive in $X$, direction $v/|v|$, and radius $|v|$ near zero. A smooth dyadic partition and integration by parts in $X$ and $v$ yield, for arbitrarily large $M$, the Fourier bound
\[
 K_M\langle \eta_1\rangle^{-M}
 \sum_{r=1,1/2,\ldots} r^{d-s}(1+r|\eta_2|)^{-M}
 \le K'_M\langle\eta_1\rangle^{-M}\langle\eta_2\rangle^{-2p},
 \qquad \langle u\rangle=(1+|u|^2)^{1/2}.
\]
The smooth part away from $v=0$ obeys the same bound. For $s=0$, we split off $-\log|v|$ multiplied by a smooth factor; the remainder obeys the displayed estimate directly, while a compactly cut-off logarithm has Fourier decay $O(\langle\eta_2\rangle^{-d})$, as follows by applying the annular estimate to its gradient (of order $|v|^{-1}$) and dividing by $|\eta_2|$ at high frequencies. Multiplication by a smooth factor preserves this bound by convolution.

In terms of the original frequencies $\xi$ and $\xi'$, this gives a factor $\langle\xi+\xi'\rangle^{-M}\langle\xi'\rangle^{-2p}$. Multiplying by $\langle\xi\rangle^p\langle\xi'\rangle^p$ leaves an integrable majorant in $\xi+\xi'$ for sufficiently large $M$, so Cauchy--Schwarz and convolution yield the bilinear estimate. To pass from smooth densities to the actual measures, we convolve each measure with a compactly supported smooth probability density at scale $\epsilon$, which converges in $H^{-p}$. The kernels averaged against the two mollifiers converge pointwise off the diagonal (and on the diagonal as well if $s<0$), and on our compact set they are bounded in absolute value by $C(1+|g_s(|X-X'|)|)$, by scaling within $O(\epsilon)$ of the diagonal and by the uniform bi-Lipschitz bound outside. This majorant is integrable with respect to the product of the positive measures by finite energy and the Gaussian comparison in Section~\ref{sec:variational}, which also justifies the two differentiations under the integral sign. Substituting $\zeta-m_h\omega$ into both arguments now proves the desired second-derivative bound via \eqref{eq:capdecomp}.

At $h=0$, the comparison is an equality, so the first derivatives agree by \eqref{eq:allresponse}, and Taylor's inequality yields
\[
 \mathcal B(t+h)\le \mathcal B(t)+h\mathcal B'(t)+Kh^2\mathcal B(t).
\]
For fixed $h\ne0$, the energy asymptotics give $\mathcal B(t+h)/\mathcal B(t)\to e^{2\chi h}$ as $t\to-\infty$. Dividing the inequality by $h\mathcal B(t)$ for both signs of $h$ gives $(e^{2\chi h}-1)/h-Kh\le\liminf_{t\to-\infty}\mathcal B'(t)/\mathcal B(t)$ for $h>0$ and $\limsup_{t\to-\infty}\mathcal B'(t)/\mathcal B(t)\le(e^{2\chi h}-1)/h+K|h|$ for $h<0$. Letting $h\to0$ yields $\mathcal B'(t)/\mathcal B(t)\to2\chi$. Since $\dd w/\dd t=w(2-w)$, the force assertion in \eqref{eq:firstlaw} follows.

\subsection{A sharp comparison with the excluded cap}\label{sec:sharp}

For $0<p\le1$, the quadratic (squared-density) dependence appears directly in the charge adjacent to the wall, yielding a useful lower bound already at \emph{finite} penetration. By sweeping only the excluded free charge onto the admissible half-space while preserving its potential there, we obtain a measure that need not solve the constrained problem; nevertheless, on the portion of the wall intersecting the free ball, its contribution to the pressure provides a lower bound that accounts for the full force in the limit.

Keeping the free radius equal to one, let $0<w<2$. Write $t=z-w$ and denote by $\omega(\dd y,\dd t)$ the free equilibrium measure in these translated coordinates. Set
\[
 q_w(y)=
 \begin{cases}
 \Gamma(1-p)b_{-1+w}(y),&0<p<1,\\
 \dd\mu^{\rm w}_{-1+w}/\dd y,&p=1.
 \end{cases}
\]
The density at $p=1$ is bounded by \cite[Theorem~1.1(b)]{Coulomb}. We claim that almost everywhere on the open disk $|y|^2<2w-w^2$,
\begin{equation}\label{eq:sweepbound}
 \frac{\dd\Pi^{\rm f}_w}{\dd y}=\gamma q_w^2,\qquad
 q_w(y)\ \ge\ \frac{2}{|\mathbb S^{d-1}|\Gamma(p)}
 \int_{u>0}\frac{u^p}{(|y-y'|^2+u^2)^{d/2}}\,\dd\omega(y',-u).
\end{equation}
The integral on the right-hand side extends over the excluded cap, with $u$ denoting the distance below the wall. Outside this disk, we still have $\dd\Pi^{\rm f}_w/\dd y\ge\gamma q_w^2$.

\subsubsection*{Comparison of potentials}
Let $\ell_{\rm f}$ and $\ell_a$ be the free and constrained equilibrium levels in the same units, set $c_*=(\ell_a-\ell_{\rm f})/2$, and let
\[
 D_0=U^\omega+c_*-U^\mu .
\]
Then $D_0\ge0$ everywhere, with equality on the admissible part of the free ball. For $p=1$, this is the comparison used in the proof of \cite[Theorem~1.1(c)]{Coulomb}. For $p<1$, the equilibrium inequalities yield $D_0\ge0$ on $\supp\mu$. We first verify that $c_*\ge0$. Otherwise, by boundedness of the potentials, $U^\omega-(1+\epsilon)U^\mu\ge0$ on $\supp\mu$ for some $\epsilon>0$. This inequality extends to the entire space: a negative minimum outside $\supp\mu$ is impossible, since upon averaging against $Q_r$ with $r$ smaller than the distance to $\supp\mu$, the potential $U^\mu$ remains unchanged while $U^\omega$ can only decrease; moreover, the average would strictly exceed the minimum because the difference vanishes at infinity. However, $U^\omega/U^\mu\to1$ at infinity, a contradiction. The same minimum principle applied to $D_0$ then ensures $D_0\ge0$ everywhere, and the reverse inequality on the admissible part of the free ball follows from the equilibrium inequalities.

For $p<1$, replace each excluded free particle at $(y',-u)$ by the translated density $P_u(y-y',t)$ in \eqref{eq:sweeping}, and call the resulting measure $\bar\omega$. Its potential agrees with $U^\omega$ on $H_0$. Consequently, $U^{\bar\omega}+c_*-U^\mu\ge0$ everywhere, because on the forbidden side it is given by the $P_r$-average of $D_0$ on $H_0$. This difference is also bounded, since on the forbidden side both potentials are averages of their bounded values on $H_0$. It vanishes on the open admissible part of the free ball, so its fractional Laplacian is nonpositive there; indeed, testing against any nonnegative function supported in this open set yields a nonpositive pairing because the test function's fractional Laplacian is nonpositive outside its support. Hence $\mu\ge\bar\omega$ on that open set. At every point of the open disk, $t^p$ times the swept density converges to the right-hand side of \eqref{eq:sweepbound} divided by $\Gamma(1-p)$ as $t\downarrow0$, because integrating the kernel in $y'$ gives a bound proportional to $u^{p-1}$ (which is integrable at zero) and the free density is bounded. Splitting the integral at small $u$ shows that this limit holds locally uniformly. Applying \eqref{eq:tangentmu} concludes the proof for $p<1$.

For $p=1$, we have $\gamma=|\mathbb S^{d-1}|$. The normal derivative of $U^\mu$ in the direction of increasing $t$ at $t=0^\pm$ equals
\[
 \int\frac{t'}{(|y-y'|^2+(t')^2)^{d/2}}\dd\mu^\circ(y',t')
 \ \mp\ \frac\gamma2 q_w(y).
\]
Indeed, the volume term has a continuous gradient because its density is bounded, while the differentiated wall term reduces to the classical Poisson integral at Lebesgue points. With $a=-1+w$ and $C_{\rm f}=1$ in \eqref{eq:C}, the inner derivative on the open disk equals $-C_{\rm f}a$ by the equality $D_0=0$ there. Outside this disk, it is at least $-C_{\rm f}a$ almost everywhere on $\{q_w>0\}$ by minimality of the equilibrium field at those wall points. Combining these facts with \eqref{eq:wallpressure} yields the pressure assertions. To establish the lower bound on $q_w$, compare $D_0$ on $\{t<0\}$ with
\[
 \int_{Z_d<0}\big[g_s(|X-Z|)-g_s(|X-Z^{\rm ref}|)\big]\dd\omega(Z),
\]
where $X,Z$ are expressed in wall coordinates and $Z^{\rm ref}$ denotes the reflection across the wall $\{t=0\}$. The difference is harmonic in $\{t<0\}$, nonnegative on $\{t=0\}$, and tends to $c_*\ge0$ at infinity; thus $D_0$ dominates this integral on $\{t<0\}$. Since both vanish on the open disk, dividing by $-t$ and letting $t\uparrow0$ sends the left-hand side to $\gamma q_w$ by the jump formula just computed, while Fatou's lemma on the right-hand side yields \eqref{eq:sweepbound}.

\subsubsection*{Saturation of the lower bound}
In \eqref{eq:sweepbound}, set $y=LY$, $y'=LY+wV$, and $u=wU$. After division by $w$, the right-hand side converges for every $Y$ with $H(Y)>0$ to
\[
 \frac{B_p}{\Gamma(p)}\int_0^{H(Y)} U^{p-1}(H(Y)-U)^{1-p}\dd U
 = B_p\Gamma(2-p)H(Y).
\]
Indeed, $0<U<H(Y)\le1$, the rescaled density after factoring out $w^{1-p}$ is bounded, and the kernel integrates in $V$ to $|\mathbb S^{d-1}|U^{p-1}/2$. Dominated convergence therefore applies both pointwise and in $L^2(\dd Y)$ after extending the lower bound by zero outside the disk. By \eqref{eq:Kball} with $J_p=1/3$, the integral of $\gamma$ times the square of this limit equals $\chi K_{d,s}$ exactly. By the total-force identity \eqref{eq:firstlaw}, the nonnegative excess of the pressure over the squared lower bound must therefore converge to zero in the rescaled $L^1$ norm. In particular,
\begin{equation}\label{eq:strong}
 w^{-1}q_w(\sqrt w\,Y)\to B_p\Gamma(2-p)H_+(Y)\quad\text{in }L^2(\dd Y),
 \qquad \widehat\Pi_w\to[H_+^2]\quad\text{in total variation}.
\end{equation}
The first convergence follows from the elementary inequality $(x-y)^2\le x^2-y^2$ for $x\ge y\ge0$. Thus, the comparison links the fixed-wall layer of Section~\ref{sec:layer} to the much wider scale of first contact.

\subsection{Where the wall feels the force}\label{sec:footprint}

For $1<p\le2$, the sweeping comparison is no longer available. Instead, we deform a local patch of the wall (corresponding to a compactly supported perturbation) while keeping the remainder fixed. This argument also yields weak convergence for $0<p\le1$, whereas for $p>2$ we will read off the pressure directly from the particles on the wall in Section~\ref{sec:caprings}.

\subsubsection*{Transport near a wall patch}

In free-radius units, denote the pressure by $\Pi^{\rm f}_w$ and write $B(w)=\mathsf e(w)-\mathsf e(0)$. Fix $f\in C_c^\infty(\R^n)$ supported away from $\{H=0\}$, and let $B_f(w,u)$ be the energy excess above the free energy under the perturbed constraint $z\ge w(1+u f(y/L))$.

\begin{patchlemma}[Uniform comparison for a wall patch]
For each such $f$, there exist constants $K_f,w_f,u_f>0$ such that for all $0<w<w_f$ and $|u|\le u_f$,
\begin{equation}\label{eq:patch}
 B_f(w,u)\ \le\ B(w)+u w\int f(y/L)\dd\Pi^{\rm f}_w(y)+K_f u^2 B(w).
\end{equation}
\end{patchlemma}

The essential point is to keep the quadratic error proportional to $B(w)$; a vertical translation depending solely on $y$ would also displace particles far from the cap.

\begin{proof}

We work in isotropic coordinates $X'=(Y,Z)=(y/L,z/L)$ and denote the unperturbed lower surface by $Z=b_L(Y)$ as in \eqref{eq:oldcap}. Choose a smooth cutoff $\eta$ equal to one near zero and supported in $\{|Z|<1\}$, and define
\[
 T_u(Y,Z)=\left(Y,Z+u\frac{Z-b_L(Y)}{1-b_L(Y)/L} f(Y)\eta(Z)\right)
\]
on the local patch $\supp f\times\supp\eta$, extending $T_u$ by the identity outside. The denominator remains bounded away from zero on $\supp f$. Thus, $T_u$ fixes the free sphere pointwise, maps the plane $\{Z=L\}$ onto the displaced wall, and is increasing in $Z$. All derivatives of the perturbation in these coordinates are bounded uniformly in $L$.

Let $\mu_L,\omega_L$ be the pushforwards of the two measures in these coordinates normalized by $M=L^{d+1-p}$, and set $\sigma=\mu_L-\omega_L$. Here $M$ is the mass scale of the free gas in a ball of radius $L$ near tangency, including $M=L^n$ at $p=2$. By \eqref{eq:capdecomp},
\[
 \tau^2:=\|\sigma\|_{-p}^2\le\frac{L^s B(w)}{\gamma M^2}
 =\begin{cases}O(L^3),&p<2,\\ O(L^2),&p=2.\end{cases}
\]
There exists a smooth positive weight $a_u$, equal to one outside the patch, such that $(T_u)_\#(a_u\omega_L)=\omega_L$. For $p=2$, set $a_u\equiv1$. For $p<2$, take $a_u$ to be the Jacobian determinant of $T_u$ multiplied by
\[
 \left(\frac{D_L(T_u X')}{D_L(X')}\right)^{1-p},\qquad
 D_L(Y,Z)=Z-L(|Y|^2+Z^2)/2 .
\]
The quotient extends smoothly and remains uniformly positive because numerator and denominator vanish on the same graph with normal derivatives bounded away from zero. In particular, $a_u$ and its first two $u$-derivatives satisfy uniform smooth bounds.

To conserve total mass when $p<2$, choose a nonnegative smooth bump function $\psi$ supported in a fixed ball near $(0,2)$ where $T_u$ acts as the identity. Its integral against $\mu_L$ remains bounded below since $\sigma\to0$ on smooth test functions and the free density there converges to $B_p Z^{1-p}$. We use the competitor
\[
 (T_u)_\#\big((a_u-\beta_u\psi)\mu_L\big),\qquad
 \beta_u=\frac{\int(a_u-1)\dd\sigma}{\int\psi\dd\mu_L}.
\]
For $p=2$, omit the correcting term. By duality, $|\partial_u^j\beta_u|\le K_f\tau$ for $0\le j\le2$, ensuring that the competitor is nonnegative. After undoing the scaling, the energy excess of this competitor provides an upper bound for $B_f(w,u)$ for small $|u|$ and coincides with $B(w)=B_f(w,0)$ at $u=0$; its $u$-derivative at $u=0$ equals the linear coefficient in \eqref{eq:patch} by \eqref{eq:shape}. In particular, the first variation arising from the weight alone vanishes because it preserves mass on the equilibrium support.

It remains to estimate the second $u$-derivative. For the external-field term, the argument of Section~\ref{sec:cappressure} applies directly using the uniform bounds on the quotient of defining functions above. For the interaction term, the perturbation of $\sigma$ is
\[
 \Delta_u=(T_u)_\#(a_u\sigma)-\sigma-\beta_u\psi\mu_L.
\]
Notice that $\Delta_u$ has zero total mass. Choose $R_0$ large enough that both the local patch and the correcting bump lie inside $B_{R_0}$ for all small $L$ and $u$. Take a smooth cutoff $\chi_0$ equal to one on $B_{2R_0}$ and vanishing outside $B_{3R_0}$, and decompose $\sigma=\sigma_N+\sigma_F$ with $\sigma_N=\chi_0\sigma$ and $\sigma_F=(1-\chi_0)\sigma$.

\emph{Near interaction.} Multiplication by a smooth cutoff gives $\|\sigma_N\|_{H^{-p}}\le K\tau$. For $p<2$, we also have $\|\psi\mu_L\|_{H^{-p}}\le K$, because $\psi\omega_L$ has uniformly bounded density on a fixed compact set. Since $T_u$ is the identity and $a_u=1$ on $\supp\psi$,
\[
 \sigma_N+\Delta_u=(T_u)_\#\big(a_u(\sigma_N-\beta_u\psi\mu_L)\big).
\]
Here and below, the bump term is omitted when $p=2$. The measure $\sigma_N-\beta_u\psi\mu_L$ and its first two $u$-derivatives are $O_f(\tau)$ in $H^{-p}$. By the uniform smooth bounds on $T_u,a_u$ and the uniform bi-Lipschitz bound for $T_u$, the proof of the bilinear estimate for \eqref{eq:transportkernel} applies on this fixed compact set. The product rule therefore bounds the second $u$-derivative of the near interaction by $K_f\tau^2$.

\emph{Interaction with the far region.} The far component $\sigma_F$ does not depend on $u$. For any integer $j>p+2$, differentiating the pullback yields
\[
 |\langle\partial_u^2\Delta_u,g\rangle|
 \le K_f\tau\|g\|_{C^j(B_{R_0})}.
\]
Indeed, after inserting a fixed cutoff, each differentiated test function involves at most two derivatives of $g$ composed with $T_u$, whose $H^p$ norm is controlled by the displayed $C^j$ norm; the corresponding estimate for the bump term follows from the bounds on $\beta_u$.

Decompose $1-\chi_0$ into smooth dyadic cutoffs $\zeta_R$ supported on $\{|X''|\asymp R\}$ for $R\ge2R_0$, with uniformly bounded derivatives in $X''/R$. Because $\partial_u^2\Delta_u$ has zero total mass, testing against $\sigma$ on a single annulus gives
\[
 G_{u,R}(X'')=\zeta_R(X'')
 \big\langle\partial_u^2\Delta_u(X'),\,
 g_s(|X'-X''|)-g_s(|X''|)\big\rangle .
\]
By the mean value theorem, the kernel difference and its derivatives in $X''/R$ are $O(R^{-s-1})$. Each derivative in $X'$ gains at least one inverse power of $R$ relative to the undifferenced power kernel, so the same estimate holds for all mixed derivatives; for the logarithmic kernel, the subtraction cancels the additive constant and the identical argument applies. Consequently, $G_{u,R}$ and its rescaled derivatives are $O_f(\tau R^{-s-1})$. Scaling the homogeneous Sobolev norm gives
\[
 \|G_{u,R}\|_{\dot H^p}\le K_f\tau R^{d/2-p-s-1}
 =K_f\tau R^{-1-s/2}.
\]
Pairing with $\sigma$ yields an additional factor of $\tau$. The dyadic sum converges since $s>-2$, while the self-interaction of the far component $\sigma_F$ is independent of $u$.

Returning to physical units yields the bound $K_f M^2L^{-s}\tau^2\le K_f B(w)/\gamma$ for the second $u$-derivative of the interaction energy (at $s=0$, the additive logarithmic constant cancels by mass conservation). Combining this with the external-field estimate and applying Taylor's theorem gives \eqref{eq:patch}.
\end{proof}

\subsubsection*{Identifying the pressure}

Set $k_0=K_{d,s}/\int H_+^3$ for $p<2$. The lower bounds established in Sections~\ref{sec:capball} and~\ref{sec:capsphere} imply
\begin{equation}\label{eq:patchlower}
 \liminf_{w\downarrow0}\frac{B_f(w,u)}{w^\chi}\ \ge\
 \begin{cases}
 k_0\displaystyle\int(H+u f)_+^3\dd Y,&p<2,\\[1mm]
 \dfrac{\gamma c^2}{4}\dfrac{\big(\int (H+u f)\varphi\dd Y\big)^2}
 {\int H\varphi\dd Y},&p=2 .
 \end{cases}
\end{equation}
Indeed, the admissible half-line in each column now begins at $1+u f(Y)$, so the excluded depth is $(H+u f)_+$. At $p=2$, we substitute $F_B(Y,Z-Lu f(Y))$ into the odd-extension argument; this function is nonpositive on the admissible region and converges to $F_B$ in $H^2$ for fixed $B$ by smooth approximation. On the unperturbed lower surface, its argument shifts to $-L(H+u f)+O_B(L^3)$, yielding the second bound for small $|u|$.

Both lower bounds in \eqref{eq:patchlower} are sharp at $u=0$. By \eqref{eq:firstlaw}, the quantity $w^{1-\chi}\int f(y/L)\dd\Pi^{\rm f}_w(y)$ is uniformly bounded as $w\downarrow0$. Along any convergent subsequence, dividing \eqref{eq:patch} by $w^\chi$, invoking \eqref{eq:patchlower}, and letting $u\to0^\pm$ identifies the subsequential limit as the derivative at $u=0$ of the corresponding lower bound. Hence,
\begin{equation}\label{eq:patchlimit}
 w^{1-\chi}\int f(y/L)\dd\Pi^{\rm f}_w(y)
 \ \longrightarrow\
 \begin{cases}
 3k_0\int f H_+^2\dd Y,&p<2,\\
 (\gamma c^2/2)\int f\varphi\dd Y,&p=2 .
 \end{cases}
\end{equation}
These limits account for the entire total force: by radial integration, $3\int H_+^2=\chi\int H_+^3$ in the first case and $2\int\varphi=\chi\int H\varphi$ in the second. By positivity of the pressure and \eqref{eq:firstlaw}, no mass can escape to the omitted rim $\{H=0\}$ or to infinity. This establishes the weak convergence stated in the first two rows of \eqref{eq:footprintlaw}.

\section{Contact set and initial gap at first contact}\label{sec:caprings}

For $d-5<s<d-4$ and at $s=d-5$, the work exhibits the same scaling exponent $(d+3)/2$, yet the pressure profile distinguishes the two regimes. In the former range, the limiting pressure fills the projected cap, whereas at $s=d-5$ it concentrates on a sphere strictly inside the rim. Moreover, a second spherical component appears outside the rim in the limiting tangential projection of the gas, and we show that this outer component governs the leading distance from the wall to the interior support.

We retain the notation and free-radius units of Section~\ref{sec:contact}. Throughout this section, $p>2$, so that $D=G''(1)/2>0$. We introduce
\[
 x=|Y|^2/2,\qquad v=z/w,\qquad
 M(x)=c\,|B_{\sqrt{2x}}|\quad\text{in }\R^n .
\]
In these variables, the wall lies at $v=1$, the free surface approaches $v=x$ locally, and $M(1)L^n$ is the leading mass of the cap excluded by the wall. We first solve \eqref{eq:Kcell} at the critical exponent where the two competing costs balance, and then identify which parts of the limiting measure actually lie on the wall.

\Needspace{16\baselineskip}
\subsection{Two spheres in the tangent plane}\label{sec:tworings}

\begin{theorem}\label{thm:tworings}
Let $p=5/2$, that is, $s=d-5$ and $n=d-1\ge3$. The minimizer in \eqref{eq:Kcell} has the form
\begin{equation}\label{eq:plateprofile}
 \rho=M(x_+)\left[f\sigma_{\sqrt{2x_-}}+(1-f)\sigma_{\sqrt{2x_+}}\right]
       +c\,\mathbf1_{x>x_+}\dd Y ,
 \qquad 0<x_-<1<x_+,\quad 0<f<1 .
\end{equation}
Here $\sigma_R$ denotes the uniform probability measure on the sphere of radius $R$ in $\R^n$.
To determine the constants, set $N=n/2$ and, for $0<\tau<N/(N+1)$, define
\[
 Q_\tau(u)=-1+\frac{u-\tau}{(1-\tau)u^{N+1}},\quad
 I=-\int_\tau^1 Q_\tau(u)\dd u,\qquad
 J=-\int_\tau^1(u-\tau)Q_\tau(u)\dd u .
\]
There exists a unique $\tau\in(0,N/(N+1))$ such that $I>0$ and $4J=I^2$. In terms of this $\tau$,
\begin{equation}\label{eq:plateradii}
 x_+=(\tau+I/2)^{-1},\qquad x_-=\tau x_+,\qquad
 f=\frac1{(N+1)(1-\tau)} .
\end{equation}
\end{theorem}

\begin{figure}[tb]
\centering
\includegraphics[width=.98\linewidth]{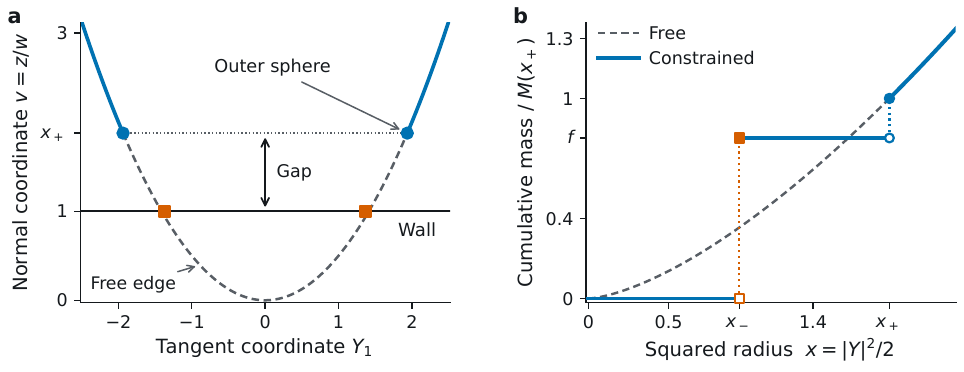}
\caption{First contact for $d=4$, $s=-1$. \textbf{a} Axial section at the scales $\sqrt w$ and $w$. The dashed parabola continues the free surface, the squares lie on the wall, and the dots mark the nearest part of the interior gas in the limit; beyond them, the gas follows the free surface. \textbf{b} Projected mass up to $x$, normalized by $M(x_+)$. The two jumps in \eqref{eq:plateprofile} replace the entire free mass inside $x_+$. Open symbols indicate left limits.}\label{fig:plate}
\end{figure}

For example, in dimension $d=4$ with $s=-1$, we obtain $x_-\simeq0.9410$, $x_+\simeq1.8765$, and $f\simeq0.8023$. Figure~\ref{fig:plate} illustrates why the initial gap is determined by the \emph{outer} radius even though only the inner sphere lies on the wall.

\begin{proof}
Here $\alpha=2$, so the inverse of the Fourier multiplier in \eqref{eq:Kcell} is the biharmonic operator. This enables us to construct the potential first and recover the measure from its third derivatives. Write
\[
 A_0=\gamma b_{5/2}=2(n-2)|\mathbb S^{n-1}|,\qquad
 \kappa=\frac{c}{8N(N+1)},\qquad D=4A_0\kappa .
\]
To verify the last identity, differentiate the spherical potential at radius one. Since the squared distance to a point on the unit sphere equals $2(1-y_1)$ there,
\[
 D=-c_{d,s+2}+\left(\frac{s+2}{4}+\frac12\right)c_{d,s}
   =\frac{n-2}{8}c_{d,s}.
\]
The identity follows from \eqref{eq:constants} with $s=n-4$.

We seek a compactly supported potential $U=\kappa Z(x)$ satisfying
\begin{equation}\label{eq:plateobstacle}
 \Delta^2 U=\rho-c\dd Y,\qquad Z(x)+2(1-x)_+^2\ge0,
 \quad\text{with equality on }\supp\rho .
\end{equation}
These conditions are sufficient provided $\rho\ge0$ and $U\in C^2_c$. Indeed, $\theta=\Delta^2 U$ satisfies $\|\theta\|_{-2}=\|\Delta U\|_2$, and its inner product in this norm with any admissible difference $\widetilde\rho-\rho$ equals $\int U\dd(\widetilde\rho-\rho)$ by Fourier transformation and $C^2$-approximation of $U$ on a common compact set. Consequently, the first variation of \eqref{eq:Kcell} equals the integral of $2A_0\kappa[Z+2(1-x)_+^2]$ against $\widetilde\rho-\rho$.

Caffarelli and Friedman \cite[pp.~176--177]{CFplate} analyze a radial plate obstacle problem in a ball in which a quartic perturbation reduces the contact set to a single sphere, relying on the constant sign of the biharmonic operator applied to the gap off the contact set. Here, by contrast, $\Delta^2[U+2\kappa(1-x)_+^2]$ equals $c$ in any vacant region with $x<1$ and $-c$ in one with $x>1$; this sign change allows two contact radii.

For a radial function of $x=|Y|^2/2$,
\[
 \Delta Z=2xZ''+2NZ',\qquad
 \Delta^2 Z=4x^{1-N}(x^{N+1}Z'')'' .
\]
Where the density vanishes, the required right-hand side for $\Delta^2 U$ is $-c$, so $x^{N+1}Z''/2$ must equal $-x^{N+1}$ up to an affine function. A jump in its value would introduce a derivative of a point mass, whereas a positive jump in its slope yields precisely a positive mass on a sphere. We accordingly set
\begin{equation}\label{eq:platejumps}
 \frac{x^{N+1}Z''(x)}2=
 \begin{cases}
 -x^{N+1},&0\le x\le x_-,\\
 -x^{N+1}+x_+^{N+1}(x-x_-)/(x_+-x_-),&x_-<x<x_+,\\
 0,&x\ge x_+ .
 \end{cases}
\end{equation}
Integrating twice with $Z(x_+)=Z'(x_+)=0$ and extending by zero yields $Z''/2=Q_\tau(x/x_+)$ for $x\in(x_-,x_+)$, where $\tau=x_-/x_+$. The two slope jumps in \eqref{eq:platejumps} are $x_+^N/(1-\tau)$ and $(N+1)x_+^N-x_+^N/(1-\tau)$, both of which are positive for $0<\tau<N/(N+1)$. Since the radial volume element is $|\mathbb S^{n-1}|(2x)^{N-1}\dd x$, the two spherical masses stand in the ratio $f:(1-f)$ and sum to $M(x_+)$. No mass appears at the origin because $Z$ is polynomial near $x=0$.

At the inner sphere, both the value and slope of $Z$ must match the obstacle:
\[
 Z'(x_-)=2x_+ I=4(1-x_-),\qquad
 Z(x_-)=-2x_+^2 J=-2(1-x_-)^2 .
\]
These relations yield \eqref{eq:plateradii} and the condition $4J=I^2$. To establish existence, observe first that $I<0$ for $\tau$ sufficiently close to zero, as seen by integrating the positive term in $Q_\tau$ over $[2\tau,4\tau]$ and using $N>1$. At $\tau=N/(N+1)$, we have $-1\le Q_\tau\le0$, so $I>0$ and $J\ge I^2/2$, because a nonnegative density bounded by one minimizes its first moment by concentrating on the leftmost interval. For smaller $\tau$, differentiating shows that $Q_\tau$ changes sign precisely once on $(\tau,1)$, from negative to positive; at the largest zero of $I$, this forces $J<0$. By continuity, there exists a root with $I>0$. Since $I<1-\tau$, the resulting radii satisfy $x_-<1<x_+$.

Finally, since $Z''\ge-2$, the function $Z+2(1-x)^2$ is strictly convex and vanishes together with its first derivative at $x_-$; in particular, $Z(1)>0$. On $(x_-,x_+)$, the derivative $Z'$ first decreases and then increases to zero, so $Z>0$ throughout $[1,x_+)$. This verifies \eqref{eq:plateobstacle}, with equality precisely at $x_-$ and on $[x_+,\infty)$. Strict convexity of the energy ensures the uniqueness of $\rho$, and the ratio of its two spherical masses uniquely determines $\tau$.
\end{proof}
\subsection{Wall mass and the first gap}\label{sec:wallonset}

Let $P(w)=\mu\{z=w\}$ denote the total mass on the wall, and let $h(w)$ be the infimum of $z-w$ over all points of $\supp\mu$ with $z>w$. Since neither quantity is necessarily continuous under weak convergence, we recover their asymptotics from the equilibrium equations before passing to the limit.

\begin{theorem}\label{thm:wallonset}
For fixed $p>2$, as $w\downarrow0$, the mass and the gap satisfy
\begin{equation}\label{eq:wallonset}
\begin{array}{c|c|c}
 &\displaystyle\lim_{w\downarrow0}P(w)/w^{n/2}&h(w)\\ \hline
 2<p<5/2&M(1)&o(w)\\
 p=5/2&fM(x_+)&\sim(x_+-1)w\\
 p>5/2&M_0&\asymp w
\end{array}
\end{equation}
In the last row, $M_0=\rho\{|Y|=\sqrt2\}>0$ for the minimizer $\rho$ of \eqref{eq:Kcell}. In the first row, the pushforward of the wall measure under $y\mapsto Y=y/L$, normalized by $L^n$, converges weakly to $c\mathbf1_{x<1}\dd Y$. In the last two rows, the wall measure is supported on a single sphere whose radius divided by $L$ converges to $\sqrt{2x_-}$ for $p=5/2$ and to $\sqrt2$ for $p>5/2$. At $p=5/2$, the work coefficient is
\begin{equation}\label{eq:plateK}
 K_{d,s}=\frac{2D(1-x_-)fM(x_+)}{N+2}.
\end{equation}
\end{theorem}

\begin{proof}
Write $r=|y|$ and omit the additive constant from the equilibrium field, expressing it as
\[
 \Phi(r,z)=G(|X|)+W(r,z),\qquad W=2U^{\mu-\omega},\qquad X=(y,z-1).
\]

\subsubsection*{Control of the force away from the axis}
We claim that for every fixed $\eta>0$, on the common compact set of interest,
\begin{equation}\label{eq:capderivatives}
 |\nabla^j W|\le C_\eta L^{2p-1-j}\qquad (r\ge\eta L,\ j=1,2).
\end{equation}
Indeed, \eqref{eq:capdecomp} and the work law give
$\|\mu-\omega\|_{-p}=O(L^{(n+2p-1)/2})$ for $p\ge5/2$, and the same bound holds for $2<p<5/2$ since the squared norm is then $O(L^{n+4})$. Testing against a smooth cutoff supported on a ball of radius $l\ge L$ yields
\[
 \mu(B_l)\le C l^n+C L^{(n+2p-1)/2} l^{s/2}\le C' l^n
\]
uniformly in the center of $B_l$, using the free sphere to bound the first term. For $l\le L$ and $r\ge\eta L$, we have instead $\mu(B_l)\le C_\eta L l^{n-1}$. Indeed, for $l<\min(1,\eta/2)L$, the annular band of points whose radii and heights lie within $l$ of those of the center can be covered by $O_\eta((r/L)^{n-1})$ balls of radius $3L$, and by rotational symmetry $B_l$ captures at most a fraction $C(l/r)^{n-1}$ of each orbit in that band; the remaining radii $\min(1,\eta/2)L\le l\le L$ follow immediately from the bound at scale $L$.

Since $s+2<n-1$, this establishes the local integrability of the first two derivatives of the kernel and bounds the contribution from distances at most $L$ by $C_\eta L^{n-s-j}$. On each dyadic annulus of radius $l\ge L$, scaling shows that the product of a smooth cutoff with the $j$th kernel derivative has homogeneous Sobolev norm of order $p$ bounded by $C l^{-s/2-j}$ (including at $s=0$). Testing against $\mu-\omega$ and summing over $l$ yields \eqref{eq:capderivatives}, because $s/2+j>0$. A standard truncation argument also shows that these derivatives are continuous.

At $p=5/2$, we also require the limit of the tangential force. Uniformly for $x$ in any compact subinterval of $(0,\infty)$ and for bounded $v$,
\begin{equation}\label{eq:plateforce}
 L^{-3}\partial_r W(L\sqrt{2x},wv)
 \longrightarrow 2A_0\kappa\sqrt{2x}\,Z'(x).
\end{equation}
Indeed, in the rescaled coordinates $(y/L,z/L)$, the measure difference divided by $L^n$ converges vaguely to $(\rho-c\dd Y)\otimes\delta_0$ by Section~\ref{sec:capcell}. The preceding estimates allow us to pass to the limit in the rescaled gradient: after rescaling, the contribution from distances smaller than $\epsilon L$ is $O_\eta(\epsilon^{n-2-s})$, while that from distances larger than $BL$ is $O(B^{-1-s/2})$. On any fixed intervening annulus, smooth cutoffs and vague convergence yield the limit uniformly for the moving evaluation points by compactness. In $\R^n$, we have $\Delta^2g_s=A_0\delta_0$ from the flux of the Newtonian kernel, since $\Delta g_s=-2|Y|^{2-n}$. Hence $g_s*(\rho-c\dd Y)=A_0 U$ by \eqref{eq:plateobstacle}, proving \eqref{eq:plateforce}.

\subsubsection*{The position of interior particles}
Along any sequence of interior support points with $x$ bounded both above and away from zero and $z=O(L)$, the vanishing of the normal derivative implies
\begin{equation}\label{eq:nearcap}
 \big||X|-1\big|=O(L^{2p-2})=o(w),\qquad v=x+o(1).
\end{equation}
Indeed, $\partial_z|X|\to-1$ and $G''(1)=2D>0$, so the first relation follows from \eqref{eq:capderivatives}. Consequently, $2z-z^2=2wx+o(w)$, which gives $z=O(w)$ and hence the second estimate.

For $2<p<5/2$, the rescaled measure in \eqref{eq:capiso} converges vaguely to $c\dd Y\otimes\delta_0$. On any compact annulus inside $\{0<x<1\}$, all mass in a window $|z|\le BL$ (for any fixed $B$) must lie on the wall for sufficiently small $w$, since \eqref{eq:nearcap} holds uniformly there and would otherwise force $v<1$ at an interior support point. Conversely, no wall support point can satisfy $x\ge1+\epsilon$ for fixed $\epsilon>0$: at such points, the inward normal derivative of the free field is negative with magnitude at least a constant multiple of $\epsilon w$ for small $w$ (using the strict positivity of $G'$ beyond radius one from the radial argument of Lemma~\ref{lem:branch} together with compactness), whereas \eqref{eq:capderivatives} yields $o(w)$. Because the limiting planar measure assigns zero mass to $\{x=0\}$ and $\{x=1\}$, squeezing with compactly supported cutoffs identifies both the wall measure and its total mass. Finally, for every $\epsilon>0$, vague convergence produces interior support points in the annulus $1+\epsilon<x<1+2\epsilon$ with $z/L\to0$, so \eqref{eq:nearcap} implies $h(w)=o(w)$.
\Needspace{10\baselineskip}
\subsubsection*{The two spherical regimes}
For $p\ge5/2$, the wall measure is supported on a single sphere by Theorem~\ref{thm:slices}. We first localize \emph{all} support points with $1\le v\le B$ for an arbitrary fixed $B>1$. On compact subintervals of $(0,\infty)$, the rescaled field $L^{-4}\Phi(L\sqrt{2x},wv)$, up to a common additive constant, converges uniformly together with its $x$-derivative to
\begin{equation}\label{eq:edgefield}
 D(v-x)^2+
 \begin{cases}
 2A_0\kappa Z(x),&p=5/2,\\
 0,&p>5/2 .
 \end{cases}
\end{equation}
This follows from a Taylor expansion of $G$ together with \eqref{eq:capderivatives}--\eqref{eq:plateforce} for $W$, because the variation of $W$ in $z$ across these heights is $O_B(w L^{2p-2})$. The additive constant is fixed by matching the values at $x=v=1$.

The $x$-derivative of \eqref{eq:edgefield} is negative at a sufficiently small fixed $x>0$ and positive at a sufficiently large fixed $x$, uniformly in $v\in[1,B]$; in the former case, we use $Z''\ge-2$ and the stationary point $x_-$ at $v=1$. By the strict convexity in squared radius established in the proof of Theorem~\ref{thm:slices}, these same two test radii trap every support point in $\{1\le v\le B\}$, eliminating any need for derivative estimates on the axis. At $v=1$, the unique minimizing value of $x$ converges to $x_-$ for $p=5/2$ and to $1$ for $p>5/2$.

At $p=5/2$, the minimum of \eqref{eq:edgefield} over $v\ge1$ is zero, and by \eqref{eq:plateobstacle} its zero set consists precisely of $(x_-,1)$ together with the half-line $\{(x,x):x\ge x_+\}$. Since the equilibrium field equals its value on the wall sphere throughout $\supp\mu$, every limiting support point with bounded $v$ must belong to this zero set. For interior support points, \eqref{eq:nearcap} rules out $(x_-,1)$. Conversely, by \eqref{eq:plateprofile}, there exist support points with $x\to x_+$ and $z/L\to0$; these must be interior, so \eqref{eq:nearcap} gives $h(w)/w\to x_+-1$. Near the inner sphere, \eqref{eq:nearcap} likewise prevents any interior points from contributing to the limit in \eqref{eq:plateprofile}, whence $P(w)/L^n\to fM(x_+)$. Finally, on the wall sphere we have $\partial_z\Phi\sim 2D(1-x_-)w$ by \eqref{eq:capderivatives} and $G''(1)=2D$, so \eqref{eq:wallforce} and the force law in \eqref{eq:firstlaw} yield \eqref{eq:plateK}.

For $p>5/2$, the leading field \eqref{eq:edgefield} alone does not distinguish wall from interior particles near $x=1$. We consider instead the derivative tangent to the free sphere,
\[
 \mathcal R=(1-z)\partial_r+r\partial_z,\qquad
 \mathcal R\Phi=\mathcal R W .
\]
This annihilates the radial free field exactly. Denote the radius of the wall sphere by $r_w\sim\sqrt2 L$. The mass bound on balls of radius comparable to $L$ yields $P(w)\le C L^n$. Since the derivative tangent to the wall vanishes on the wall sphere, \eqref{eq:wallforce} implies
\begin{equation}\label{eq:edgereaction}
 \mathcal R W(r_w,w)=r_w\,\frac{\mathsf e'(w)}{P(w)}
 \ \ge\ c_1 L^{2p-2},\qquad c_1>0 .
\end{equation}
Here we used $2\chi=n+2p-1$. By \eqref{eq:capderivatives}, the gradient of $\mathcal R W$ is bounded by $C L^{2p-3}$ in a neighborhood of this sphere, so $\mathcal R W$ remains strictly positive within distance $c_2 L$ of it for some fixed $c_2>0$. No interior support point can lie in this region. Moreover, the upper bound on $\mathcal R W$ from \eqref{eq:capderivatives} yields $P(w)\ge c_3 L^n$. Vague convergence in the coordinates $(y/L,z/L)$ therefore identifies the limit of $P(w)/L^n$ with the strictly positive mass $M_0$ of the isolated sphere $\{|Y|=\sqrt2\}$ in $\rho$.

If $h(w)/w$ converged to zero along a sequence, the localization above together with \eqref{eq:nearcap} would yield interior support points satisfying $x\to1$ and $v\to1$, contradicting the exclusion just established. Conversely, $\rho$ must carry mass at finite radii strictly greater than $\sqrt2$; otherwise, $\rho$ would be compactly supported, and the Fourier transform of $\rho-c\dd Y$ would contain a nonzero Dirac mass at the origin. Applying vague convergence near such a support point together with \eqref{eq:nearcap} gives $h(w)=O(w)$, completing the proof of the last row of \eqref{eq:wallonset}.
\end{proof}
In the last regime, the pressure even measures how far inside the projected cap the wall sphere sits. In the variable $x$, the intersection of the wall with the free sphere lies at $1-w/2$. For $p>5/2$,
\begin{equation}\label{eq:footprint}
 1-\frac w2-\frac{r_w^2}{2w}
 \ \sim\ \frac{\chi K_{d,s}}{2D M_0}\,w^{p-5/2}.
\end{equation}
Indeed, on the wall sphere we have $\partial_z\Phi=\mathsf e'(w)/P(w)\sim(\chi K_{d,s}/M_0)L^{2p-3}$, while the contribution of $W$ is $O(L^{2p-2})$. Expanding the free term there gives $(D+o(1))(1-|X|^2)$ with $1-|X|^2=2w-w^2-r_w^2$. Retaining the exact location of the unperturbed boundary becomes essential whenever the shift in \eqref{eq:footprint} is smaller than $w$.

\begin{proof}[Proof of Theorem~\ref{thm:cap}]
The upper and lower bounds yielding \eqref{eq:Kball}, \eqref{eq:Kfour}, \eqref{eq:Ksoft}, and \eqref{eq:Kcell} establish the work laws, which Section~\ref{sec:cappressure} converts into total-force asymptotics. For $p\le2$, the pressure limits follow directly from \eqref{eq:strong} and \eqref{eq:patchlimit}.

For $2<p<5/2$, \eqref{eq:capderivatives} shows that the normal derivative of the equilibrium field on $\{z=w\}$ equals $2DwH+o(w)$ uniformly on compact annuli inside $\{0<|Y|<\sqrt2\}$. Combining the wall measure limit in Theorem~\ref{thm:wallonset} with \eqref{eq:wallpressure} yields the pressure limit on these annuli with density $2DcH$ in the scaling of \eqref{eq:patchlimit}, and the identity $2\int H_+=\chi\int H_+^2$ again accounts for the full force. Finally, for $p\ge5/2$, the wall measure is concentrated on a single sphere; by rotational symmetry, its normalized pressure is uniform there, and Theorem~\ref{thm:wallonset} identifies the two limiting radii in \eqref{eq:footprintlaw}.
\end{proof}

\Needspace{13\baselineskip}
\part{Complete confinement}
\section{The axis test for a ball-supported wall measure}\label{sec:beta}

We turn to the other end of the compression process. From here on, $-2<s<d-2$, and lengths are measured in units of the radius of the confined gas. Our first task is to determine the threshold $A$ in Theorem~\ref{thm:main}.

A completely confined minimizer must first minimize the energy on the plane. The wall equilibrium measures in \eqref{eq:walllaw} have continuous potentials, as verified here and in Section~\ref{sec:sphere}, and their fields on the wall attain the minimum $\ell+Ca^2$ on the support. Consequently, complete confinement is equivalent to
\begin{equation}\label{eq:fullthreshold}
 a\ge\sup_{r\ge0,\ t>0}\frac{\ell-F_0(r,t)}{2Ct}.
\end{equation}
The task is to eliminate $r$ from this supremum. For the ball measure, we prove that the axis is optimal at every height; for the spherical measure, we compare minimum values at different heights.

The integral below describes both the free gas in dimension $d$ and the confined gas in dimension $n$. Its truncation at $1$ yields a quadratic potential inside the ball and an inequality of the favorable sign outside. We use the moving lower limit both to locate where a particle can leave the wall and to compute how the remaining wall charge adjusts.

For a uniform solid ellipsoid with Newtonian interaction, the corresponding integral is classical \cite[Theorem~2.1]{DiFr}. For a ball, related interior and exterior formulas for potentials of ball densities appear in the construction of self-similar profiles for the nonlocal porous medium equation \cite[Lemma~4.1]{BIK}. We give a Laplace-transform proof that also treats a displaced observation point and the limiting spherical source.

\subsection{An integral with a moving lower limit}

Let $l$ denote the dimension of the source and set $b=l/2-k$, with $-1<b\le1$. Denote by $\omega$ the probability measure proportional to
$(1-|y|^2)^{-b}\mathbf 1_{|y|<1}\dd y$ in $\R^l$ for $b<1$, and the uniform probability measure on the unit sphere for $b=1$. Let $D$ be a diagonal matrix with positive entries $D_i$, and write
\[
 V(x,t)=\int g_s\big(\sqrt{|x-Dy|^2+t^2}\big)\dd\omega(y),\qquad
 Q_\tau(x,t)=\sum_{i=1}^{l}\frac{x_i^2}{D_i^2+\tau}+\frac{t^2}{\tau}.
\]

\begin{lemma}\label{lem:potential}
For $x\in\R^l$ and $t\ge0$,
\begin{equation}\label{eq:ellipsoid}
 2[V(x,t)-V(0,0)]
 =-k\int_0^\infty
 \frac{\tau^b\min\{Q_\tau(x,t),1\}}{\sqrt{\det(D^2+\tau I)}}\dd\tau.
\end{equation}
\end{lemma}

\begin{proof}
Introduce a variable $u>0$ for the squared radius of the source before applying $D$, and consider the unnormalized measures
\[
 \dd\omega_u(y)=\frac{(u-|y|^2)^{-b}\mathbf1_{|y|^2<u}}{\Gamma(1-b)}\dd y
 \quad (b<1).
\]
For $b=1$, we take the surface area at radius $\sqrt u$ divided by $2\sqrt u$. Integration in polar coordinates gives total mass $\pi^{l/2}u^k/\Gamma(k+1)$ in both cases. Their Laplace transform in $u$, at $\zeta>0$, is $\zeta^{b-1}e^{-\zeta|y|^2}\dd y$.

Let $F(u)$ be the left-hand side of \eqref{eq:ellipsoid} with $\omega_u$ in place of $\omega$. Using the identity
\begin{equation}\label{eq:gaussdifference}
 2[g_s(r)-g_s(r_0)]
 =\frac{1}{\Gamma(k)}\int_0^\infty q^{k-2}
       (e^{-qr^2}-e^{-qr_0^2})\dd q
 \qquad(r,r_0>0),
\end{equation}
obtained by differentiating in $r^2$ and integrating back, Gaussian integration in $y$ followed by the substitution $\tau=\zeta/q$ in the remaining integral gives
\begin{align*}
 \int_0^\infty e^{-\zeta u} F(u)\dd u
 &=\frac{\pi^{l/2}\zeta^{b-1}}{\Gamma(k)}
 \int_0^\infty q^{k-2}
 \frac{\exp[-qt^2-\sum_i \zeta qx_i^2/(\zeta+qD_i^2)]-1}
      {\sqrt{\det(\zeta I+qD^2)}}\dd q\\
 &=\frac{\pi^{l/2}}{\Gamma(k)}\int_0^\infty
 \frac{\tau^b}{\sqrt{\det(D^2+\tau I)}}
 \frac{e^{-\zeta Q_\tau(x,t)}-1}{\zeta^2}\dd\tau .
\end{align*}
These interchanges of integration are justified by absolute convergence and Fubini's theorem. For $q<1$, the difference is bounded by $q$ times a quadratic polynomial in $|y|$ for fixed $x,t$. For $q\ge1$, each Gaussian, integrated against $e^{-\zeta|y|^2}\dd y$, is $O(q^{-l/2})$, and $k-2-l/2=-2-b<-1$.

The last quotient is the Laplace transform of $-\min\{u,Q_\tau(x,t)\}$, so uniqueness of the Laplace transform yields the identity for almost every $u$. Both sides are continuous for $u>0$. Indeed, on compact $u$-intervals bounded away from zero, the sources assign to balls of radius $\rho\le1$ mass $O(\rho^{l-\max\{b,0\}})$, and this bound persists after the fixed linear map. This follows by integrating the normal distance to the boundary to the power $-b$ when $0<b<1$, and by the surface-area estimate when $b=1$. Since the exponent exceeds $s$, the singularity is uniformly integrable by summing over dyadic annuli. On the integral side, we use $\min\{u,Q_\tau\}=O((1+\tau)^{-1})$. Setting $u=1$ and dividing by the total mass proves \eqref{eq:ellipsoid}.
\end{proof}

\subsection{Optimality of the axis for a ball}\label{sec:ballaxis}

Set $l=n$, $b=\beta\le1$, and $D=I$, and write $u=r^2$ and $v=t^2$. The set of $\tau>0$ for which $Q_\tau<1$ is an interval $(\tau_0,\infty)$; in particular, $\tau_0=(u-1)_+$ if $v=0$, and $\tau_0\ge v$ if $v>0$. Differentiating \eqref{eq:ellipsoid} gives
\begin{equation}\label{eq:ballradial}
 \partial_u F_0(\sqrt u,\sqrt v)
 =C-k\int_{\tau_0}^\infty \frac{\tau^\beta}{(1+\tau)^{N+1}}\dd\tau
 =k\int_0^{\tau_0}\frac{\tau^\beta}{(1+\tau)^{N+1}}\dd\tau.
\end{equation}
In the last step, we used $kB(1+\beta,k)=C$. The moving boundary contributes nothing because the two pieces agree there. Thus $P=\ell$ on the entire unit ball and $P>\ell$ outside it, even when $\beta=1$ and the measure is supported on the sphere. At every positive height, the minimum is attained strictly on the axis. The reason is visible in the integral: the trap cancels the full outward radial force on the wall, and lifting a charge removes a strictly positive part of that integral.

At $u=0$, we have $\tau_0=v$, and the normal field on the axis is
\begin{equation}\label{eq:ballh}
 h(v):=-\frac{\dd}{\dd v}\,2U(0,\sqrt v)
 =k\int_v^\infty \frac{\tau^{\beta-1}}{(1+\tau)^N}\dd\tau ,
 \qquad v>0 .
\end{equation}
For $0<\beta\le1$, we have $h(0)=NC/\beta>C$. As $v\downarrow0$, $h(v)$ grows like $k\log(1/v)$ for $\beta=0$ and like $-kv^\beta/\beta$ for $\beta<0$. In each case, $\int_0^{t^2} h(v)\dd v=o(t)$ because $\beta>-1/2$. This last inequality marks the distinction between the range studied here and the Coulomb exponent in dimension $d$.

More generally, at radius $r$, the lower limit in \eqref{eq:ballh} is $\tau_0$, which is strictly increasing in $r>0$ for fixed $t>0$. Hence the coefficient of normal repulsion decreases with radius. For $0<\beta<1$, letting $t\downarrow0$ recovers the classical constant Riesz potential of order $\lambda$ on the unit ball \cite[Section~16, Eq.~(1)]{Riesz}. At $\beta=1$, the same limit recovers the Newton shell formula, which takes the value $1$ inside and $r^{2-n}$ outside.

\section{The axis test for a spherical wall measure}\label{sec:sphere}

Suppose $\beta>1$, so that $n\ge3$, $0<\lambda<n-2$, and $C=c_{n,s}/2$. Write $\Delta_y$ for the Laplacian in the $n$ tangential variables.

\begin{figure}[ht]
\centering\includegraphics[width=.98\linewidth]{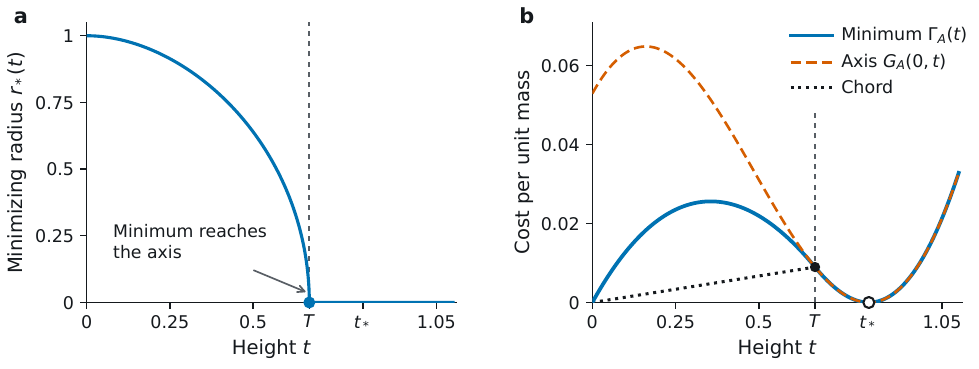}
\caption{A logarithmic gas in $d=6$. \textbf{a} The minimizing radius decreases to zero at $T=5^{-1/4}$. \textbf{b} The minimum cost (solid) lies above the chord (dotted) up to $T$ and agrees with the axial cost (dashed) from $T$ onward. The open circle marks the later contact $t_*\simeq0.8304$. The curves use the radial equation in Lemma~\ref{lem:branch} and \eqref{eq:gap}.}\label{fig:envelope}
\end{figure}

We shall see that at height $0$, the center costs strictly more than the rim; by continuity, the axis cannot be the cheapest place to move mass at small positive heights. To find a replacement for the pointwise comparison of Section~\ref{sec:beta}, consider
\[
 \Gamma_a(t)=\min_{r\ge0} G_a(r,t).
\]
The tilt $2Cat$ affects neither the minimizing radius nor the second derivative of $\Gamma_a$ as a function of $t$. We will find a height $T$ at which the minimizing radius first reaches $0$. The axis test controls $\Gamma_A(T)$, and the wall equilibrium condition gives $\Gamma_A(0)=0$. Our target on the intervening interval is the chord bound
\[
 \Gamma_A(t)\ \ge\ (1-t/T)\Gamma_A(0)+(t/T)\Gamma_A(T)
 \qquad (0\le t\le T).
\]
The two steps below locate the minimum and prove the concavity that yields this bound. Fig.~\ref{fig:envelope} illustrates why the merger with the axis and the zero of the cost are distinct events.

\subsection{Behavior of the minimizing radius}

A convenient way to count the radial critical points is to examine the Laplacian, whose sign determines whether the radial derivative multiplied by $r^{n-1}$ is increasing or decreasing.

Let $\sigma$ be the uniform probability measure on $\mathbb S^{n-1}$, $\mathbf e_1$ the first coordinate vector, and $\vartheta_n$ the first-coordinate marginal of $\sigma$, whose density is proportional to $(1-u^2)^{(n-3)/2}$ on $(-1,1)$. Write
\[
 I_\eta(r,q)=\int_{\mathbb S^{n-1}}(|r\mathbf e_1-y|^2+q)^{-\eta/2}\dd\sigma(y),\qquad q=t^2.
\]
For $q>0$, differentiation yields
\begin{align}
 \Delta_yF_0&=2[nC-J(r,q)],\notag\\
 J(r,q)&=(n-\lambda)I_\lambda(r,q)+\lambda qI_{\lambda+2}(r,q).\label{eq:J}
\end{align}
At $q=0$, the same differentiation through order $2$ is justified by the local mass bound $O(\rho^{n-1})$ and $\lambda<n-1$. One may first take $q>0$ and pass to the limit uniformly on compact sets by splitting off a ball of radius $\rho$ and bounding the integral of the second derivatives over that ball by $O(\rho^{n-1-\lambda})$. We set $J(r,0)=(n-\lambda)I_\lambda(r,0)$, the continuous extension; indeed, $qI_{\lambda+2}(r,q)\to0$ by dominated convergence, with dominating kernel $|r\mathbf e_1-y|^{-\lambda}$. The kernel underlying $J$ is $L(z)=((n-\lambda)|z|^2+nq)(|z|^2+q)^{-(\lambda+2)/2}$, whose Laplacian equals
\begin{align}
 \Delta L(z)&=-\lambda(|z|^2+q)^{-(\lambda+6)/2}\mathcal P(|z|^2,q),\notag\\
 \mathcal P(X,q)&=(n-\lambda)(n-\lambda-2)X^2
 +2(n+2)(n-\lambda-2)qX+n(n+2)q^2.\label{eq:lapJ}
\end{align}
For $q>0$, all coefficients are positive. A radial spherical average of a strictly superharmonic smooth kernel has negative radial derivative for $r>0$, as follows by integrating $(r^{n-1}f')'=r^{n-1}\Delta f$ from zero. Thus $\partial_r J(r,q)<0$ for $r>0$.

At $q=0$, the same strict monotonicity follows without differentiating a singular second derivative. The positive representation
\[
 \rho^{-\lambda}=K_{n,\lambda}\int_0^\infty
 \tau^{n-\lambda-3}(\rho^2+\tau^2)^{-(n-2)/2}\dd\tau
\]
is a beta integral, with
\[
 K_{n,\lambda}=\frac{2}{B((n-\lambda-2)/2,\lambda/2)}>0.
\]
The integral converges at both ends because $0<\lambda<n-2$. For each $\tau>0$, the regularized Newton kernel $(|z|^2+\tau^2)^{-(n-2)/2}$ has strictly negative Laplacian, so its spherical average is a strictly decreasing function of $r$ by the argument above. Integrating against the positive weight $\tau^{n-\lambda-3}$ shows that $J(r,0)=(n-\lambda)I_\lambda(r,0)$ is strictly decreasing as well.

\begin{lemma}\label{lem:branch}
There exists a unique $T>0$ such that for $0<t<T$, $F_0(\cdot,t)$ has a unique positive minimizing radius $r_*(t)$. It is nondegenerate, lies in $(0,1)$, and decreases strictly with $t$. Moreover, $r_*(0+)=1$ and $r_*(T-)=0$, while for $t\ge T$, the minimum is attained at zero.
\end{lemma}
\begin{proof}
By \eqref{eq:J}, $\Delta_y F_0$ is strictly increasing in $r$ and tends to $2nC>0$. The derivative of $r^{n-1}F_{0,r}$ is $r^{n-1}\Delta_y F_0$. If the central Laplacian is nonnegative, then $F_{0,r}>0$ for all $r>0$. If it is negative, $r^{n-1}F_{0,r}$ first decreases from zero and then increases to positive values for large $r$, so it has exactly one positive zero, which is a nondegenerate global minimum.

Set $u=y_1$, $D=1+r^2+t^2-2ru$, and $K_0=\int(r-u)D^{-\lambda/2}\dd\vartheta_n(u)$, so that $F_{0,r}=2(Cr-K_0)$. At $t=0$, $1-u=|\mathbf e_1-y|^2/2$ gives $2K_0(1,0)=c_{n,s}=2C$. Thus $r=1$ is a stationary radius, which must be the unique positive critical point and the global minimum. In particular, $P(0)>\ell$, and the second radial derivative at the center is negative. Moreover,
\[
 J(0,t^2)=\frac{n-\lambda+nt^2}{(1+t^2)^{(\lambda+2)/2}}
\]
strictly decreases to zero, since the sign of its derivative in $q=t^2$ is that of $\lambda(\lambda+2-n-nq)$. Thus $J(0,T^2)=nC$ determines a unique $T>0$.

For $t>0$, the kernel defining $I_\lambda$ has negative Laplacian, so $I_{\lambda,r}<0$ for $r>0$. Also,
\[
 \partial_tK_0=-\lambda t\int(r-u)D^{-(\lambda+2)/2}\dd\vartheta_n<0\qquad(r\ge1,\ t>0).
\]
Hence $F_{0,r}(r,t)>F_{0,r}(r,0)\ge0$ for $r\ge1$ and $t>0$, so no positive-height minimum lies at $r\ge1$.

It remains to establish the direction of motion. On the nondegenerate branch, implicit differentiation gives $r_*'(t)=-F_{0,rt}/F_{0,rr}$, whose denominator is positive by minimality and nondegeneracy. To determine the sign of the numerator and prepare for the second-derivative calculation, let
\begin{align}
 W&=D^{-(\lambda+2)/2},\quad a_1=\int(r-u)W\dd\vartheta_n,
 \quad b_1=\int W\dd\vartheta_n,\notag\\
 e_1&=\int(r-u)^2W\dd\vartheta_n,\quad
 q_1=\frac1{n-1}\int(1-u^2)W\dd\vartheta_n.\label{eq:branchmom}
\end{align}
Spherical integration by parts gives
\[
 \int uD^{-\lambda/2}\dd\vartheta_n
 =\frac{\lambda r}{n-1}\int(1-u^2)W\dd\vartheta_n,
\]
so $K_0=rI_\lambda-\int uD^{-\lambda/2}\dd\vartheta_n=r(I_\lambda-\lambda q_1)$, where $I_\lambda=I_\lambda(r,t^2)$. On the branch, $F_{0,r}=0$, that is, $K_0=Cr$, and therefore $q_1=(I_\lambda-C)/\lambda$. Consequently, on the branch,
\[
 K_2:=e_1-q_1=\frac{F_{0,rr}}{2\lambda}>0,\qquad
 a_1=-I_{\lambda,r}/\lambda>0,\qquad \frac{\dd t}{\dd r}=-\frac{K_2}{ta_1}<0.
\]
Uniqueness patches together the local implicit branches. Near $t=0$, the negative second radial derivative near the center persists on a fixed small interval in $r$, so the positive critical point cannot tend to zero. Compactness in $[0,1]$ and uniqueness at $t=0$ yield $r_*(0+)=1$. At $T$, there is no positive critical point, which gives the other endpoint by the same compactness argument.
\end{proof}

\subsection{Concavity up to the merger height}

Differentiating the minimum once eliminates the derivative $r_*'(t)$ because $F_{0,r}=0$ on the branch; differentiating a second time reintroduces it. In particular,
\[
 \Gamma_a''(t)=F_{0,tt}-\frac{F_{0,rt}^2}{F_{0,rr}}
 \qquad(0<t<T),
\]
where the derivatives are evaluated at $(r_*(t),t)$. Allowing the radius to adjust thus reduces the second derivative, and we must show that this reduction is large enough to make it negative.

Write the derivative in terms of the wall position $a_{\rm crit}$ at which the normal forces balance. Along the branch, we have
\[
 a_{\rm crit}(r,t)=\frac{t[I_\lambda(r,t^2)-C]}C,
 \qquad\Gamma_a(t)=F_0(r_*(t),t)-\ell+2Cat.
\]
Using $\partial_t I_\lambda(r,t^2)=-\lambda t b_1$ at fixed $r$ and $\dd t/\dd r=-K_2/(ta_1)$ along the branch gives
\begin{align}
 \Gamma_a'(t)&=2C[a-a_{\rm crit}(r_*(t),t)],\label{eq:envelopederivative}\\
 \frac{\dd a_{\rm crit}}{\dd r}
 &=-\frac{\lambda}{Cta_1}\{K_2(q_1-t^2b_1)+t^2a_1^2\}.\label{eq:acrit}
\end{align}
Since $\dd t/\dd r<0$, positivity of the quantity in braces in \eqref{eq:acrit} makes $a_{\rm crit}$ increase with height and hence makes $\Gamma_a'$ decrease. To isolate its sign, set $\alpha=(\lambda+2)/2\in(1,n/2)$ and $c=(1+r^2+t^2)/(2r)>1$, and normalize $W\dd\vartheta_n$ to a probability measure. Since $D=2r(c-u)$, its moments are those of
\[
 \dd\mu_c(u)=Z(c)^{-1}(c-u)^{-\alpha}\dd\vartheta_n(u),\quad
 M=\E u,\quad V=\Var(u),\quad Q=\E(1-u^2)/(n-1).
\]
The variance $V$ measures fluctuations along the direction of the observation point, while by symmetry $Q$ is the variance of each perpendicular coordinate on the tilted sphere. In these variables, $a_1=b_1(r-M)$, $e_1=b_1[(r-M)^2+V]$, and $q_1=b_1Q$. Algebra using $t^2=2rc-r^2-1$ yields
\begin{equation}\label{eq:quadratic}
 \frac{K_2(q_1-t^2b_1)+t^2a_1^2}{b_1^2}
 =Vr^2+2[Q(c-M)-cV]r+V-nQ^2.
\end{equation}
Using $cM=1-(n-\alpha)Q$ from \eqref{eq:momentidentities} in Appendix~\ref{app:moment}, we can factor one quarter of the discriminant as
\begin{equation}\label{eq:disc}
 [Q(c-M)-cV]^2-V(V-nQ^2)
 =-(V-Q)\{(n+1-2\alpha)Q^2-(c^2-1)(V-Q)\}.
\end{equation}
The two factors explain why both sides of the estimate in Appendix~\ref{app:moment} matter. Theorem~\ref{thm:moment} gives
\[
 0<V-Q<\frac{(n+1-2\alpha)Q^2}{c^2-1}.
\]
The longitudinal variance exceeds the transverse one, yet the excess is small enough that the second factor in braces is also positive. Hence the discriminant is strictly negative. Since $V>0$, the quadratic is positive for every real $r$. By \eqref{eq:acrit} and $a_1>0$, the function $a_{\rm crit}$ decreases along the branch as $r$ increases; since $r_*$ decreases with $t$, the function $t\mapsto a_{\rm crit}(r_*(t),t)$ is increasing. By \eqref{eq:envelopederivative}, $\Gamma_a$ is strictly concave on $(0,T)$.

We will also need the other consequence of the same variance comparison. Define $r_*(t)=0$ for $t\ge T$. Then
\begin{equation}\label{eq:branchfield}
 t\longmapsto I_\lambda(r_*(t),t^2)\quad\text{is strictly decreasing on }[0,\infty),
 \qquad r_*(0)=1.
\end{equation}
Indeed, for $0<t<T$, $\dd r_*/\dd q=-a_1/(2K_2)$, so
\[
 \frac{\dd}{\dd q}I_\lambda(r_*(\sqrt q),q)
 =-\frac{\lambda}{2}\left(b_1-\frac{a_1^2}{K_2}\right)
 =-\frac{\lambda b_1^2}{2K_2}(V-Q)<0 .
\]
Above $T$, the value is $(1+t^2)^{-k}$, and continuity gives the assertion at the two endpoints. This monotonicity will decide whether a spherical equilibrium configuration in a quadratic trap can stay confined to a plane.

\section{The critical threshold and support separation}\label{sec:response}

\subsection{From a global test to a single point of contact}

\begin{proof}[Proof of Theorem~\ref{thm:main}]
We first maximize on the axis. For $v=t^2$, set
\[
 f(v)=\ell-F_0(0,\sqrt v),\qquad f'(v)=h(v)-C,\qquad
 H(v)=2v f'(v)-f(v).
\]
Here $h$ is given by \eqref{eq:ballh} for $\beta\le1$ and by $(1+v)^{-k}$ for $\beta\ge1$; the two formulas agree at $\beta=1$. The derivative of $f(v)/\sqrt v$ has the sign of $H(v)$, and the gain $f$ is positive somewhere. For a ball, $f(0)=0$ and $h(0)>C$, allowing an infinite limit. For a sphere, we compare a charge on the rim with one at unit height on the axis: both have mean squared distance $2$ from the wall particles and the same trap cost at $a=0$. Since the function $w\mapsto g_s(\sqrt w)$ is strictly convex and only the axial charge has constant distance, we obtain $f(1)>0$.

The following derivatives count all possible maxima:
\begin{align}
 H'(v)&=h(v)+2vh'(v)-C,\notag\\
 H''(v)&=\frac{h'(v)}{1+v}
 \begin{cases}
 1+2\beta+(1-2k)v,&\beta\le1,\\
 3+(1-2k)v,&\beta>1 .
 \end{cases}\label{eq:axialderiv}
\end{align}
We have $H(0+)=-f(0)\ge0$. For a ball, $H'(0+)>0$ by \eqref{eq:ballh}, since the divergent leading term for $\beta<0$ is $(1+2\beta)h(v)$. For $\beta>1$, we already have $H(0+)>0$ from Lemma~\ref{lem:branch}. As $v\to\infty$, $H'(v)\to-C$ and $H(v)\to-\infty$. Since $h'<0$, $H'$ decreases and can turn only once, after which it increases to a strictly negative limit. Thus $H$ has exactly one positive zero $v_*$, with $H'(v_*)<0$. This yields the positive maximum $A$ in \eqref{eq:threshold}, and
\begin{equation}\label{eq:contact}
 t_*=\sqrt{v_*},\qquad C A=t_*[h(v_*)-C],\qquad
 \kappa_t:=\partial_{tt}G_A(0,t_*)=-2H'(v_*)>0 .
\end{equation}

For $\beta\le1$, \eqref{eq:ballradial} gives both the full comparison and strict tangential curvature. For $\beta>1$, consider the minimum $\Gamma_A$ from Section~\ref{sec:sphere}. Its values at $0$ and $T$ are $0$ and $G_A(0,T)\ge0$, respectively, so strict concavity gives positivity on $(0,T)$. In fact, $\Gamma_A(T)>0$: otherwise, its left derivative at $T$ would be strictly negative by comparison with a chord from any interior height, whereas by \eqref{eq:envelopederivative} and $r_*(T-)=0$, this derivative equals $\partial_tG_A(0,T)$, which would have to vanish at the axial minimum. Above $T$, the minimizing radius is zero. Consequently, $t_*>T$, and $J(0,v_*)<nC$ gives strict tangential curvature as well.

This proves $G_A\ge0$ and identifies its unique zero in $t>0$. By rotational symmetry, the Hessian there is
\begin{align}
 \mathcal H&=\operatorname{diag}(\kappa_r I_n,\kappa_t),\notag\\
 \frac{\kappa_r}{2}&=
 \begin{cases}
 k\displaystyle\int_0^{v_*}\frac{\tau^\beta}{(1+\tau)^{N+1}}\dd\tau,
     &\beta\le1,\\[2mm]
 C-h(v_*)+\dfrac{2k h(v_*)}{n(1+v_*)},&\beta>1 .
 \end{cases}\label{eq:kr}
\end{align}
For $a<A$, the axial point has negative cost, while for $a\ge A$, the extra tilt is nonnegative. The variational criterion \eqref{eq:fullthreshold} completes the proof.
\end{proof}

Above threshold, one obtains more than minimality. By \eqref{eq:mixture} and $G_a=G_A+2C(a-A)t$, for $a>A$,
\begin{equation}\label{eq:stability}
 I_a[\rho]-e(a)\ \ge\ \mathcal E_s(\rho-\nu)+2C(a-A)\int t\dd\rho .
\end{equation}
In particular, the mass at height at least $h>0$ is bounded by the energy excess divided by $2C(a-A)h$.

There is a uniform strip in which $G_A(r,t)\ge CAt$ for all sufficiently small $t\ge0$. For $\beta\le1$, this follows from radial minimality and the $o(t)$ estimate after \eqref{eq:ballh}; for $\beta>1$, the bound $\sup_r I_\lambda(r,0)<\infty$ ensures that the potential drop is $O(t^2)$ uniformly. This lower bound governs the first variation about the confined state. To exclude particles very close to the wall in the \emph{new} equilibrium, a different argument is needed.

\subsection{A gap between the wall and the interior mass}\label{sec:separation}

\begin{proposition}\label{prop:globalgap}
For every $a>0$, the open slab
\begin{equation}\label{eq:globalgap}
 0<t<\frac{d-\lambda}{\lambda}a
\end{equation}
contains no support point. If $0<a<A$, both parts of the measure have positive mass and
\begin{equation}\label{eq:walllower}
 \mu_a\{t=0\}\ \ge\
 C\,\frac d\lambda\left(\frac{d-\lambda}{\lambda}\right)^{\lambda-1}a^\lambda .
\end{equation}
There are also constants $c_0,a_0>0$ such that the slab $0<t<c_0$ is empty for all $|a|\le a_0$.
\end{proposition}
\begin{proof}
Since $w\ge0$, \eqref{eq:interiorforce} and \eqref{eq:interiorbound} give
\[
 C(a+t)\le t\int |x-z|^{-\lambda}\dd\mu_a(z)
 \le t\,\frac{d C}{d-\lambda},
\]
which is \eqref{eq:globalgap}. Integrating \eqref{eq:interiorforce} over $t>0$, forces between two interior particles cancel by antisymmetry, with absolute integrability ensured by \eqref{eq:interiorbound} and compactness. Since the distance from a particle at height $t$ to any wall particle is at least $t$, we obtain
\[
 C\int_{t>0}(a+t)\dd\mu_a
 \le \mu_a\{t=0\}\int_{t>0}t^{1-\lambda}\dd\mu_a .
\]
The rightmost integral is positive and finite for $0<a<A$. The function $(a+t)t^{\lambda-1}$ increases for $t\ge(d-\lambda)a/\lambda$, since its derivative has the sign of $\lambda t+(\lambda-1)a$. Its value at the lower endpoint yields \eqref{eq:walllower}.

For the last assertion, choose $D>0$ bounding the diameters of the supports for $|a|\le1$. Retaining the term involving $w$ in the force equation yields
\[
 t\ \ge\ \frac{d-\lambda}{\lambda}
 \left(a+\frac{\bar t(a)}{CD^\lambda}\right).
\]
Since $A>0$, we have $\bar t(0)>0$, and continuity in \eqref{eq:allresponse} gives the uniform gap.
\end{proof}

\begin{proposition}\label{prop:localization}
As $a\uparrow A$,
\begin{equation}\label{eq:localization}
 m_a:=\mu_a\{t>0\}>0,\qquad m_a\to0,\qquad
 \sup_{\substack{x\in\supp\mu_a\\t>0}} |x-x_*|\longrightarrow0 ,
 \quad x_*=(0,t_*).
\end{equation}
\end{proposition}
\begin{proof}
Suppose $a_j\uparrow A$, $x_j\in\supp\mu_{a_j}$, and $t_j>0$. The compactness and continuity results of Section~\ref{sec:variational} yield, along a subsequence, $x_j\to x$, $\mu_{a_j}\rightharpoonup\nu$, and $\ell_{a_j}\to\ell+CA^2$. Joint lower semicontinuity of the potential follows by truncating the kernel from above on this fixed compact set. Since $\Phi_{a_j}(x_j)\le\ell_{a_j}$, we obtain $G_A(x)\le0$.

By \eqref{eq:globalgap}, the limit satisfies $t\ge(d-\lambda)A/\lambda>0$, and therefore $x=x_*$ by uniqueness of the positive-height zero. This proves uniform localization. Weak convergence to the wall measure now forces $m_a\to0$, and $m_a>0$ follows from Theorem~\ref{thm:main}.
\end{proof}

The proof explains why the restriction $\lambda<d$ matters twice: it leaves a positive power in the flux at the origin and a strictly positive coefficient in \eqref{eq:interiorbound}. At the Coulomb exponent, that coefficient vanishes, and the argument no longer excludes a component adjoining the wall.

\section{Adjustment of the wall measure}\label{sec:wall}

Removing mass from the wall alters the repulsion among the remaining particles. For negative $s$, the energy saved by allowing them to rearrange enters the leading coefficient, so a fixed wall profile would yield an incorrect coefficient. We solve the conditional problem first, keeping the distribution of the removed mass fixed.

Dragnev, Orive, Saff and Wielonsky studied the field of an attracting point above a hyperplane \cite[Section~4.1]{DOSWplane} and that of a repelling point above a prescribed ball \cite[Theorem~3.4]{DOSWball}. Here the quadratic trap fixes no outer boundary in advance; we must determine both that boundary and the distribution it encloses, for an extended source of small mass.

Let $\eta$ be a tangentially rotation-invariant probability measure supported in a sufficiently small fixed ball about $x_*$. For $u\ge0$, set
\[
 \phi(u)=U^\eta(\sqrt u\,\mathbf e_1,0),\qquad
 \phi_*(u)=g_s(\sqrt{u+v_*}).
\]
These functions are smooth with uniform bounds on every fixed compact interval; at $u=0$, this follows by even Taylor expansion in $\sqrt u$, using the positive distance of the source from the wall. In any fixed $C^j$ norm there,
\begin{equation}\label{eq:phidistance}
 \|\phi-\phi_*\|_{C^j}\le K_j\int |z-x_*|\dd\eta(z).
\end{equation}
Indeed, this follows by taking the difference of the smooth kernels and their tangential derivatives through order $2j+2$ and then using evenness. In particular, $\phi''$ is positive on any prescribed compact interval if the source ball is small enough, since $\phi_*''(u)=k(u+v_*)^{-k-1}/2$.

Let $w_m$ be the wall measure of mass $1-m$ minimizing
\begin{equation}\label{eq:wallopt}
 \mathcal E_s(w)+\int [C|y|^2+2m\phi(|y|^2)]\dd w(y) .
\end{equation}
Write $l_m$ for the minimum of its field
\[
 P_m(u)=2U^{w_m}(\sqrt u\,\mathbf e_1,0)+Cu+2m\phi(u),
 \qquad l_0=\ell .
\]
We omit $Ca^2$ here. Throughout this section, $m\ge0$ is small and the estimates are uniform in $\eta$. The formula for $w_m$ remains well-defined even for a point source with infinite self-energy, since \eqref{eq:wallopt} contains no such term.

\subsection{The spherical case: radial adjustment}

For $\beta\ge1$, set $c=c_{n,s}$. Then
\begin{equation}\label{eq:point-radius}
 w_m=(1-m)\sigma_{R_m},\qquad
 C=\frac{(1-m)c}{2R_m^\lambda}-2m\phi'(R_m^2).
\end{equation}
The scalar equation $P_m'(R_m^2)=0$ has a smooth solution near $R_0=1$, since the radius derivative of its right-hand side at $m=0$ is $-\lambda c/2$.

To check minimality among all measures, observe that $U^{\sigma_R}(\sqrt u\,\mathbf e_1,0)$ is convex in $u$. Indeed, let $I(r)$ be the spherical average of $|r\mathbf e_1-y|^{-\lambda}$ for radius $R$, which is nonincreasing by Section~\ref{sec:sphere} for $\lambda<n-2$ and by the Newton shell formula at equality. For $V(r)=U^{\sigma_R}(r\mathbf e_1,0)$,
\[
 V'(r)/r=-(n-\lambda)\int_0^1 z^{n-1}I(rz)\dd z ,
\]
which follows by integrating the radial Laplacian and shows that $V'(r)/r$ is nondecreasing. Therefore, $P_m$ is convex throughout any fixed large compact interval in $u$, by our choice of source ball; outside such an interval, it exceeds its value at $R_m^2$ by uniform quadratic growth in $r$. The interval can be chosen first, using only $1/2<R_m<2$ and a fixed bound on the sources. The equilibrium inequalities and strict convexity in the measure prove \eqref{eq:point-radius}.

For a point at height $t>0$, the term $-2\phi'(u)$ equals $(u+t^2)^{-k}$. In this case, the argument works for every $0<m<1$, since the right-hand side of \eqref{eq:point-radius} decreases from infinity to zero and the field is convex on the entire half-line.

\subsection{The ball case: adjustment of radius and density}\label{sec:abel}

For $-1/2<\beta<1$, let $\nu_v$ be the dilation of $\nu$ by $\sqrt v$ on the wall, and write $T_v(u)=2U^{\nu_v}(\sqrt u\,\mathbf e_1,0)$. Formula \eqref{eq:ellipsoid} gives
\begin{align}
 T_v'(u)&=-k\int_{(u-v)_+}^\infty\frac{\tau^\beta}{(v+\tau)^{N+1}}\dd\tau,
 \qquad T_v'(0)=-Cv^{-k},\notag\\
 T_v''(u)&= k u^{-N-1}(u-v)^\beta\mathbf1_{u>v} .\label{eq:ballsecond}
\end{align}
The second derivative is locally integrable, even at $v$ when $\beta<0$. A ball of squared radius $v$ thus contributes to the second derivative only \emph{outside} that ball, which makes the problem of canceling the second derivative of $2m\phi$ triangular in the radius.

We seek a superposition consisting of one outer radius $\sqrt B$ and a continuous distribution of smaller radii,
\begin{equation}\label{eq:layers}
 w_m=d_m B^k\nu_B+m\int_0^B v^k\nu_v\,j(v)\dd v.
\end{equation}
On $0<u<B$, \eqref{eq:ballsecond} reduces $P_m''=0$ to
\begin{equation}\label{eq:abel}
 \int_0^u (u-v)^\beta v^k j(v)\dd v=F(u),\qquad
 F(u)=-\frac2k u^{N+1}\phi''(u).
\end{equation}
The inversion uses only the beta integral. Define, on a fixed interval reaching beyond $B$,
\begin{equation}\label{eq:inversion}
 j(v)=\frac{v^{-k}}{\Gamma(1+\beta)\Gamma(1-\beta)}
   \frac{\dd^2}{\dd v^2}\int_0^v(v-u)^{-\beta}F(u)\dd u .
\end{equation}
The integral before differentiation is $v^{k+2}$ times a smooth function, by $u=vz$ and $N-\beta=k$, so $j$ extends smoothly to zero with uniform derivative bounds. To verify the inverse, convolve the integral with $v^\beta$ on the positive half-line; the two power kernels convolve to $\Gamma(1+\beta)\Gamma(1-\beta)v$. Differentiating twice gives \eqref{eq:abel}, since $\int_0^v (v-u)^{-\beta}F(u)\dd u$ and its first derivative vanish at $v=0$.

The conditions $P_m'(0)=0$ and $w_m(\R^n)=1-m$ read
\begin{align}
 d_m&=1+m\left(\frac{2\phi'(0)}C-\int_0^B j(v)\dd v\right),\notag\\
 d_m B^k +m\int_0^B v^k j(v)\dd v&=1-m.\label{eq:outerradius}
\end{align}
After substitution, the derivative of the left-hand side of the mass equation in $B$ at $m=0,B=1$ is $k>0$. Hence $B=1+O(m)$ and $d_m=1+O(m)$ are smooth in $m$. Differentiations of the superposition are justified by $v^k|T_v'|\le C$, and by local integrability in \eqref{eq:ballsecond} after integration against $v^k |j(v)|\dd v$ (the integral on $0<v<u$ is bounded even at $u=0$).

The layer weights can have either sign. To check positivity of the resulting measure, we write its density at $u=|y|^2<B$, up to the common positive normalization in \eqref{eq:walllaw}, as
\[
 d_m(B-u)^{-\beta}+m\int_u^B(v-u)^{-\beta}j(v)\dd v.
\]
The second term divided by the first is $O(m(B-u))$, so the entire ball is occupied. Outside it, \eqref{eq:abel} with upper limit $u>B$ yields
\[
 \frac{u^{N+1}}k P_m''(u)
 =d_m B^k(u-B)^\beta-m\int_B^u v^k j(v)(u-v)^\beta\dd v .
\]
On a fixed bounded interval, the second term is $O(m(u-B)^{1+\beta})$. The field is therefore constant on the ball and increasing outside it up to any prescribed large radius for sufficiently small $m$. Uniform growth beyond that radius follows from bounded support and mass. This verifies the equilibrium inequalities for \eqref{eq:layers}.

\subsection{Asymptotics of the wall support radius}\label{sec:wallshrink}

The adjustment of the radius has opposite signs for a ball and a sphere. Denote the radius of the actual wall support by $R_{\rm w}(a)$. Then
\begin{equation}\label{eq:wallshrink}
 R_{\rm w}(a)=1+\frac{m_a}{\lambda C}
 \begin{cases}
 -\kappa_r/2,&\beta<1,\\
 h(v_*)-C,&\beta\ge1
 \end{cases}
 +o(m_a).
\end{equation}
The second coefficient in braces is positive by \eqref{eq:contact}. For a sphere, the emerging mass pushes the remaining particles outward; a ball, by contrast, can redistribute mass within its support, and its outer radius decreases.

To compute the coefficient, it suffices to take $\phi=\phi_*$, by \eqref{eq:phidistance}, localization, and the uniform implicit equations. The derivative in the spherical case follows at once from \eqref{eq:point-radius}. For a ball, the source on the axis yields
\[
 j(v)=b'(v),\qquad b(v)=\frac{v_*^{-k}}C(1+v/v_*)^{-N-1}.
\]
To verify this formula, substitute $x=(1+u/v_*)v/[u(1+v/v_*)]$ into \eqref{eq:abel}; the beta integral gives $-u^{N+1}(u+v_*)^{-k-1}$. The first equation in \eqref{eq:outerradius} gives $d_m=1-m b(B)$, and integrating by parts in the mass equation yields
\[
 B^k=1-m+mk\int_0^B v^{k-1}b(v)\dd v
     =1-\frac{mk}{C}\int_0^{v_*/B}\frac{x^\beta}{(1+x)^{N+1}}\dd x .
\]
The last change of variables is $x=v_*/v$. At $m=0$, the integral times $k$ equals $\kappa_r/2$ by \eqref{eq:kr}, and setting $R_{\rm w}=\sqrt B$ proves \eqref{eq:wallshrink}.

\subsection{The cost of transferring mass}\label{sec:transfer}

The formulas yield two smooth scalar functions of $m$, namely $l_m$ and $\int\phi\dd w_m$, where we abbreviate $\phi(|y|^2)$ to $\phi$. In the ball case, we use
$l_m=2U^{w_m}(0)+2m\phi(0)$, where $v^k U^{\nu_v}(0)$ is a constant times $v$ if $s\ne0$, and $v[U^\nu(0)-\tfrac12\log v]$ if $s=0$. In the spherical case, we evaluate at $R_m^2$. These expressions involve smooth implicit parameters near $1$ and integrals with a fixed lower endpoint, so their first two derivatives are uniformly bounded. Define
\begin{equation}\label{eq:Lstar}
 L(\phi)=\left.\frac{\dd}{\dd m}
 \left(\int\phi\dd w_m-\frac{l_m}{2}\right)\right|_{m=0},
 \qquad L_*=L(\phi_*).
\end{equation}
The formulas \eqref{eq:point-radius} or \eqref{eq:inversion}--\eqref{eq:outerradius}, differentiated once, give
\begin{equation}\label{eq:Lcontinuity}
 |L(\phi)-L_*|\le K\int|z-x_*|\dd\eta(z).
\end{equation}
Indeed, $j$ depends linearly and continuously on $\phi$ in the $C^4$ norm on a fixed interval, and all other operations are smooth there, so the bound follows from \eqref{eq:phidistance}. Similarly, for any smooth test function on a neighborhood of the wall support, integration against $w_m-\nu$ is $O(m)$ times its $C^1$ norm there and on the enclosed ball.

\begin{lemma}\label{lem:transfer}
For $\eta$ of finite energy, write $J_a(m,\eta)=I_a[w_m+m\eta]$. Then
\begin{align}
 \partial_m J_a(m,\eta)
 &=\int G_a\dd\eta+2m[\mathcal E_s(\eta)+L(\phi)]+O(m^2),\label{eq:massbalance}\\
 J_a(m,\eta)-e_{\rm sat}(a)
 &=m\int G_a\dd\eta+m^2[\mathcal E_s(\eta)+L(\phi)]+O(m^3).\label{eq:energybalance}
\end{align}
The error constants are independent of $\mathcal E_s(\eta)$. For $s<0$, $L_*>0$.
\end{lemma}

\begin{proof}
Compare $m$ and $m+h$ at fixed $\eta$. Positivity of the quadratic difference and the equilibrium inequalities on the wall give, for $h>0$,
\[
 J_a(m+h,\eta)-J_a(m,\eta)
 \ge h\left[\int\Phi_a^{w_m+m\eta}\dd\eta-l_m-Ca^2\right].
\]
Interchanging the two masses yields the reverse bound with $m+h$ inside the brackets. By continuity, the derivative equals the bracket, which can be written as
\[
 \int G_a\dd\eta+2m\mathcal E_s(\eta)
       +2\int\phi\dd(w_m-\nu)-(l_m-\ell).
\]
Taylor expansion of the last two terms and integration in $m$ yield the two formulas. In particular, no derivative of a moving singular measure in energy norm is needed.

For $s<0$, set $\eta=\delta_{x_*}$ and $a=A$, so that both $\mathcal E_s(\eta)$ and $G_A(x_*)$ vanish. Set $\zeta=w_m+m\eta-\nu$ and let $\xi$ be the difference of the unit charges at $x_*$ and its reflection across the wall. The potential of $\xi$ vanishes on the wall, and $U^\xi(x_*)=-g_s(2t_*)>0$. Cauchy--Schwarz for \eqref{eq:gaussianpositivity} gives
\[
 J_A(m,\eta)-e_{\rm sat}(A)\ge\mathcal E_s(\zeta)
 \ge\frac{m^2|g_s(2t_*)|^2}{\mathcal E_s(\xi)} .
\]
Dividing by $m^2$ and letting $m\downarrow0$ completes the proof.
\end{proof}

For a sphere, this cost has a simple closed form. With $h_*=h(v_*)$,
\begin{equation}\label{eq:sphereL}
 L_*=\mathcal E_s(\nu)-2\phi_*(1)-\frac{(c-2h_*)^2}{2c\lambda}.
\end{equation}
Indeed, with the radius held at $1$, the coefficient excluding the detached self-energy is $\mathcal E_s(\nu)-2\phi_*(1)$. For radius $1+u$, the additional quadratic terms are $(c-2h_*)mu+c\lambda u^2/2$, obtained by differentiating \eqref{eq:wallopt} for a sphere; minimizing in $u$ gives the subtraction in \eqref{eq:sphereL}. This computation involves only the wall and the cross interaction, so it remains valid when a point would have infinite energy.

For a ball, the coefficient also reduces to quadratures. Define
\[
 D(v)=v^k\big[U^{\nu_v}(0)-U^{\nu_v}(x_*)\big]
 =\frac k2\int_0^\infty\frac{x^\beta\min\{v,v_*/x\}}{(1+x)^N}\dd x .
\]
The equality follows from \eqref{eq:ellipsoid} by scaling. We have $D(0+)=0$ and $D'(v)=(k/2)\int_0^{v_*/v}x^\beta(1+x)^{-N}\dd x$. Thus
\begin{equation}\label{eq:ballL}
 L_*=-g_s(t_*)+\frac{\kappa_r}{\lambda C}D'(1)+\int_0^1 b(v)D'(v)\dd v .
\end{equation}
Indeed, for the point source, $\int\phi_*\dd w_m-l_m/2=-d_mD(B)-m\int_0^B b'(v)D(v)\dd v-mg_s(t_*)$; integrating by parts and using $B'(0)=-\kappa_r/(\lambda C)$ gives the stated formula. In particular, the response constants require no solution of an additional variational problem on the wall.

\section{The mass and size of the detached component}\label{sec:detachment}

By Proposition~\ref{prop:localization}, the detached particles remain at distance $t_*+o(1)$ from the wall, while their spread around their own center has a different scale. Let $\eta_a$ be the conditional probability measure off the wall and $\bar x_a$ its barycenter. Lemma~\ref{lem:blowup} and \eqref{eq:mean}, proved below, give
\begin{equation}\label{eq:critical-blowup}
 \left(x\mapsto\frac{x-\bar x_a}{m_a^{1/\lambda}}\right)_\#\eta_a
 \ \rightharpoonup\ \rho_* ,
 \qquad
 \rho_*=\arg\min_{\rho\in\mathcal P(\R^d)}
 \left\{\mathcal E_s(\rho)+\tfrac12\int z^\mathsf T\mathcal H z\dd\rho(z)\right\}.
\end{equation}
Here $\#$ denotes the pushforward measure. The rescaled supports remain bounded and their second moments converge to a positive limit. Consequently, the root-mean-square radius has order $\delta^{1/\lambda}$ for negative $s$, $\sqrt{\delta/\log(1/\delta)}$ at $s=0$, and $\sqrt\delta$ for positive $s$.

\subsection{The local quadratic trap}

Write $a=A-\delta$, $m=m_a$, and $\mu_a=w_m+m\eta_a$, where $\eta_a$ is the conditional probability measure off the wall. Proposition~\ref{prop:localization} and tangential symmetry make Section~\ref{sec:wall} applicable. For now, hold $m$ and the wall measure fixed; the rest of the gas experiences the smooth external field
\[
 W_a(x)=2U^{w_m}(x)+V_a(x).
\]
On a fixed small ball about $x_*$, the smooth-test estimate following \eqref{eq:Lcontinuity} gives
\[
 W_a=G_A+\ell+CA^2+O(m+\delta)
\]
in every fixed $C^j$ norm, since all wall sources lie at a positive distance from the ball. Because $\mathcal H>0$, $W_a$ has a unique minimum $x_c$ there, lying on the axis, with
\begin{equation}\label{eq:center}
 x_c=x_*+O(m+\delta),\qquad \nabla^2W_a(x_c)=\mathcal H+O(m+\delta).
\end{equation}
One can choose the ball small enough that the Hessian is uniformly positive throughout; existence follows by comparing its boundary values with that at $x_*$, and the displacement estimate follows by integrating the Hessian along the segment from $x_*$ to $x_c$.

For a cloud of size $\varepsilon$, the change in external energy has scale $m\varepsilon^2$, while the self-interaction has scale $m^2\varepsilon^{-s}$ for $s\ne0$. At $s=0$, its dependence on size is $-m^2\log\varepsilon$, whose derivative with respect to $\log\varepsilon$ has size $m^2$. Both balances lead to the same choice,
\[
 \varepsilon=m^{1/\lambda},\qquad
 \rho_a=\left(x\mapsto (x-x_c)/\varepsilon\right)_\#\eta_a .
\]
The choice of center $x_c$ is essential: for $\lambda<1$, its displacement can exceed the size of the cloud.

\begin{lemma}\label{lem:blowup}
The supports of $\rho_a$ are uniformly bounded. The measures $\rho_a$ converge weakly to the unique minimizer $\rho_*$ of
\begin{equation}\label{eq:localproblem}
 \mathcal J(\rho)=\mathcal E_s(\rho)+\int Q(z)\dd\rho(z),\qquad
 Q(z)=\tfrac12 z^\mathsf{T}\mathcal H z,\qquad z\in\R^d .
\end{equation}
The interaction energies converge as well. If $E_*=\mathcal E_s(\rho_*)$, $q_*=\int Q\dd\rho_*$, and $J_*=E_*+q_*$, then
\begin{equation}\label{eq:virial}
 q_*>0,\qquad 2q_*=
 \begin{cases}sE_*,&s\ne0,\\1,&s=0.\end{cases}
\end{equation}
\end{lemma}

\begin{proof}
Minimization at fixed wall and mass, followed by division by $m\varepsilon^2$, shows that $\rho_a$ minimizes
\begin{equation}\label{eq:scaledproblem}
 \mathcal E_s(\rho)+\int Q_a\dd\rho,\qquad
 Q_a(z)=\frac{W_a(x_c+\varepsilon z)-W_a(x_c)}{\varepsilon^2}
\end{equation}
on the rescaled half-space. For $s=0$, we have also dropped the constant $-\log\varepsilon$. On fixed compact sets, $Q_a\to Q$ in $C^2$. On the entire support of $\rho_a$, we have $Q_a(z)\ge c_1|z|^2$ for some $c_1>0$, by localization and uniform convexity in the original coordinates.

A fixed smooth, compactly supported test probability measure is admissible for all sufficiently small $\delta$. It yields a uniform energy bound and hence a uniform second-moment bound, by absorbing the negative part of the kernel as in Lemma~\ref{lem:wellposed}. The field $2U^{\rho_a}+Q_a$ equals a constant $\rho_a$-almost everywhere; that constant is twice the minimum in \eqref{eq:scaledproblem} minus $\int Q_a\dd\rho_a$, and is therefore bounded above. On the support, the field is bounded below by $c_1|z|^2/2-c_2$ by the second-moment bound. This proves uniform compactness.

Problem \eqref{eq:localproblem} admits a unique compactly supported minimizer by the same direct argument. Using it as a competitor in \eqref{eq:scaledproblem}, lower semicontinuity on a common compact set shows that every limit minimizes \eqref{eq:localproblem} and that the minimum values converge. Since the external terms converge, so do the interaction energies.

The minimizer is centered by symmetry. It cannot be a point mass, by infinite energy for $s\ge0$ and, for $s<0$, by comparison with a smooth probability measure dilated to a small radius $R$, whose negative interaction of order $R^{-s}$ dominates its $O(R^2)$ trap cost. Differentiating the energy of the dilation of $\rho_*$ at scale $1$ gives \eqref{eq:virial}.
\end{proof}

In particular, the conditional root-mean-square radius about the barycenter satisfies
\begin{equation}\label{eq:critical-rms}
 \left(\int|x-\bar x_a|^2\dd\eta_a(x)\right)^{1/2}
 \sim \varepsilon\left(\int|z|^2\dd\rho_*(z)\right)^{1/2},
 \qquad \bar x_a=\int x\dd\eta_a(x).
\end{equation}
We will need a more precise estimate for the mean. Translating $\eta_a$ in either direction is admissible locally by separation, and leaves the self-interaction unchanged, so $\int\nabla W_a\dd\eta_a=0$. Expanding about $x_c$ and using \eqref{eq:center} gives
\begin{equation}\label{eq:mean}
 \bar x_a=x_c+O(\varepsilon^2).
\end{equation}

\subsection{The mass balance and the force}

\begin{proof}[Proof of Theorem~\ref{thm:detachment}]
Vary the transferred mass with $\eta=\eta_a$ fixed, allowing the wall to readjust. At the actual mass $0<m<1$, \eqref{eq:massbalance} vanishes. Setting $b_*=2Ct_*$ and $D_0=m+\delta$, Taylor expansion at $x_*$ together with \eqref{eq:center}, \eqref{eq:mean}, and Lemma~\ref{lem:blowup} yields
\begin{align*}
 \int G_a\dd\eta_a
 &=-b_*\delta+q_*\varepsilon^2+o(\varepsilon^2)+O(D_0^2),\\
 L(\phi)&=L_*+O(D_0+\varepsilon).
\end{align*}
Indeed, $G_A$ and its gradient vanish at $x_*$; the mixed term in its quadratic expansion is $O(D_0\varepsilon^2)$ by \eqref{eq:mean}, and the cubic remainder is $O((D_0+\varepsilon)^3)$. The tilt contributes $-2C\delta\int t\dd\eta_a$. For $s\ne0$, the self-energy scales exactly as $m\mathcal E_s(\eta_a)=\varepsilon^2\mathcal E_s(\rho_a)$. Consequently,
\begin{equation}\label{eq:scalarbalance}
 b_*\delta=2L_*m+\xi_s J_*m^{2/\lambda}
                 +o(m^{2/\lambda})+O((m+\delta)^2),\qquad
 \xi_s=1+2/\lambda \quad(s\ne0).
\end{equation}
Here $q_*+2E_*=\xi_s J_*$ by \eqref{eq:virial}, and $m\varepsilon$ is absorbed into the remainders since $m/\varepsilon\to0$ for $\lambda>1$ and $\varepsilon\le m$ otherwise.

The sign of the local term plays a decisive role. For $s\ne0$, \eqref{eq:virial} yields $J_*=(s+2)q_*/s$ with $q_*>0$, so $J_*<0$ for $s<0$ and $J_*>0$ for $s>0$. In the former case, the local term in \eqref{eq:scalarbalance} is smaller in magnitude than the linear wall term.

If $s<0$, then $2/\lambda>1$ and $L_*>0$. Absorbing the smaller terms gives $m\sim M\delta$, where $M=b_*/(2L_*)$, and substituting once more yields
\begin{equation}\label{eq:negativerefine}
 m=M\delta+O(\delta^2+\delta^{2/\lambda}).
\end{equation}
For $-1<s<0$, the first correction is
\[
 m=M\delta-\frac{\xi_s J_*}{2L_*}(M\delta)^{2/\lambda}
     +o(\delta^{2/\lambda}).
\]
If $s>0$, then $0<2/\lambda<1$ and $J_*>0$; now $2L_*m$ is of lower order, and \eqref{eq:scalarbalance} gives the positive-power scaling in \eqref{eq:critical-laws}.

For $s=0$, we have $\varepsilon^2=m$ and $\mathcal E_0(\eta_a)=\tfrac12\log(1/m)+\mathcal E_0(\rho_a)$, so
\begin{equation}\label{eq:logfine}
 b_*\delta=m\big[\log(1/m)+2L_*+2J_*-\tfrac12+o(1)\big]+O(\delta^2).
\end{equation}
In particular, $m\log(1/m)\sim b_*\delta$, so $\log(1/m)\sim L_\delta:=\log(1/\delta)$ and $m\sim b_*\delta/L_\delta$. Then $\delta^2=o(m)$, and one more substitution yields
\[
 m=\frac{b_*\delta}{L_\delta+\log L_\delta+2L_*+2J_*-\tfrac12-\log b_*+o(1)} .
\]

Finally, \eqref{eq:allresponse} and \eqref{eq:mean} give
\begin{equation}\label{eq:forcesaving}
 e'(a)-2Ca=2Cm\int t\dd\eta_a
   =b_*m+O\big(m(m+\delta+\varepsilon^2)\big).
\end{equation}
For the local formula \eqref{eq:excessprofile}, divide the integral in \eqref{eq:wallpressure} by $m$. Its integrand averaged against $\eta_a$ converges uniformly for bounded $y$ to $t_*(|y|^2+t_*^2)^{-k}$ by \eqref{eq:localization} and separation. Moreover, $w_m\rightharpoonup\nu$. The limiting measure in \eqref{eq:excessprofile} has mass $2t_* h(v_*)=2C(A+t_*)$ by \eqref{eq:contact}, consistent with the missing wall mass $m$.

Integrating \eqref{eq:forcesaving} from $A-\delta$ to $A$ proves \eqref{eq:gain}. For the logarithm, the substitution $u=\delta v$ yields $\int_0^\delta u/\log(1/u)\dd u\sim \delta^2/(2L_\delta)$ by dominated convergence. For $s<0$, \eqref{eq:negativerefine} gives the stronger error $O(\delta^3+\delta^{1+2/\lambda})$ in the energy gain. This also proves the assertions on one-sided derivatives, without differentiating an energy remainder.
\end{proof}

For $s=0$, the energy has a second derivative at $A$, yet its departure from the confined parabola exceeds every power $\delta^{2+\alpha}$ with $\alpha>0$. For $0<s<2$, the departure has order $\delta^{2+s/2}$. Thus a locally H\"older continuous second derivative across $A$ is impossible for any positive exponent in the logarithmic case, and for exponents greater than $s/2$ in the latter range. These conclusions concern regularity at the transition and require no smoothness assumption on the partially confined phase.

\subsection{Spatial resolution of pressure measurements}\label{sec:resolution}

The local law \eqref{eq:excessprofile} requires measuring the wall mass in addition to the pressure. Suppose instead that only the pressure and the fully confined equilibrium $\nu$ are known. At the same wall position $a$, a gas held entirely on the wall would exert pressure $2Ca\,\nu$. Write
\[
 P_a^{\rm ex}=\Pi_a-2Ca\,\nu,\qquad
 F_a^{\rm ex}=P_a^{\rm ex}(\R^n)=e'(a)-2Ca,\qquad
 D_a=\sup_{E\subset\R^n\ {\rm Borel}} |P_a^{\rm ex}(E)|.
\]
Thus $D_a$ is the largest absolute force change on a patch, which may itself depend on $a$. Since $F_a^{\rm ex}>0$ below threshold, $D_a$ equals the total mass of the positive part of $P_a^{\rm ex}$, and it can greatly exceed $F_a^{\rm ex}$.

\Needspace{12\baselineskip}
\begin{corollary}[Smooth test functions and the maximal local force excess]\label{cor:resolution}
Let $-2<s<d-2$ and $a\uparrow A$. For each smooth compactly supported test function $f$, the ratio $P_a^{\rm ex}(f)/F_a^{\rm ex}$ converges to $\mathcal R(f)$, where the linear functional $\mathcal R$ is given in \eqref{eq:fixedpatch} below. This functional is represented by a finite signed measure if and only if $\beta\le0$, that is, $s\ge d-3$. Letting $\mathcal R^+$ denote its positive part in that case,
\begin{equation}\label{eq:resolution}
 D_a\sim
 \begin{cases}
 F_a^{\rm ex}\,\mathcal R^+(\R^n),&-1/2<\beta\le0,\\[1mm]
 \displaystyle\frac{2CA}{(1-\beta)B(1-\beta,N)}
  \left(\frac{\kappa_r m_a}{\lambda C}\right)^{1-\beta},&0<\beta<1,\\[2mm]
 2CA,&\beta\ge1 .
 \end{cases}
\end{equation}
\end{corollary}

\begin{proof}
Set $\dot R=\lim (R_{\rm w}(a)-1)/m_a$ as given by \eqref{eq:wallshrink}. For $\beta<1$, define
\[
 \mathcal K(f)=\int_0^1 v^k b'(v)\,[\nu_v(f)-\nu(f)]\dd v
\]
with $b$ from Section~\ref{sec:wallshrink}, and for $\beta\ge1$ set $\mathcal K=0$. Then
\begin{equation}\label{eq:fixedpatch}
 \mathcal R(f)=\frac1C\int\frac{f(y)}{(|y|^2+v_*)^k}\dd\nu(y)
 +\frac A{t_*}\left[\dot R\int y\cdot\nabla f\dd\nu-\nu(f)+\mathcal K(f)\right].
\end{equation}
Indeed, \eqref{eq:excessprofile} and \eqref{eq:gain} yield the first term. For the second, let $m=m_a$ and $B_a=R_{\rm w}(a)^2$, and let $\nu_v$ also denote dilation by $\sqrt v$ in the spherical case. For a ball, \eqref{eq:layers} and conservation of mass yield
\[
 w_m=(1-m)\nu_{B_a}+m\mathcal K_m,\qquad
 \mathcal K_m=\int_0^{B_a} v^k j(v)(\nu_v-\nu_{B_a})\dd v,
\]
whereas for a sphere we set $\mathcal K_m=0$. In the ball case, $j$ converges uniformly to $b'$ by \eqref{eq:phidistance} and \eqref{eq:inversion}. Moreover, $\nu_{B_a}\to\nu$ in total variation by continuity of dilations of the ball density in $L^1$, so $\mathcal K_m\to\mathcal K$ in total variation. Differentiating $v\mapsto\nu_v(f)$ at $v=1$ gives \eqref{eq:fixedpatch}. In particular, $\mathcal R(1)=1$ by \eqref{eq:contact}, obtained by choosing $f\in C_c^\infty(\R^n)$ equal to $1$ on the common support. For a sphere, the formula simplifies to
\[
 \mathcal R(f)=\nu(f)+\frac{A^2}{\lambda t_*^2}\int y\cdot\nabla f\dd\nu .
\]

Only the derivative of the dilation can fail to be a measure. For $\beta>0$, choose a uniformly bounded radial test function $f_\epsilon\in C_c^\infty(\R^n)$ rising from $0$ to $1$ across a layer of width $\epsilon$ around $|y|=1$, with radial derivative at least $c/\epsilon$ on the middle half of this layer, and cut off beyond radius $2$. Its derivative term grows at least like $\epsilon^{-\beta}$ for a ball by \eqref{eq:layermass} in Section~\ref{sec:geometry}, and like $\epsilon^{-1}$ for a sphere. Since $\dot R\ne0$, no finite signed measure represents $\mathcal R$.

For $\beta<0$, the density in \eqref{eq:walllaw}, extended by zero to $\R^n$, lies in $W^{1,1}(\R^n)$. Its dilation is therefore differentiable in $L^1$ at radius $1$, as follows by integrating the radial derivative and invoking strong continuity of dilations. Since $w_m\to\nu$ in total variation and the multiplying functions converge uniformly, the convergence in \eqref{eq:excessprofile} holds in total variation for every ball law. Hence $P_a^{\rm ex}/F_a^{\rm ex}\to\mathcal R$ in total variation for $\beta<0$.

For $\beta=0$, set $u=|y|^2$. Then $B_a<1$ and
\[
 \nu_{B_a}-\nu=(B_a^{-N}-1)\mathbf1_{u<B_a}\nu-\mathbf1_{B_a\le u\le1}\nu .
\]
After division by $m$, the first term converges in total variation to $-2N\dot R\,\nu$, while the positive measure $m^{-1}\mathbf1_{B_a\le u\le1}\nu$ being subtracted converges weakly to $-2N\dot R\,\sigma_1$. Its mass is confined to a shrinking annulus on which all remaining rescaled terms have vanishing total variation, because their limits have densities. Thus $\mathcal R$ is a finite signed measure, and the total masses of the positive parts converge at $\beta=0$ as well.

For $0<\beta<1$, the missing outer annulus has mass
\[
 \nu\{B_a\le u\le1\}\sim\frac{(1-B_a)^{1-\beta}}{(1-\beta)B(1-\beta,N)} .
\]
On $u<B_a$, the density of $\nu_{B_a}$ relative to $\nu$ is $B_a^{-k}[(1-u)/(B_a-u)]^\beta>1$, so the positive part of $\nu_{B_a}-\nu$ has precisely the mass of that annulus. Replacing $2Ca(\nu_{B_a}-\nu)$ by $P_a^{\rm ex}$ incurs an $O(m)$ error in total variation by the wall decomposition and \eqref{eq:wallpressure}. Since $1-B_a\sim\kappa_r m/(\lambda C)$, this yields the middle row of \eqref{eq:resolution}. Finally, for $\beta\ge1$, the two pressure measures are supported on distinct spheres because $R_{\rm w}(a)>1$, and hence $D_a=e'(a)\to2CA$.
\end{proof}

\section{Planarity of the detached cloud}\label{sec:shape}

The same exponent $s=d-5$ that separates a disk of pressure from a sphere at first contact reappears at the other end. For smaller $s$, the entire gas near confinement consists of two parallel spheres, one carrying the pressure and the other at positive height. At equality, the cloud can appear spherical on the scale of its radius even though its support occupies more than one height. To distinguish these possibilities, we first test the two curvatures in the limiting problem and then return to the exact force equation.

\begin{theorem}[Two parallel spheres]\label{thm:two}
For fixed $d\ge2$, $-2<s<d-2$, and all sufficiently small $\delta>0$, the detached component lies in a plane parallel to the wall if and only if $s<d-5$. In that case, the equilibrium is a convex combination of uniform probability measures on two parallel $(d-2)$-spheres: the one on the wall has radius $1+O(m_a)$, while the other has height tending to $t_*$ and radius asymptotic to
\[
 (2C/\kappa_r)^{1/\lambda}\,m_a^{1/\lambda}.
\]
At $s=d-5$, the rescaled limit in \eqref{eq:critical-blowup} is still a uniform sphere parallel to the wall, although the detached component itself cannot lie in such a plane for small $\delta>0$.
\end{theorem}

\subsection{An exact test for the limiting shape}

Let $R_*=(2C/\kappa_r)^{1/\lambda}$. If the minimizer $\rho_*$ of \eqref{eq:localproblem} lies in a plane parallel to the wall, symmetry forces that plane to be $z_t=0$. Minimization within it forces the measure to be the dilation of $\nu$ by $R_*$, embedded in that plane.

\begin{proposition}\label{prop:plane}
This planar candidate minimizes \eqref{eq:localproblem} if and only if
\begin{equation}\label{eq:plane}
 \frac{\kappa_t}{\kappa_r}\ge \Theta_{n,s},\qquad
 \Theta_{n,s}=
 \begin{cases}
 +\infty,&\beta\le0,\\
 N/\beta,&0<\beta\le1,\\
 1+k/(n-2k-1),&\beta>1 .
 \end{cases}
\end{equation}
For every $\beta\ge1$, the inequality is strict.
\end{proposition}

\begin{proof}[Proof of Proposition~\ref{prop:plane} (equivalence)]
Scale lengths by $R_*$. Up to an additive constant and a positive factor, the candidate field becomes
\[
 2U(r,t)+Cr^2+C(\kappa_t/\kappa_r)t^2.
\]
By reflection symmetry, we may assume $t\ge0$. When $\beta\le1$, the radial minimum at positive height is attained at $r=0$ by \eqref{eq:ballradial}. Its derivative with respect to $t^2$ is $C\kappa_t/\kappa_r-h(t^2)$, which is strictly increasing, while the value of the field at the origin is $\ell$. Thus the minimum stays on the plane precisely when $C\kappa_t/\kappa_r\ge h(0)$.

For $\beta>1$, the minimizing radius is $r_*(t)$ from Lemma~\ref{lem:branch}, and the same derivative becomes $C\kappa_t/\kappa_r-I_\lambda(r_*(t),t^2)$. It is strictly increasing by \eqref{eq:branchfield}, continuous across $T$ because the radii match there, and has initial value $C\kappa_t/\kappa_r-c_{n,\lambda}$. The gamma recurrence yields
\[
 c_{n,\lambda}/C=2c_{n,s+2}/c_{n,s}=1+\frac{k}{n-2k-1}.
\]
In each case, a negative initial derivative violates the equilibrium inequality, whereas a nonnegative one makes the minimum strictly larger at every positive height. This proves the equivalence.
\end{proof}

\subsection{The curvature ratio for spherical wall laws}\label{sec:ratio}

To prove the strict inequality, we need a bound on the height of contact. The following interval holds throughout the spherical regime $\beta\ge1$, including the endpoint where the wall potential is constant on the enclosed ball.

\begin{lemma}\label{lem:height}
If $\beta\ge1$, then $(k+1)^{-1}<v_*<1$.
\end{lemma}
\begin{proof}
For $k\ne1$, the function $H$ in \eqref{eq:axialderiv} is
\begin{equation}\label{eq:sphereH}
 H(v)=\frac{[1+(2k-1)v](1+v)^{-k}-[k+1+(k-1)v]C}{k-1}.
\end{equation}
Writing $C=2^{-k}\E(1-u)^{1-k}$ with $u\sim\vartheta_n$, Jensen's inequality gives $H(1)=2k(2^{-k}-C)/(k-1)<0$. When $k=1$, we have $h(1)=C=1/2$ and $H(1)=-f(1)<0$.

For the lower bound, set $y=1/(k+1)$. At fixed $k$, the smallest possible value of $H(y)$ occurs at $n=2k+2$, allowing real $n$ in the beta density. Indeed, $|u|$ decreases stochastically with $n$, since the ratio of the densities on $(0,1)$ is decreasing for the larger dimension. The even part of $(1-u)^{1-k}$ increases in $|u|$ if $k>1$ and decreases if $k<1$. Since $C=y$ at $n=2k+2$, it follows that $C\le y$ for $k>1$ and $C\ge y$ for $k<1$. Both inequalities yield the claimed comparison in \eqref{eq:sphereH}.

When $C=y$, the numerator at $v=y$ equals $3(1-y)(1+y)^{-k}[1-\exp G(y)]$, where
\[
 G(y)=(1/y-1)\log(1+y)+\log((1+2y)/3).
\]
Here $G(0+)=1-\log3<0$, $G(1/2)=G(1)=0$, and
\[
 y^2G'(y)=-\log(1+y)+\frac{y(1+3y)}{(1+y)(1+2y)},\qquad
 (y^2G')'=\frac{y(1-y-4y^2)}{(1+y)^2(1+2y)^2}.
\]
Thus $y^2G'$ starts at $0$, increases, and then decreases, so $G$ increases to a single maximum and decreases thereafter. In particular, $G'(1/2)>0$ and $G$ has the sign of $y-1/2$ on $(0,1)\setminus\{1/2\}$, which gives $H(y)>0$. At $k=1$, the same strict bound follows by continuity from the comparison with $C=y$, since $(y-1/2)/(k-1)\to-1/4$; the logarithmic difference defining $H$ is continuous in this limit, also for real $n$ near the endpoint, by the beta integral. The unique crossing of $H$ proves the lemma.
\end{proof}

\begin{proof}[Completion of the proof of Proposition~\ref{prop:plane}]
Set $v=v_*$, $h=h(v)$, and $B=k+1+(k-1)v>0$. By \eqref{eq:sphereH}, $1-C/h=k(1-v)/B$ (which also holds directly for $k=1$). The two curvatures are
\[
 \kappa_t=2(C-h)+\frac{4kvh}{1+v},\qquad
 \kappa_r=2(C-h)+\frac{4kh}{n(1+v)}.
\]
The two finite expressions for $\Theta_{n,s}$ agree at $\beta=1$. Multiplying $\kappa_t-\Theta_{n,s}\kappa_r$ by the positive factor $B(n-2k-1)(1+v)/(2kh)$ gives
\[
 k(1-v^2)+2B\left[(n-2k-1)v-1+(k+1)/n\right].
\]
For fixed $k$ and $v$, this expression is increasing in $n\ge2k+2$ since $v>1/(k+1)$. At $n=2k+2$, it reduces to $(k-2)v^2+(k+3)v-1$, which takes the positive values $3k/(k+1)^2$ at $v=1/(k+1)$ and $2k$ at $v=1$. Because this quadratic in $v$ is either concave (for $k<2$) or strictly increasing on $[1/(k+1),1]$ (for $k\ge2$), it is strictly positive throughout the interval.
\end{proof}

\subsection{Two parallel spheres and the borderline case}\label{sec:exact}

\begin{proof}[Proof of Theorem~\ref{thm:two}]
Suppose first that $\beta>1$. The remaining wall measure is described by \eqref{eq:point-radius}. In the rescaled problem \eqref{eq:scaledproblem}, consider a uniform measure on the sphere in a parallel plane,
\[
 |z_y|=R,\qquad z_t=h .
\]
Let $Q_a(r,h)$ denote the axisymmetric field in that problem, and set $c=c_{n,s}$. The radial and vertical derivatives of the total field on this sphere vanish precisely when
\begin{equation}\label{eq:ring}
 \partial_r Q_a(R,h)=cR^{1-\lambda},\qquad \partial_h Q_a(R,h)=0 .
\end{equation}
Indeed, twice the self-potential is even in the vertical displacement and has radial derivative $-cR^{1-\lambda}$ on the sphere. At $Q_a=Q$, the solution is $(R_*,0)$ and the Jacobian of the residuals is $\operatorname{diag}(\lambda\kappa_r,\kappa_t)$. By $C^2$ convergence on compact sets, there exists a solution $(R_a,h_a)\to(R_*,0)$, obtained by applying the implicit function theorem with the external field itself as a parameter in $C^2$ on a fixed neighborhood.

Stationarity alone would be insufficient. For the limiting sphere, the total field attains its minimum only on that sphere by Lemma~\ref{lem:branch} and the strict inequality in \eqref{eq:plane}. In the two variables $(r,z_t)$, its Hessian there is positive definite: the radial second derivative is positive by nondegeneracy in Lemma~\ref{lem:branch} at height $0$, the normal second derivative is $\kappa_t-2R_*^{-\lambda}c_{n,\lambda}>0$, and the mixed derivative vanishes. Because $\lambda<n-1$ makes the second derivatives uniformly integrable near the sphere, the spherical potentials vary continuously in $C^2$ there. Thus, for small $\delta$, the stationary point in \eqref{eq:ring} is a strict local minimum with a fixed neighborhood of convexity in $(r,z_t)$. On the complement within any fixed large compact ball, uniform convergence preserves the positive gap above the minimum.

Choose that ball to contain both the candidate and the actual support from Lemma~\ref{lem:blowup}; it lies in the rescaled half-space for small $\delta$. The candidate therefore minimizes on the ball by the equilibrium inequalities. Since the actual conditional measure minimizes there as well, strict positivity forces equality. In original wall coordinates, this is a sphere of radius $\varepsilon R_a$ at height $(x_c)_t+\varepsilon h_a$. No assumption on the topology of the actual support has been used.

Now suppose $\beta\le1$ and that along a sequence with $\delta\downarrow0$, the detached measures lie in planes $t=t_0$ (with $t_0$ possibly depending on $a$). At each such support point, the detached part contributes zero to \eqref{eq:interiorforce}, so $\partial_t W_a(r,t_0)=0$. Write $\widetilde W_a(u,t)=W_a(\sqrt u,t)$ and let $\widetilde W_0$ denote its limit at threshold. Differentiating \eqref{eq:ballradial} at $(u,t)=(0,t_*)$ gives, with $v=v_*$,
\begin{align}
 \partial_{uu}\widetilde W_0&=\frac{k v^{\beta+1}}{(1+v)^{N+2}},&
 \partial_{ut}\widetilde W_0&=\frac{2kt_*v^\beta}{(1+v)^{N+1}},&
 \partial_{tt}\widetilde W_0&=\kappa_t .\label{eq:mixed}
\end{align}
Indeed, $\tau_0=v$ at $u=0$, and implicit differentiation of $u/(1+\tau_0)+t^2/\tau_0=1$ yields $\partial_u\tau_0=v/(1+v)$. Smooth convergence in $u$ follows from evenness and the bounds used in \eqref{eq:center}. In particular, $\partial_t\widetilde W_a$ is strictly increasing in $u$ near contact. The force equation therefore permits only a single radius, which is positive by \eqref{eq:interiorbound}, and rotational invariance forces the measure to be uniform on that sphere.

For $\beta<1$, this contradicts the limiting law. Indeed, since the radii and heights are bounded in rescaled variables, a subsequential limit exists and is supported on a single sphere or at a point. A point is excluded by \eqref{eq:virial}, while any parallel planar limit must be the dilation of the full ball law by Proposition~\ref{prop:plane}.

For $\beta=1$, the limiting law \emph{is} spherical, and the obstruction is instead the mixed derivative in \eqref{eq:mixed}. At contact,
\begin{equation}\label{eq:indefinite}
 \frac{(\partial_{ut}\widetilde W_0)^2}{\partial_{uu}\widetilde W_0}
 =\frac{4kv^\beta}{(1+v)^N}
 =\kappa_t+2(h(v)-C)>\kappa_t .
\end{equation}
Thus the Hessian of $\widetilde W_a$ in $(u,t)$ has negative determinant near contact. At a positive radius on the proposed sphere, twice its own potential is $C^2$ since $\lambda=n-2<n-1$. Its $\partial_{uu}$ derivative vanishes there because its planar field is affine in $u$ throughout the enclosed ball by \eqref{eq:ballradial} and scaling, its $\partial_{ut}$ derivative vanishes by reflection symmetry, and its $\partial_{tt}$ derivative is negative. Adding this potential with weight $m$ keeps the determinant negative. However, the total field must have a local minimum there by continuity and \eqref{eq:frostman}. Since $u>0$, this is also an interior point in $(u,t)$ coordinates. This contradiction proves the assertion at the endpoint.
\end{proof}

\section{Examples and limiting regimes}\label{sec:geometry}

\subsection{The support before and after compression}

The dimension of the unconstrained problem drops by $1$ when all particles lie on the wall, and the exponent at which a sphere replaces a ball therefore drops from $d-4$ to $d-5$. Table~\ref{tab:geometry} compares the free law \cite{FrankMatzke} with \eqref{eq:walllaw}. Each row is restricted to $-2<s<d-2$.

\begin{table}[ht]
\centering\small
\caption{Support of the equilibrium measure without a wall and after complete confinement. Here $\mathbb S^j$ is a $j$-dimensional sphere and $B^j$ a $j$-dimensional closed ball.}\label{tab:geometry}
\begin{tabular}{lll}
\toprule
Interaction range & Without a wall & Fully confined\\
\midrule
$-2<s\le d-5$ & $\mathbb S^{d-1}$ & $\mathbb S^{d-2}$ in the wall\\
$d-5<s\le d-4$ & $\mathbb S^{d-1}$ & $B^{d-1}$, divergent edge density\\
$d-4<s<d-3$ & $B^d$, divergent edge density & $B^{d-1}$, divergent edge density\\
$s=d-3$ & $B^d$, divergent edge density & $B^{d-1}$, uniform\\
$d-3<s<d-2$ & $B^d$, divergent edge density & $B^{d-1}$, vanishing edge density\\
\bottomrule
\end{tabular}
\end{table}

In the first row, the confined measure is supported on a set of codimension $2$ in $\R^d$: one dimension is lost to spherical condensation, which already occurs without the wall, and the second to the planar constraint. In the second row, the support dimension is $d-1$ both before and after confinement, yet a curved sphere is replaced by a flat ball. The dimension of the support therefore does not by itself describe the confinement transition.

For a ball law, the density can diverge at the rim without placing any mass on it. Polar coordinates give
\begin{equation}\label{eq:betaradial}
 r^2\sim\operatorname{Beta}(N,1-\beta),\qquad
 \int r^{2j}\dd\nu=\frac{(N)_j}{(k+1)_j},\quad j=0,1,\ldots .
\end{equation}
Here $(b)_j=b(b+1)\cdots(b+j-1)$, with $(b)_0=1$. In particular, $\E(1-r^2)=(1-\beta)/(k+1)$ tends to $0$ as $s\downarrow d-5$ for $d\ge4$, so by symmetry the measure converges weakly to the uniform probability measure on the sphere. The mass in an outer layer of relative width $\varepsilon$ distinguishes the two supports even for $\beta$ close to $1$. For a ball, substituting $v=1-r^2$ gives
\begin{equation}\label{eq:layermass}
 M_\varepsilon:=\nu\{1-\varepsilon<r\le1\}
 =\frac{\displaystyle\int_0^{2\varepsilon-\varepsilon^2}
                   v^{-\beta}(1-v)^{N-1}\dd v}{B(1-\beta,N)}
 \sim\frac{(2\varepsilon)^{1-\beta}}{(1-\beta)B(1-\beta,N)}
 \quad(\varepsilon\downarrow0).
\end{equation}
For a sphere, $M_\varepsilon=1$ for every $\varepsilon>0$.

\subsection{A uniform disk for the three-dimensional logarithmic gas}

When $d=3$ and $s=0$, the unconstrained equilibrium has density proportional to $(R_{\rm free}^2-|x|^2)^{-1/2}$ with respect to volume in the free ball \cite[Theorem~1.4]{RieszBall}. The confined measure is uniform on the unit disk, with $C=1$. Since $r^2$ is uniform on $[0,1]$, direct integration of \eqref{eq:centerbeta} gives
\begin{equation}\label{eq:uniformdisk}
 A=\max_{t>0}
 \frac{(1+t^2)\log(1+t^2)-t^2\log(t^2)-t^2}{2t}
 =0.3819070657\ldots .
\end{equation}
At the other end, $p=(d-s)/2=3/2$ gives $J_p=32/81$ and $\int_{\R^2}H_+^3=\pi/2$ in \eqref{eq:Kball}, hence $K_{3,0}=16/81$ in free-radius units. The maximizing height in \eqref{eq:uniformdisk} is $t_*=0.4137331\ldots$. Here $R_{\rm free}=\sqrt{2/3}$, so the threshold in free-radius units is $A/R_{\rm free}=0.4677387201\ldots$; the corresponding height in the introduction is $t_*/R_{\rm free}$, and the trap coefficient there is $C R_{\rm free}^2=2/3$. Since $\beta=0$, the limiting cloud cannot lie in a plane parallel to the wall by \eqref{eq:plane}.

For this disk, the largest force change on a patch is about $13.5\%$ greater than the net change. More precisely,
\[
 \lim_{a\uparrow A}\frac{D_a}{F_a^{\rm ex}}=1+\frac{At_*}{1+v_*}=1.1349137\ldots .
\]
Indeed, with $u=|y|^2$, the derivative of the wall law at $m=0$ has density $-b(u)=-v_*/(u+v_*)^2$ relative to $\nu$ in the disk by \eqref{eq:layers} and $j=b'$, while the moving rim contributes $-v_*\sigma_1/(1+v_*)$ by \eqref{eq:wallshrink}. Thus the limiting measure $\mathcal R$ in \eqref{eq:fixedpatch} carries a negative mass $-At_*/(1+v_*)$ on the rim and has density
\[
 \frac{1}{u+v_*}-\frac{A}{t_*}\frac{v_*}{(u+v_*)^2}
\]
relative to $\nu$ in the interior. This density is positive because $A/t_*=\log(1+1/v_*)-1<1$; indeed, $6H(1/6)=\log 7-1-6\log(7/6)>0$ implies $v_*>1/6$, and the bound $8/3<e<11/4$ gives $\log 7<2$, whence $\log(1+1/v_*)-1<\log 7-1<1$. The positive mass is therefore $1$ plus the magnitude of the loss on the rim.

For comparison, keep $d=3$ and take $s=-1$. The limiting cloud now lies in a plane. Indeed, for any $0<\beta\le1$, the curvature test \eqref{eq:plane} reduces to
\begin{equation}\label{eq:planescalar}
 (1+2\beta)\frac{v_*^\beta}{(1+v_*)^N}\ge C.
\end{equation}
To verify this, set $D=-v_*h'(v_*)$. Integrating the derivative of $\tau^\beta(1+\tau)^{-N}$ from $v_*$ to $\infty$ yields
$N(C-\kappa_r/2)=\beta h(v_*)+D$,
and combining this with $\kappa_t/2=C-h(v_*)+2D$ and \eqref{eq:ballh} yields the equivalence. At $d=3$, $s=-1$, we have $\beta=k=1/2$, $C=\pi/4$, and $h(t^2)=\arctan(1/t)$, so
\[
 H(t^2)=t^2(\pi/4-\arctan t)-t+\arctan t.
\]
This is positive at $t=1/2$ because $\arctan(1/2)>1/2-1/24$, and negative at $t=1$. Hence $2t_*/(1+t_*^2)>4/5>\pi/4$, so \eqref{eq:planescalar} holds strictly. Thus the limiting cloud is flat even though the actual cloud cannot lie in a plane parallel to the wall by Theorem~\ref{thm:two}.

\subsection{The endpoint \texorpdfstring{$s=d-5$}{s=d-5}}

Assume $d\ge4$. At the endpoint $s=d-5=n-4$ of the spherical range, the trap strength is $C=2/n$ and the function $P$ is constant on the ball bounded by the wall sphere. The axis formula $U(0,t)=g_s(\sqrt{1+t^2})$ therefore gives
\begin{equation}\label{eq:endpoint}
 A=\sup_{z>0}\frac{\dfrac ns[1-(1+z^2)^{-s/2}]-z^2}{2z}.
\end{equation}
For $s=0$, the first term in the numerator is interpreted as $(n/2)\log(1+z^2)$. In particular, for $d=5$,
\begin{equation}\label{eq:logexample}
 A=\max_{z>0}\left\{\frac{\log(1+z^2)}z-\frac z2\right\}.
\end{equation}

\subsection{A spherical limit from nonplanar pre-limit clouds}

At $d=4$, $s=-1$, we have $\beta=1$ and $\lambda=1$. Set $\omega_1=(\sqrt{13}-1)/2$. Substituting into \eqref{eq:sphereH}, \eqref{eq:contact}, \eqref{eq:sphereL}, and \eqref{eq:kr} yields
\[
 t_*=\sqrt{2-\omega_1},\qquad A=\tfrac12 t_*(\omega_1-1),\qquad
 L_*=\tfrac12(5\omega_1-4),\qquad \kappa_r=(68-46\omega_1)/81 .
\]
Hence $m_a\sim0.4428746107\ldots\,\delta$ and $e_{\rm sat}(a)-e(a)\sim0.2465334205\ldots\,\delta^2$, while the root-mean-square radius is asymptotic to $5.9252425597\ldots\,\delta$. Both the mass and the radius vanish linearly while the mean height tends to $\sqrt{2-\omega_1}$. On this scale the limiting cloud is a sphere, yet the mixed derivative in \eqref{eq:indefinite} rules out a planar support at any sufficiently small positive $\delta$.

\subsection{The threshold in high dimensions}
Formula~\eqref{eq:endpoint} also governs the behavior of the threshold in high dimensions.
\begin{proposition}\label{prop:asym}
Let $n\to\infty$ and $s=n-4$. If $v>0$ is the unique positive root of $e^{v/2}=1+v$ and $c_0=\sqrt v/[2(1+v)]$, then
\begin{equation}\label{eq:asym}
 A=c_0\sqrt n+\frac{c_0(1-5v/4)}{\sqrt n}+O(n^{-3/2}).
\end{equation}
Numerically, $v=2.5128624\ldots$ and $c_0=0.2256281\ldots$.
\end{proposition}
Its proof, including localization of the maximizing height, is given in Appendix~\ref{app:asym}.

\subsection{How contact returns to the wall at the Coulomb exponent}\label{sec:coulomblimit}

The gap between the emerging particles and the wall is positive for each fixed $s<d-2$, but it cannot be bounded below uniformly in $s$. We determine the leading correction to the known Coulomb threshold \cite[Eq.~(2.14)]{ByunLeeYoo}.

\begin{proposition}\label{prop:coulomb}
Fix $d$ and let $\epsilon=d-2-s\downarrow0$. Set
$C_0=\sqrt\pi\,\Gamma(1+d/2)/\Gamma((d+1)/2)$. In wall-radius units,
\begin{equation}\label{eq:coulombapproach}
 t_*=\frac{2\epsilon}{C_0}(1+o(1)),\qquad
 A=\frac{d}{C_0}\left(1+\epsilon\log\epsilon+O(\epsilon)\right).
\end{equation}
In the normalization \eqref{eq:C}, the limiting threshold is $dC_0^{-(d-1)/d}$.
\end{proposition}

\begin{proof}
Here $\beta=(\epsilon-1)/2$, $k=(d-\epsilon)/2$, and $C=C_0+O(\epsilon)$. Define
\[
 P_j(v)=k\int_0^v\tau^\beta(1+\tau)^{1-j-N}\dd\tau\qquad(j=1,2).
\]
To express $h$ in terms of $P_2$, integrate the derivative of $\tau^\beta(1+\tau)^{-N}$ from $v$ to $\infty$ to obtain
\[
 h(v)=\frac{N}{\beta}(C-P_2)-\frac{k}{\beta}v^\beta(1+v)^{-N}.
\]
By \eqref{eq:ellipsoid}, $H(v)/v=h(v)-C-P_1/v$. Expanding both integrals uniformly for $\beta$ near $-1/2$ gives
\[
 \frac{H(v)}v
 =\frac{k}{\beta}\left(C-\frac{\epsilon}{1+\beta}v^\beta\right)
 +O(v^{1+\beta}).
\]
At every sufficiently small fixed $v>0$, this expression is negative for small $\epsilon$, so $v_*\to0$. At the root, we obtain $t_*^{1-\epsilon}\sim2\epsilon/C_0$. Taking logarithms proves the first assertion and yields $t_*^\epsilon=1+\epsilon\log\epsilon+O(\epsilon)$. Substituting the formula for $h$ into \eqref{eq:contact} yields the second assertion. Finally, since $C_{d,s}\to1$, returning to the physical length scale multiplies the limit by $C_0^{1/d}$.
\end{proof}

At $s=d-2$, the threshold $A_0=d/C_0$ in wall-radius units admits an electrostatic interpretation: the confined density $\sigma_{A_0}(y)=(d\,\Gamma(d/2)/\pi^{d/2})\sqrt{1-|y|^2}$ satisfies $|\mathbb S^{d-1}|\sigma_{A_0}(0)=2d=2C_0 A_0$. Thus the harmonic force balances the normal electric field of the wall sheet at $y=0$ and strictly exceeds it for $0<|y|<1$, explaining why the detachment point $x_*=(0,t_*)$ approaches the origin as $\epsilon\downarrow0$.

For fixed $s<d-2$, the droplet scale $\varepsilon=m_a^{1/\lambda}$ is eventually much smaller than $t_*$. If the two scales become comparable, the wall remains at finite distance in the rescaled coordinates; the fixed-$s$ asymptotics do not determine this joint limit. In dimension $2$, the deficit is quadratic for each fixed $-2<s<0$, whereas at $s=0$ the exponent is $7/2$ \cite[Remark~1, Eq.~(2.7)]{ByunGinibre}. For $d\ge3$, the exponent $2+s/2$ tends to $(d+2)/2$ from below.

\section{Summary and open questions}

The total force measures how fast the minimum energy changes as the wall advances, whereas the pressure measure $\Pi_a$ specifies where that work is done. This distinction matters at both ends of compression.

For $s\le d-2$, the force acts on mass supported on the wall. For $d-2<s<d$, the wall carries no mass, yet interactions across a singular boundary layer produce the stress $\gamma\Gamma(2-p)^2q_a(y)^2$, with $p=(d-s)/2$. As $s\downarrow d-2$, the coefficient converges to the Maxwell coefficient $|\mathbb S^{d-1}|$, although convergence of the coefficient alone does not imply that the layer amplitude $q_a$ converges to the Coulomb surface density $\sigma_a$.

At first contact, the work exponent $(d+5)/2$ and the normalized pressure profile $[H_+^2]$ are universal throughout the free-ball regime $d-4<s<d$. To distinguish the two mechanisms of force transmission in this regime, one must also examine the mass near the wall. For a free sphere, spatial pressure resolves cases sharing the same work exponent: for $d-5<s<d-4$ the limiting pressure fills the projected disk, whereas at $s=d-5$ it concentrates on a sphere strictly inside that disk while the work exponent remains $(d+3)/2$. The outer spherical component of the limiting projection determines the leading gap between the wall and the interior support.

Near complete confinement, the total force alone yields a direct estimate of the remaining interior mass. For $-2<s<d-2$, the axial criterion determines the threshold $A$ and the limiting height $t_*>0$, even when the energy-minimizing position at small heights lies off the axis. As $a\uparrow A$,
\[
 m_a\sim\frac{e'(a)-2Ca}{2Ct_*}.
\]
Writing $\delta=A-a$, the energy deficit is of order $\delta^2$ for $s<0$, $\delta^2/\log(1/\delta)$ for $s=0$, and $\delta^{2+s/2}$ for $s>0$; wall relaxation sets the leading scale in the first case, and the local energy of the detached cloud sets it in the other two.

The excess pressure depends on spatial resolution. Against the confined reference $2Ca\,\nu$, a fixed smooth compactly supported test function detects at most an $O(m_a)$ change, whereas a patch that resolves the moving rim can detect a change of order $m_a^{1-\beta}$ for $0<\beta<1$ and of order $1$ for $\beta\ge1$. This amplification arises from redistribution along the wall while the last interior particles remain at a positive distance.

Two questions remain open.

\emph{How far does the gap persist?} For $s\le d-5$, the wall and the interior support are separated throughout the mixed phase (Theorem~\ref{thm:slices}). For $d-5<s<d-2$, separation holds for $a\ge-a_0$ in the mixed phase (Proposition~\ref{prop:globalgap}). Near first contact, the limiting column for $d-4<s<d-2$ exhibits a gap $(1,T_q)$, yet a vanishing amount of mass could still occupy this interval at finite $w$. For $d-5<s<d-4$, the estimate $h(w)=o(w)$ likewise leaves open whether $h(w)$ vanishes.

\emph{How does detachment change near the Coulomb exponent?} Proposition~\ref{prop:coulomb} gives $t_*\sim2(d-2-s)/C_0$ as $s\uparrow d-2$. For fixed $s<d-2$, the droplet scale $m_a^{1/(s+2)}$ eventually becomes much smaller than $t_*$. In a joint limit with $a\uparrow A$, the two lengths may be comparable, so that the wall remains at finite distance in the rescaled coordinates. Determining the limiting problem in this regime would connect the detachment asymptotics of Section~\ref{sec:detachment} to the Coulomb case.

\appendix
\bookmarksetup{startatroot}
\section{A two-sided inequality for tilted spherical moments}\label{app:moment}

In \eqref{eq:disc}, the sign of the discriminant depends on the difference between two variances. Because the tilt favors the first coordinate, we need to bound the resulting anisotropy from both sides. Here $\alpha=k+1$ is the tilt exponent of Section~\ref{sec:sphere}.

\begin{theorem}\label{thm:moment}
Let $n\ge3$, $1<\alpha<n/2$, and $c>1$. For the probability measure proportional to $(c-u)^{-\alpha}\dd\vartheta_n(u)$ on $(-1,1)$, set $M=\E u$, $V=\Var(u)$, and $Q=\E(1-u^2)/(n-1)$. Then
\begin{equation}\label{eq:turan}
 0<V-Q<\frac{(n+1-2\alpha)Q^2}{c^2-1}.
\end{equation}
\end{theorem}

The distribution $\vartheta_n$ is the first-coordinate marginal of the uniform measure on $\mathbb S^{n-1}$, with density proportional to $(1-u^2)^{(n-3)/2}$. Moments under the tilt can be expressed as hypergeometric ratios. The proof follows the integral-identity and Riccati comparison method for special-function ratios \cite{Segura}, establishing both bounds directly from the spherical integral.

\begin{proof}
Integrating the derivatives of $(1-u^2)^{(n-1)/2}(c-u)^{-(\alpha-1)}$ and $(1-u^2)^{(n-1)/2}(c-u)^{-\alpha}$ over $[-1,1]$, the boundary terms vanish and yield
\[
 (\alpha-1)\E(1-u^2)=(n-1)\E[u(c-u)],\qquad
 \alpha\E\frac{1-u^2}{c-u}=(n-1)M.
\]
With $L=\E(c-u)^{-1}$ and $\mathfrak{a}=n-\alpha$, these identities give
\begin{equation}\label{eq:momentidentities}
 cM=1-\mathfrak{a}Q,\qquad
 L=\frac{\alpha c-(\mathfrak{a}-1)M}{\alpha(c^2-1)},\qquad Q_c=-M+\alpha QL.
\end{equation}
The last equation follows by differentiating the normalized expectation $Q$ with respect to $c$, accounting for the dependence of the normalizing constant on $c$; all integrands are smooth since $c>1$.

Set $z=c^{-2}$ and $\chi=n+1-2\alpha$. Substitution into \eqref{eq:momentidentities} gives the Riccati equation
\begin{equation}\label{eq:riccati}
 Q_z=-\frac{\mathfrak{a}(\mathfrak{a}-1)Q^2+(n/z-2\mathfrak{a}+1)Q-(1-z)/z}{2(1-z)}.
\end{equation}
The function $Q(z)$ given by the integral representation is a solution of this equation. Expanding $(1-u/c)^{-\alpha}$ and using $\E_{\vartheta_n}u^2=1/n$ and $\E_{\vartheta_n}u^4=3/(n(n+2))$ yields
\begin{equation}\label{eq:initial}
 Q(z)=\frac1n-\frac{\alpha(\alpha+1)}{n^2(n+2)}z+O(z^2).
\end{equation}
By symmetry of the base distribution and strict monotonicity of the tilt, we have $M>0$, and hence $0<\mathfrak{a}Q<1$.

At $z=0$, the tilt vanishes and both variances equal $1/n$. We track the distances to the two bounds in \eqref{eq:turan} as $z$ increases, multiplying the upper distance by $1-z$ to remove its denominator. Define
\begin{align}
 H(z)&=1-nQ-z(1-\mathfrak{a}Q)^2=V-Q,\label{eq:H}\\
 \mathcal U(z)&=z[\chi+(1-z)\mathfrak{a}^2]Q^2+(1-z)(n-2\mathfrak{a}z)Q-(1-z)^2.\label{eq:Pi}
\end{align}
These quantities satisfy
\begin{equation}\label{eq:Pifactor}
 \mathcal U=(1-z)\left\{\frac{\chi Q^2}{c^2-1}-H\right\},
\end{equation}
and have initial expansions
\begin{equation}\label{eq:HPiinitial}
 H=\frac{\alpha(n-2\alpha)}{n^2(n+2)}z+O(z^2),\qquad
 \mathcal U=\frac{(\mathfrak{a}+1)(\chi+1)}{n^2(n+2)}z+O(z^2).
\end{equation}
In particular, both are strictly positive near $z=0$.

For the lower bound, differentiate \eqref{eq:H} along \eqref{eq:riccati} and evaluate at a hypothetical contact $H=0$ to obtain
\[
 H_z\big|_{H=0}
 =-\frac{(n-2\mathfrak{a})[1-z-(n-\mathfrak{a}z)Q]}{2\mathfrak{a}z(z-1)}.
\]
At such a contact, $1-z-(n-\mathfrak{a}z)Q=\mathfrak{a}zQ(\mathfrak{a}Q-1)<0$. Since $n-2\mathfrak{a}=2\alpha-n<0$ and $z-1<0$, the contact derivative is strictly positive. Because a first zero of an initially positive function would have nonpositive derivative, it follows that $H>0$ on $(0,1)$.

For the upper bound, view $\mathcal U$ as a quadratic in $Q$: its leading coefficient is positive and its constant term is negative, so at any zero of $\mathcal U$, $Q$ must equal its unique positive root. Differentiating \eqref{eq:Pi} along \eqref{eq:riccati} and evaluating at that root yields
\begin{equation}\label{eq:Picontact}
 \mathcal U_z\big|_{\mathcal U=0}
 =\frac{(n+2-2\alpha)[B(z)+D(z)Q]}{2z[\mathfrak{a}^2(1-z)+\chi]},
\end{equation}
where
\[
 B=(1-z)[\mathfrak{a}(1+z)-n+1],\qquad
 D=\mathfrak{a}^2z^2-(\alpha-1)(3\mathfrak{a}+1)z+n(\alpha-1).
\]
We first verify that $D>0$ on $[0,1]$. At the endpoints, $D(0)=n(\alpha-1)>0$ and $D(1)=\chi^2>0$. If the vertex of $D$ lies in $(0,1)$, then $\alpha<\alpha_*:=1+2\mathfrak{a}^2/(3\mathfrak{a}+1)$. Since $\mathfrak{a}+\alpha=n$, the quantity $4\mathfrak{a}^2(\mathfrak{a}+\alpha)-(\alpha-1)(3\mathfrak{a}+1)^2$ equals $4\mathfrak{a}^2/(\alpha-1)$ times the value of $D$ at that vertex. For fixed $\mathfrak{a}$, this quantity is decreasing in $\alpha$, and hence
\begin{align*}
 4\mathfrak{a}^2(\mathfrak{a}+\alpha)-(\alpha-1)(3\mathfrak{a}+1)^2
 &>4\mathfrak{a}^2(\mathfrak{a}+\alpha_*)-(\alpha_*-1)(3\mathfrak{a}+1)^2\\
 &=\frac{2\mathfrak{a}^2(\mathfrak{a}+1)^2}{3\mathfrak{a}+1}>0.
\end{align*}
Thus the vertex value is positive whenever the vertex lies in $(0,1)$.

If $B\ge0$, then $B+DQ>0$. If $B<0$, set $q_0=-B/D>0$. Direct substitution into the quadratic gives
\[
 \mathcal U(z,q_0)=-\frac{z(\mathfrak{a}+1)(\alpha-1)(1-z)^3[\mathfrak{a}^2(1-z)+\chi]}{D(z)^2}<0.
\]
Thus $q_0$ lies below the unique positive root, which equals $Q$ at contact. Again $B+DQ>0$, so \eqref{eq:Picontact} is strictly positive. The first-contact argument therefore implies $\mathcal U>0$ throughout $(0,1)$. Combining this with $H>0$ and \eqref{eq:Pifactor} establishes both inequalities in \eqref{eq:turan}.
\end{proof}

\section{Distance traveled by the wall before complete confinement}\label{sec:crossing}

\begin{figure}[ht]
\centering\includegraphics[width=.98\linewidth]{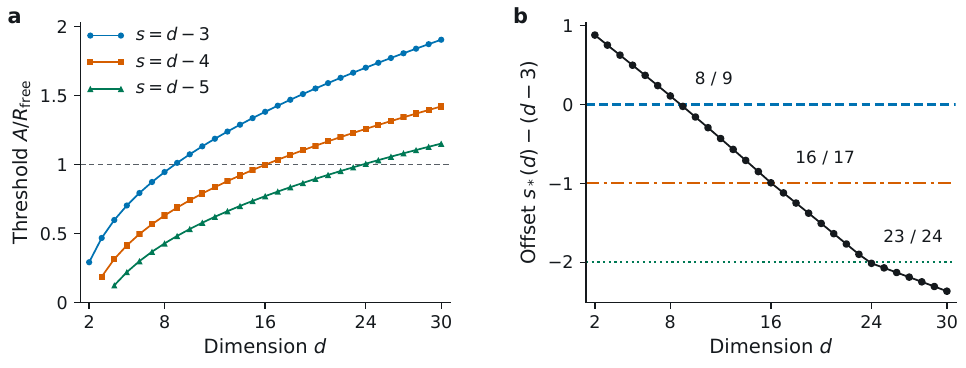}
\caption{Distance traveled by the wall before complete confinement. \textbf{a} The threshold in units of the free radius at $s=d-3$ (circles), $d-4$ (squares), and $d-5$ (triangles) crosses $1$ at distinct dimensions. \textbf{b} The solution $s_*(d)$ of $\mathcal T_d(s)=1$ relative to $d-3$; labels mark adjacent dimensions bracketing each crossing. Points show evaluations of \eqref{eq:threshold} and \eqref{eq:freescale} for integer $d$ and $s>-2$, with lines joining consecutive dimensions.}\label{fig:dimensions}
\end{figure}

The gas first encounters the wall at $-R_{\rm free}$. To confine all the mass, must the wall pass the opposite edge $+R_{\rm free}$ of the original gas? Byun, Lee, and Yoo \cite[Fig.~4, Remark~3 and Table~1]{ByunLeeYoo} observed numerically that the answer depends on the exponent and that this transition appears to leave the interval $d-3<s\le d-2$ above dimension $8$. In fact, the crossing moves out of that interval: as the dimension increases, it passes successively through the transitions of density and support shown in Fig.~\ref{fig:dimensions}.

In units of the free radius, the total distance traveled is $1+\mathcal T_d(s)$, where $\mathcal T_d(s)=A/R_{\rm free}$. A value of $\mathcal T_d(s)$ below $1$ means that complete confinement occurs while the wall is still inside the original support radius.

\begin{theorem}[Threshold crossing at one free diameter]\label{thm:cross}
For each $d\ge2$, both $A$ and $\mathcal T_d(s)$ are continuous and strictly increasing in $s$ on $(-2,d-2)$. There is a unique exponent $s_*(d)$ such that $\mathcal T_d(s_*(d))=1$, and the supports at this exponent depend on $d$ as follows.
\begin{center}
\normalfont
\begin{tabular}{@{}llll@{}}
\toprule
Dimension & Location of $s_*(d)$ & Free gas & Gas on the wall\\
\midrule
$2\le d\le8$ & $(d-3,d-2)$ & Ball & Ball, vanishing edge density\\
$9\le d\le16$ & $(d-4,d-3)$ & Ball & Ball, divergent edge density\\
$17\le d\le23$ & $(d-5,d-4)$ & Sphere & Ball, divergent edge density\\
$d\ge24$ & $(-2,d-5)$ & Sphere & Sphere\\
\bottomrule
\end{tabular}
\end{center}
\end{theorem}

This settles the monotonicity and crossing predictions of Byun, Lee, and Yoo \cite[Remark~3]{ByunLeeYoo} in $d-3<s\le d-2$ for $d\ge2$. The crossing persists outside that interval and eventually occurs when both equilibrium measures are spherical. We give the proof below.

We first compare thresholds in wall-radius units. As $s$ varies, both the shape of the wall equilibrium and the maximizing height change; at the maximum, a balance between two integrals allows the comparison to be made at a fixed height.

\subsection{Comparison for ball laws}\label{sec:orderball}

Fix $N$ and consider $\beta=N-k\le1$. Let $X$ have the probability density
\[
 p_X(x)=\frac{k}{C}\frac{x^\beta}{(1+x)^{N+1}},\quad x>0,\qquad
 F_v(x)=\min\{1+x,v(1+1/x)\}-v.
\]
By \eqref{eq:ellipsoid}, $f(v)/C=\E F_v(X)$. At $v=v_*$, the identity $H(v)=0$ takes the form
\begin{align}
 \int_0^v(1+x+v)p_X(x)\dd x&=\int_v^\infty \frac v x p_X(x)\dd x,\label{eq:balanceX}\\
 A\sqrt v=\tfrac12\E F_v(X)&=\int_0^v(1+x)p_X(x)\dd x=:M .\label{eq:meanX}
\end{align}
At fixed $v$, the function $F_v$ first increases and then decreases. The key fact is that at the maximizing height, its mean falls below even its value at the left endpoint.

\begin{lemma}\label{lem:orderX}
At the root of \eqref{eq:balanceX}, $0<v<1$ and $2M<1-v$.
\end{lemma}
\begin{proof}
Temporarily allow $\beta$ and $k$ to vary independently, with $N=\beta+k$. In \eqref{eq:balanceX}, remove the common normalizing factor $k/C$. Increasing $k$ at fixed $\beta$ tilts the density by a decreasing factor, whereas increasing $\beta$ at fixed $k$ tilts it by an increasing factor. Thus the ratio of the left-hand integral to the right-hand integral increases strictly in $k$ and decreases strictly in $\beta$.

For $\beta=1$ and $k=0$, both unnormalized integrals are finite, and direct integration with weight $x/(1+x)^2$ shows that the right-hand integral minus the left-hand integral equals $(1-v)\log(1+v)$. Hence any balance with $\beta\le1$ and $k>0$ satisfies $v<1$. For that same $v$, there is a unique balance with $\beta'=1$ and $k'\ge k$, because the ratio diverges as $k'\to\infty$ at fixed $\beta'=1$. Denote the quantities for these primed parameters by primes.

Suppose $\beta<1$, so that $k'>k$. Normalize each side of \eqref{eq:balanceX} to be a probability measure. On both intervals together, the ratio of the primed density to the unprimed density is a single constant times
\[
 \left(\frac{x}{1+x}\right)^{1-\beta}(1+x)^{-(k'-k)},
\]
which increases to a single maximum and then decreases to $0$. Because each side has the same total mass for both parameter sets, the ratio crosses $1$ exactly once in each interval. Consequently, the primed measure favors larger $x$ on the left and smaller $x$ on the right.

Let $L$ be the mean of $(1+x+v)^{-1}$ under the left-hand normalized measure and $D$ the mean of $x/v$ under the right-hand normalized measure. Then $L'<L$ and $D'<D$. The common integral in \eqref{eq:balanceX} equals $1/(L+D)$, so $M=(1-vL)/(L+D)\le M'$. At $\beta'=1$, the normal field is $(1+v)^{-k'}$ and $C'=1/(k'+1)$, so \eqref{eq:sphereH} at the root together with \eqref{eq:contact} yields
\[
 M'=\frac{vk'(1-v)}{1+(2k'-1)v},\qquad
 1-v-2M'=\frac{(1-v)^2}{1+(2k'-1)v}>0 .
\]
For $k'=1$, the first formula follows directly from \eqref{eq:contact}. These calculations use only the integral for the normal field and remain valid for real $N'=1+k'$.
\end{proof}

Returning to fixed $N$, the integrable logarithmic weights justify differentiation locally in the parameters, and $H'(v_*)<0$ ensures a differentiable maximizer in the interior of this range. Its derivative drops out by stationarity, yielding
\begin{equation}\label{eq:orderA}
 2\sqrt{v_*}\,\frac{\dd A}{\dd k}
 =-\operatorname{Cov}\big(F_{v_*}(X),\log X\big)>0 .
\end{equation}
Indeed, by Lemma~\ref{lem:orderX}, $F_{v_*}-\E F_{v_*}$ changes sign only once, from positive to negative; subtracting the value of $\log X$ at the crossing gives the strict sign.

\subsection{Comparison for spherical laws}\label{sec:ordersphere}

Now $0<k\le N-1$, so the wall particles stay on the same sphere while their pair energy varies. Write $z=k-1$ and
\[
 L(k)=\log(2^k C)=\log\E(1-u)^{1-k},\qquad u\sim\vartheta_n .
\]
Then $L(0)=L(1)=0$, and beta integration gives
\[
 L''(k)=\psi'((n+1)/2-k)-\psi'(n-k)>0 .
\]
By the series $\psi'(x)=\sum_{j\ge0}(x+j)^{-2}$ \cite[Section~5.15]{DLMF}, $L''$ is strictly increasing. In particular,
\begin{equation}\label{eq:orderL}
 \frac{L(k)}{k(k-1)}
 =\int_0^1\int_0^{1-u}L''(u+kw)\dd w\dd u
\end{equation}
is increasing, as can also be seen by integrating the right-hand side twice.

For a fixed height squared $v\in(0,1)$, set $r=(1-v)/(1+v)$ and $W=\exp(L(k)-z\log(1+r))$. The axial gain is
\[
 f(v)/C=1-v+2(1-W^{-1})/z .
\]
We evaluate at the maximizing $v$ and differentiate this expression at fixed $v$. By Lemma~\ref{lem:height}, $0<r<k/(k+2)$, and \eqref{eq:sphereH} gives
\[
 W=1-zq,\qquad q=\frac{r^2}{k+r},
\]
an identity used \emph{after} differentiation. For $z\ne0$, the sign of the derivative of $A$ equals the sign of
\begin{align*}
 z(L'-\log(1+r))+1-W
 &\ge\frac{z^2}{k}\big(\log(1+r)-q\big)
       -\frac{2k-1}{k}\big(W-1-\log W\big),
\end{align*}
where we used $zL'\ge(2k-1)L/k$ from \eqref{eq:orderL}. The elementary bound $0\le W-1-\log W\le (W-1)^2/(2\min\{1,W\})$ follows by integration. Since $kq<r^2$ and $\min\{1,W\}\ge1-r^2$, the preceding display is bounded below by
\[
 \frac{z^2}{k}\left(\log(1+r)-q-\frac{kq^2}{1-r^2}\right)
 \ \ge\ \frac{z^2}{k}\left(\log(1+r)-\frac{q}{1-r^2}\right)>0 ,
\]
because $k>2r/(1-r)$ implies $q/(1-r^2)<r/[2(1+r)]$. Continuity at $k=1$ and at the transition of the wall equilibrium measure $\beta=1$ now establishes strict increase of $A$ over the entire interval.

\subsection{Comparison in units of the free radius}

Write $C_j(k)$ for the coefficient giving unit radius in dimension $j$ in \eqref{eq:walllaw}, so that $C_n(k)=C$. The required ratio is
\begin{equation}\label{eq:freescale}
 \mathcal T_d(s):=\frac A{R_{\rm free}}
 = A\left(\frac{C_n(k)}{C_{n+1}(k)}\right)^{1/(2k)} .
\end{equation}
The factor multiplying $A$ is also increasing: it suffices to show that $D(k)=\log(C_n(k)/C_{n+1}(k))$ has increasing secant slope from $D(0)=0$.

For two ball laws, the difference of the logarithms is
\[
 D(k)=P(N+1)-P(N+1-k),\qquad P(x)=\log\Gamma(x+1/2)-\log\Gamma(x).
\]
Since $P$ is strictly concave, this expression is strictly convex even when continued by the same formula down to $k=0$. When both equilibrium measures are spherical, differentiating the beta integrals yields, with $b=(n+1)/2-k$,
\[
 D''(k)=\psi'(b)-\psi'(b+1/2)-(n-k)^{-2}>0 .
\]
Indeed, the first difference equals $\int_0^\infty t e^{-bt}/(1+e^{-t/2})\dd t>1/(2b^2)$ by the series above, and $n-k\ge\sqrt2\,b$ since $n\ge3$ and $k\ge0$. In the intermediate range, with a ball on the wall and a free sphere, the common gamma factor cancels and $D''(k)=\psi'(1+k)+\psi'(n+1-k)>0$. At the transition of the wall equilibrium measure $k=N-1>0$, $D'$ jumps upward by $1-2/n$ by the recurrence and duplication formulas. Thus $D$ is convex from $0$ up to the transition of the free equilibrium measure; from there, the continued two-ball expression yields the slope comparison, and the values match at the transition. These arguments also apply when one or both spherical ranges are absent.

As $k\downarrow0$, the scale factor approaches a finite limit. In the ball case, \eqref{eq:meanX} gives $A\le k/C$ for $\beta\ge0$, while in the spherical case $A=k\sqrt v(1-v)/(1+(2k-1)v)\le k$ at the maximizing height; hence $\mathcal T_d(s)\to0$. At the other end, Proposition~\ref{prop:coulomb} yields the limit $d C_0^{-(d-1)/d}>1$, since $C_0=C_0(d)$ satisfies $C_0(2)=2$, $C_0(3)=3\pi/4$, and $C_0(d+2)/C_0(d)=(d+2)/(d+1)$, whence $C_0(d)\le d$. The intermediate value theorem and strict monotonicity yield a unique crossing.

\subsection{Which support occurs at the crossing?}\label{sec:eight}

We now vary the dimension while keeping $\beta$ fixed. The three values $\beta=0,1/2,1$ correspond to a uniform wall ball, the onset of a free sphere, and the onset of a wall sphere. It suffices to determine when the threshold in free-radius units passes $1$ on these three lines.

\begin{lemma}\label{lem:orderdimension}
For fixed $-1/2<\beta\le1$, $\mathcal T_d(d-3-2\beta)$ is strictly increasing with $d$ wherever $d-3-2\beta>-2$.
\end{lemma}
\begin{proof}
Continue the integral formulas to real $N=k+\beta>0$ and let $k$ increase; the proof of the unique simple root in Section~\ref{sec:response} uses only \eqref{eq:ballh} here. Write $a_0=1+\beta$, so that $p_X$ is proportional to $x^\beta/(1+x)^{a_0+k}$. At $v=v_*$, stationarity gives
\[
 2\sqrt v\frac{\dd A}{\dd k}
 =-\operatorname{Cov}(F_v(X),\log(1+X))
 \ \ge -\operatorname{Cov}(F_v(X),X/(1+X)).
\]
Indeed, $\log(1+x)-x/(1+x)$ is increasing, so its covariance with $F_v$ is negative by the same single sign change as in \eqref{eq:orderA}. Differentiating $xp_X(x)$ and integrating by parts using \eqref{eq:balanceX} yields
\[
 -(a_0+k)\operatorname{Cov}(F_v(X),X/(1+X))
 =-\E[X F_v'(X)]=(1+v)\Pr(X<v)>M .
\]
Hence $\dd\log A/\dd k>1/[2(a_0+k)]$.

Along this line, write $D_\beta(k)=\log(C_n(k)/C_{n+1}(k))$, with $n=2(k+\beta)$. By continuation, $D_\beta(0)=0$, and we claim $-D_\beta''(k)\le (a_0+k)^{-2}$. To verify this bound, for $\beta\le1/2$ note that $D_\beta(k)=P(a_0+k)-P(a_0)$, while for $\beta>1/2$ the gamma formula gives
\[
 -D_\beta''(k)=\psi'(k+a_0)-\psi'(k+a_0+\beta)
   +\psi'(k+a_0-1/2)-\psi'(k+1).
\]
In both cases, monotonicity of $\psi'$ and the identity $\psi'(x)-\psi'(x+1)=x^{-2}$ yield the bound. Therefore,
\[
 -\frac{\dd}{\dd k}\frac{D_\beta(k)}{2k}
 \le\frac{1}{2k^2}\int_0^k\frac{u\dd u}{(a_0+u)^2}
 \le\frac{1}{4a_0(a_0+k)},
\]
where the last inequality follows by differentiating $k^2/[2a_0(a_0+k)]$ to majorize the integrand at $u=k$. Since $a_0>1/2$, the increase of $\log A$ dominates this loss.
\end{proof}

For the three values of $\beta$, the adjacent dimensions in Table~\ref{tab:six} therefore decide all dimensions. The following verification relies only on elementary rational bounds.

\begin{table}[ht]
\centering
\caption{Adjacent dimensions at which the wall first has to pass the opposite edge of the free gas. Each row gives strict enclosures $l<t_*<u$ and $a<\mathcal T_d(s)<b$ at $s=d-3-2\beta$.}\label{tab:six}
\begin{tabular}{@{}cccccc@{}}
\toprule
$\beta$ & $d$ & $10^5 l$ & $10^5 u$ & $10^3 a$ & $10^3 b$\\
\midrule
$0$ & 8 & 27068 & 27069 & 945 & 946\\
$0$ & 9 & 25643 & 25644 & 1011 & 1013\\
$1/2$ & 16 & 30762 & 30763 & 998 & 999\\
$1/2$ & 17 & 29863 & 29864 & 1034 & 1035\\
$1$ & 23 & 33098 & 33099 & 979 & 981\\
$1$ & 24 & 32397 & 32398 & 1006 & 1007\\
\bottomrule
\end{tabular}
\end{table}

\begin{proof}[Verification of Table~\ref{tab:six}]
Let $I_b(t)=\int_0^{t^2}x^b(1+x)^{-N}\dd x$, subtracting $1$ from $(1+x)^{-N}$ in the integrand when $b=-1$, and set $M_t=k I_\beta(t)/C$. Then
\[
 H(t^2)/C=t^2(h(t^2)/C-1)-M_t,\qquad
 h(t^2)=
 \begin{cases}
 NC/\beta-k I_{\beta-1}(t),&\beta>0,\\
 k[-2\log t+\psi(1)-\psi(N)-I_{-1}(t)],&\beta=0.
 \end{cases}
\]
The second expression follows by subtracting the integral over $(0,t^2)$ from $B(b,N-b)$ and letting $b\downarrow0$, using $\Gamma(1+b)=b\Gamma(b)$.

Specifically, with $j_0=0$ for $b>-1$ and $j_0=1$ for $b=-1$, we apply
\[
 0\le I_b(t)-\sum_{j=j_0}^{19}
 \frac{(-1)^j(N)_j t^{2(b+j+1)}}{j!\,(b+j+1)}
 \le\frac{(N)_{20}t^{2(b+21)}}{20!\,(b+21)},
\]
which is Taylor's formula with the twentieth derivative bounded by its value at $0$. Using the gamma and digamma recurrences at half-integers, $\psi(1)-\psi(1/2)=2\log2$, and $3.1415926<\pi<3.1415927$, we enclose $\log x$ for $x=t,2$ by the sum of $2y^{2j+1}/(2j+1)$ over $0\le j<24$, where $y=(x-1)/(x+1)$, with error at most $2|y|^{49}/(49(1-y^2))$.

Evaluation at $t=l,u$ in each row gives $H(l^2)/C>2\cdot10^{-6}$ and $H(u^2)/C<-8\cdot10^{-7}$. Finally, with $D=C_n(k)/C_{n+1}(k)$, the same bounds yield
\[
 a^{2k}<D(M_l/u)^{2k}<D(M_u/l)^{2k}<b^{2k},
\]
where $2k$ is an integer. The conclusion follows from \eqref{eq:meanX}, since $M_t$ is increasing in $t$.
\end{proof}

\begin{proof}[Proof of Theorem~\ref{thm:cross}]
Equation~\eqref{eq:orderA} and Section~\ref{sec:ordersphere} establish the strict increase of $A$, while \eqref{eq:freescale} and the endpoint limits yield the unique crossing for $\mathcal T_d$. By Lemma~\ref{lem:orderdimension} and Table~\ref{tab:six}, the threshold at $s=d-3$ exceeds $1$ for all $d\ge 9$, while for $s=d-4$ and $s=d-5$ the corresponding thresholds are $d\ge 17$ and $d\ge 24$. Strict increase in $s$ places $s_*(d)$ between the indicated lines, with any line at or below $s=-2$ giving an automatic lower bound. Reading the wall and free equilibrium laws from \eqref{eq:walllaw} in dimensions $d-1$ and $d$ yields the four cases.
\end{proof}

\section{High-dimensional endpoint asymptotics}\label{app:asym}

The natural height scale is dictated by the factor $(1+z^2)^{-(n-4)/2}$ in \eqref{eq:endpoint}, which varies by order $1$ when $nz^2$ is of order $1$. To expand the maximum on this scale, we must also rule out maximizing heights that escape it.

\begin{proof}[Proof of Proposition~\ref{prop:asym}]
In \eqref{eq:endpoint}, set $z=x/\sqrt n$ and $s=n-4$. Then $A/\sqrt n=\sup_{x>0}H_n(x)$, where
\[
 H_n(x)=\frac{\dfrac n{n-4}[1-(1+x^2/n)^{-(n-4)/2}]-x^2/n}{2x}.
\]
On every fixed compact subinterval of $(0,\infty)$, uniformly together with its first two derivatives,
\begin{align*}
 H_n(x)&=H(x)+n^{-1}J(x)+O(n^{-2}),\\
 H(x)&=\frac{1-e^{-x^2/2}}{2x},\\
 J(x)&=\frac{4(1-e^{-x^2/2})-e^{-x^2/2}(2x^2+x^4/4)-x^2}{2x}.
\end{align*}
To localize the maximizers, note that for $n\ge8$ the elementary bound $1-(1+u)^{-q}\le qu$ yields $H_n(x)\le x/4$, while clearly $H_n(x)\le1/x$. Evaluating at a fixed positive point gives a uniform positive lower bound for the supremum for all sufficiently large $n$, so every maximizer lies in a fixed compact subinterval of $(0,\infty)$. Existence also follows from $H_n(x)\to-\infty$ as $x\to\infty$.

The equation $H'(x)=0$ reduces to $e^{x^2/2}=1+x^2$. Strict convexity of $e^{v/2}-1-v$ yields a unique positive root $v$, in addition to the trivial root $v=0$. The corresponding point $x_*=\sqrt v$ is the unique strict global maximum, with $H''(x_*)<0$. Compactness and uniform convergence localize every maximizer near $x_*$, and the uniform $C^2$ expansion then yields a unique maximizer $x_n=x_*+O(n^{-1})$ satisfying
\[
 \sup H_n=H(x_*)+n^{-1}J(x_*)+O(n^{-2}).
\]
Using $e^{-v/2}=1/(1+v)$ yields $H(x_*)=c_0$ and $J(x_*)=c_0(1-5v/4)$. Scaling back gives~\eqref{eq:asym}.
\end{proof}

\Needspace{16\baselineskip}
\section*{Acknowledgments}
We acknowledge GeWu SciLab for providing the collaborative research environment in which this project was developed.

\section*{Statements and Declarations}
\noindent\textbf{Funding.} This work received no specific funding.

\noindent\textbf{Competing interests.} The authors declare no financial or non-financial interests relevant to this work.

\noindent\textbf{Data availability.} All proofs and the bounds used in Table~\ref{tab:six} are given in the article. Fig.~\ref{fig:release} is a schematic drawn with TikZ. Figs.~\ref{fig:columns}--\ref{fig:dimensions} were generated from the formulas in the text using Matplotlib 3.11.2. No external data were used.

\section*{Disclosure of automated assistance}
OpenAI GPT-6 Astra, OpenAI GPT-6.1 Sol, OpenAI GPT-6.3 Astra, Anthropic Claude Fable 5.1, Anthropic Claude Opus 5.5, Google Gemini 4 Carbon, and Grok 4.7 were used to develop and verify the variational arguments, pressure formulas, first-contact asymptotics, threshold comparisons, and detachment laws, to confirm identities and examples symbolically and numerically, to survey the literature, and to draft, revise, and typeset the manuscript and prepare the figures.
\bibliographystyle{amsplain-fullnames}
\bibliography{references}

@article{FrankMatzke,
 author={Frank, Rupert L. and Matzke, Ryan W.},
 title={Minimizers for an aggregation model with attractive--repulsive interaction},
 journal={Arch. Ration. Mech. Anal.}, volume={249},
 number={2}, pages={Article 15}, year={2025}, doi={10.1007/s00205-025-02084-1},
 note={\url{https://doi.org/10.1007/s00205-025-02084-1}, \href{https://arxiv.org/abs/2307.13769v3}{arXiv:2307.13769v3}}
}

@article{Sphere,
 author={Chafa{\"i}, Djalil and Matzke, Ryan W. and Saff, Edward B. and Vu, Minh Quan H. and Womersley, Robert S.},
 title={{Riesz} energy with a radial external field: When is the equilibrium support a sphere?},
 journal={Potential Anal.}, volume={63}, number={2}, pages={705--738}, year={2025},
 doi={10.1007/s11118-024-10186-w},
 note={\url{https://doi.org/10.1007/s11118-024-10186-w}}
}

@article{BFMS,
 author={Byun, Sung-Soo and Forrester, Peter J. and Majumdar, Satya N. and Schehr, Gr{\'e}gory},
 title={Equilibrium measures for higher dimensional rotationally symmetric {Riesz} gases},
 journal={J. Math. Anal. Appl.},
 volume={563}, number={2}, pages={130813}, year={2026},
 doi={10.1016/j.jmaa.2026.130813},
 note={\url{https://doi.org/10.1016/j.jmaa.2026.130813}, \href{https://arxiv.org/abs/2602.03047v1}{arXiv:2602.03047v1}}
}

@incollection{Segura,
 author={Segura, Javier},
 title={On bounds for ratios of contiguous hypergeometric functions},
 booktitle={Classical Hypergeometric Functions and Generalizations},
 series={Contemporary Mathematics}, volume={818},
 publisher={American Mathematical Society}, year={2025}, doi={10.1090/conm/818/16368},
 note={pp.~71--93, \url{https://doi.org/10.1090/conm/818/16368}}
}

@book{DLMF,
 editor={Olver, Frank W. J. and Lozier, Daniel W. and Boisvert, Ronald F. and Clark, Charles W.},
 title={{NIST} Handbook of Mathematical Functions},
 publisher={Cambridge University Press}, year={2010},
 note={Online companion: Digital Library of Mathematical Functions, \url{https://dlmf.nist.gov/}},
 url={https://dlmf.nist.gov/}}

@article{RieszBall,
 author={Chafa{\"i}, Djalil and Saff, Edward B. and Womersley, Robert S.},
 title={On the solution of a {Riesz} equilibrium problem and integral identities for special functions},
 journal={J. Math. Anal. Appl.}, volume={515}, number={1}, pages={126367}, year={2022},
 doi={10.1016/j.jmaa.2022.126367},
 note={\url{https://doi.org/10.1016/j.jmaa.2022.126367}, \href{https://arxiv.org/abs/2108.00534v6}{arXiv:2108.00534v6}}
}

@article{CSWthreshold,
 author={Chafa{\"i}, Djalil and Saff, Edward B. and Womersley, Robert S.},
 title={Threshold condensation to singular support for a {Riesz} equilibrium problem},
 journal={Anal. Math. Phys.}, volume={13}, number={1}, pages={Article 19}, year={2023},
 doi={10.1007/s13324-023-00779-w},
 note={\url{https://doi.org/10.1007/s13324-023-00779-w}}
}

@article{CarrilloShu,
 author={Carrillo, Jos{\'e} A. and Shu, Ruiwen},
 title={From radial symmetry to fractal behavior of aggregation equilibria for repulsive--attractive potentials},
 journal={Calc. Var. Partial Differential Equations}, volume={62}, number={1}, pages={Article 28}, year={2023},
 doi={10.1007/s00526-022-02368-4},
 note={\url{https://doi.org/10.1007/s00526-022-02368-4}, \href{https://arxiv.org/abs/2107.05079v2}{arXiv:2107.05079v2}}
}

@article{ASZ,
 author={Armstrong, Scott N. and Serfaty, Sylvia and Zeitouni, Ofer},
 title={Remarks on a constrained optimization problem for the {Ginibre} ensemble},
 journal={Potential Anal.}, volume={41}, number={3}, pages={945--958}, year={2014},
 doi={10.1007/s11118-014-9402-0},
 note={\url{https://doi.org/10.1007/s11118-014-9402-0}, \href{https://arxiv.org/abs/1304.1964v1}{arXiv:1304.1964v1}}
}

@article{Lewin,
 author={Lewin, Mathieu},
 title={{Coulomb} and {Riesz} gases: The known and the unknown},
 journal={J. Math. Phys.}, volume={63}, number={6}, pages={061101}, year={2022},
 doi={10.1063/5.0086835},
 note={\url{https://doi.org/10.1063/5.0086835}}
}

@article{MajumdarSchehr,
 author={Majumdar, Satya N. and Schehr, Gr{\'e}gory},
 title={Top eigenvalue of a random matrix: large deviations and third order phase transition},
 journal={J. Stat. Mech. Theory Exp.}, volume={2014}, number={1}, pages={P01012}, year={2014},
 doi={10.1088/1742-5468/2014/01/P01012},
 note={\url{https://doi.org/10.1088/1742-5468/2014/01/P01012}}
}

@article{CFLV,
 author={Cunden, Fabio Deelan and Facchi, Paolo and Ligab{\`o}, Marilena and Vivo, Pierpaolo},
 title={Universality of the third-order phase transition in the constrained {Coulomb} gas},
 journal={J. Stat. Mech. Theory Exp.}, volume={2017}, number={5}, pages={053303}, year={2017},
 doi={10.1088/1742-5468/aa690c},
 note={\url{https://doi.org/10.1088/1742-5468/aa690c}}
}

@article{KKKMMS,
 author={Kethepalli, Jitendra and Kulkarni, Manas and Kundu, Anupam and Majumdar, Satya N. and Mukamel, David and Schehr, Gr{\'e}gory},
 title={Harmonically confined long-ranged interacting gas in the presence of a hard wall},
 journal={J. Stat. Mech. Theory Exp.}, volume={2021}, number={10}, pages={103209}, year={2021},
 doi={10.1088/1742-5468/ac2896},
 note={\url{https://doi.org/10.1088/1742-5468/ac2896}, \href{https://arxiv.org/abs/2107.00524v1}{arXiv:2107.00524v1}}
}

@misc{Coulomb,
 author={Frank, Rupert L. and Ivanisvili, Paata and Torres-Latorre, Clara},
 title={Minimizers for {Coulomb} gases constrained to a halfspace},
 year={2026}, note={Preprint, \href{https://arxiv.org/abs/2606.20484v2}{arXiv:2606.20484v2}, \url{https://doi.org/10.48550/arXiv.2606.20484}},
 url={https://doi.org/10.48550/arXiv.2606.20484}}

@misc{ByunLeeYoo,
 author={Byun, Sung-Soo and Lee, Yong-Woo and Yoo, Eui},
 title={Confinement transitions in half-space constrained {Riesz} gases},
 year={2026}, note={Accepted manuscript, \href{https://arxiv.org/abs/2608.11813v2}{arXiv:2608.11813v2}, \url{https://doi.org/10.48550/arXiv.2608.11813}},
 url={https://doi.org/10.48550/arXiv.2608.11813}}

@article{BCLR,
 author={Balagu{\'e}, D. and Carrillo, J. A. and Laurent, T. and Raoul, G.},
 title={Dimensionality of local minimizers of the interaction energy},
 journal={Arch. Ration. Mech. Anal.},
 volume={209},
 number={3},
 pages={1055--1088},
 year={2013},
 doi={10.1007/s00205-013-0644-6},
 note={\url{https://doi.org/10.1007/s00205-013-0644-6}, \href{https://arxiv.org/abs/1210.6795v1}{arXiv:1210.6795v1}}
}

@article{BIK,
 author={Biler, Piotr and Imbert, Cyril and Karch, Grzegorz},
 title={The nonlocal porous medium equation: {Barenblatt} profiles and other weak solutions},
 journal={Arch. Ration. Mech. Anal.},
 volume={215},
 number={2},
 pages={497--529},
 year={2015},
 doi={10.1007/s00205-014-0786-1},
 note={\url{https://doi.org/10.1007/s00205-014-0786-1}, \href{https://arxiv.org/abs/1302.7219v1}{arXiv:1302.7219v1}}
}

@article{CarrilloHuang,
 author={Carrillo, Jos{\'e} A. and Huang, Yanghong},
 title={Explicit equilibrium solutions for the aggregation equation with power-law potentials},
 journal={Kinet. Relat. Models},
 volume={10},
 number={1},
 pages={171--192},
 year={2017},
 doi={10.3934/krm.2017007},
 note={\url{https://doi.org/10.3934/krm.2017007}}
}

@article{CFLVpressure,
 author={Cunden, Fabio Deelan and Facchi, Paolo and Ligab{\`o}, Marilena and Vivo, Pierpaolo},
 title={Third-order phase transition: random matrices and screened {Coulomb} gas with hard walls},
 journal={J. Stat. Phys.},
 volume={175},
 number={6},
 pages={1262--1297},
 year={2019},
 doi={10.1007/s10955-019-02281-9},
 note={\url{https://doi.org/10.1007/s10955-019-02281-9}, \href{https://arxiv.org/abs/1810.12593v4}{arXiv:1810.12593v4}}
}

@article{Eynard,
 author={Eynard, B.},
 title={Universal distribution of random matrix eigenvalues near the `birth of a cut' transition},
 journal={J. Stat. Mech. Theory Exp.},
 volume={2006},
 number={7},
 pages={P07005},
 year={2006},
 doi={10.1088/1742-5468/2006/07/P07005},
 note={\url{https://doi.org/10.1088/1742-5468/2006/07/P07005}, \href{https://arxiv.org/abs/math-ph/0605064v1}{arXiv:math-ph/0605064v1}}
}

@article{MOR,
 author={Mart{\'i}nez-Finkelshtein, A. and Orive, R. and Rakhmanov, E. A.},
 title={Phase transitions and equilibrium measures in random matrix models},
 journal={Commun. Math. Phys.},
 volume={333},
 number={3},
 pages={1109--1173},
 year={2015},
 doi={10.1007/s00220-014-2261-0},
 note={\url{https://doi.org/10.1007/s00220-014-2261-0}, \href{https://arxiv.org/abs/1302.3647v3}{arXiv:1302.3647v3}}
}

@misc{ByunGinibre,
 author={Byun, Sung-Soo},
 title={What is the probability that all eigenvalues of a {Ginibre} matrix lie in a half-plane, and how are they distributed?},
 year={2026}, note={Preprint, \href{https://arxiv.org/abs/2612.26139v1}{arXiv:2612.26139v1}, \url{https://doi.org/10.48550/arXiv.2612.26139}},
 url={https://doi.org/10.48550/arXiv.2612.26139}
}

@article{Riesz,
 author={Riesz, Marcel},
 title={Int{\'e}grales de {Riemann}--{Liouville} et potentiels},
 journal={Acta Sci. Math. (Szeged)}, volume={9}, pages={1--42}, year={1938},
 note={\url{https://acta.bibl.u-szeged.hu/13487/1/math_009_001-042.pdf}}
}

@article{DOSWplane,
 author={Dragnev, P. D. and Orive, R. and Saff, E. B. and Wielonsky, F.},
 title={{Riesz} energy problems with external fields and related theory},
 journal={Constr. Approx.}, volume={57}, number={1}, pages={1--43}, year={2023},
 doi={10.1007/s00365-022-09588-z},
 note={\url{https://doi.org/10.1007/s00365-022-09588-z}, \href{https://arxiv.org/abs/2104.03733v3}{arXiv:2104.03733v3}}
}

@article{DOSWball,
 author={Dragnev, P. D. and Orive, R. and Saff, E. B. and Wielonsky, F.},
 title={{Riesz} equilibrium on a ball in the external field of a point charge},
 journal={Constr. Approx.}, volume={63}, number={2}, pages={337--368}, year={2026},
 doi={10.1007/s00365-025-09721-8},
 note={\url{https://doi.org/10.1007/s00365-025-09721-8}, \href{https://arxiv.org/abs/2501.01208v1}{arXiv:2501.01208v1}}
}

@article{Dean,
 author={Dean, David S. and Majumdar, Satya N.},
 title={Large deviations of extreme eigenvalues of random matrices},
 journal={Phys. Rev. Lett.}, volume={97}, number={16}, pages={160201}, year={2006},
 doi={10.1103/PhysRevLett.97.160201},
 note={\url{https://doi.org/10.1103/PhysRevLett.97.160201}}
}

@article{KEdge,
 author={Kethepalli, Jitendra and Kulkarni, Manas and Kundu, Anupam and Majumdar, Satya N. and Mukamel, David and Schehr, Gr{\'e}gory},
 title={Edge fluctuations and third-order phase transition in harmonically confined long-range systems},
 journal={J. Stat. Mech. Theory Exp.}, volume={2022}, number={3}, pages={033203}, year={2022},
 doi={10.1088/1742-5468/ac52b2},
 note={\url{https://doi.org/10.1088/1742-5468/ac52b2}, \href{https://arxiv.org/abs/2112.00700v1}{arXiv:2112.00700v1}}
}

@article{DiFr,
 author={{Di Fratta}, Giovanni},
 title={The {Newtonian} potential and the demagnetizing factors of the general ellipsoid},
 journal={Proc. R. Soc. A}, volume={472}, number={2190}, pages={20160197}, year={2016},
 doi={10.1098/rspa.2016.0197},
 note={\url{https://doi.org/10.1098/rspa.2016.0197}, \href{https://arxiv.org/abs/1505.04970v2}{arXiv:1505.04970v2}}
}

@article{Frank1,
 author={Frank, Rupert L.},
 title={Minimizers for a one-dimensional interaction energy},
 journal={Nonlinear Anal.}, volume={216}, pages={112691}, year={2022},
 doi={10.1016/j.na.2021.112691},
 note={\url{https://doi.org/10.1016/j.na.2021.112691}, \href{https://arxiv.org/abs/2109.08929v1}{arXiv:2109.08929v1}}
}

@article{Dhar,
 author={Dhar, Abhishek and Kundu, Anupam and Majumdar, Satya N. and Sabhapandit, Sanjib and Schehr, Gr{\'e}gory},
 title={Exact extremal statistics in the classical {1D} {Coulomb} gas},
 journal={Phys. Rev. Lett.}, volume={119}, number={6}, pages={060601}, year={2017},
 doi={10.1103/PhysRevLett.119.060601},
 note={\url{https://doi.org/10.1103/PhysRevLett.119.060601}, \href{https://arxiv.org/abs/1704.08973v1}{arXiv:1704.08973v1}}
}

@article{Dyda,
 author={Dyda, Bart{\l}omiej},
 title={Fractional calculus for power functions and eigenvalues of the fractional {Laplacian}},
 journal={Fract. Calc. Appl. Anal.}, volume={15}, number={4}, pages={536--555}, year={2012},
 doi={10.2478/s13540-012-0038-8},
 note={\url{https://doi.org/10.2478/s13540-012-0038-8}, \href{https://arxiv.org/abs/1103.3387v2}{arXiv:1103.3387v2}}
}

@article{BL,
 author={Bertola, M. and Lee, S. Y.},
 title={First colonization of a spectral outpost in random matrix theory},
 journal={Constr. Approx.}, volume={30}, number={2}, pages={225--263}, year={2009},
 doi={10.1007/s00365-008-9026-y},
 note={\url{https://doi.org/10.1007/s00365-008-9026-y}}
}

@article{Claeys,
 author={Claeys, Tom},
 title={Birth of a cut in unitary random matrix ensembles},
 journal={Int. Math. Res. Not.}, volume={2008}, pages={rnm166}, year={2008},
 doi={10.1093/imrn/rnm166},
 note={\url{https://doi.org/10.1093/imrn/rnm166}}
}

@article{MoBirth,
 author={Mo, M. Y.},
 title={The {Riemann}--{Hilbert} approach to double scaling limit of random matrix eigenvalues near the {``birth of a cut''} transition},
 journal={Int. Math. Res. Not.}, volume={2008}, pages={rnn042}, year={2008},
 doi={10.1093/imrn/rnn042},
 note={\url{https://doi.org/10.1093/imrn/rnn042}}
}

@misc{Charlier,
 author={Charlier, Christophe},
 title={Hole probabilities and balayage of measures for planar {Coulomb} gases},
 year={2026}, note={Preprint, \href{https://arxiv.org/abs/2311.15285v3}{arXiv:2311.15285v3}, \url{https://doi.org/10.48550/arXiv.2311.15285}},
 url={https://doi.org/10.48550/arXiv.2311.15285}
}

@article{CFplate,
 author={Caffarelli, Luis A. and Friedman, Avner},
 title={The obstacle problem for the biharmonic operator},
 journal={Ann. Scuola Norm. Sup. Pisa Cl. Sci. (4)}, volume={6}, number={1}, pages={151--184}, year={1979},
 note={\url{https://www.numdam.org/item/ASNSP_1979_4_6_1_151_0/}}
}

@article{DFW,
 author={Djitte, Sidy Moctar and Fall, Mouhamed Moustapha and Weth, Tobias},
 title={A fractional {Hadamard} formula and applications},
 journal={Calc. Var. Partial Differential Equations}, volume={60}, number={6}, pages={231}, year={2021},
 doi={10.1007/s00526-021-02094-3},
 note={\url{https://doi.org/10.1007/s00526-021-02094-3}, \href{https://arxiv.org/abs/2002.07719v2}{arXiv:2002.07719v2}}
}

@article{Zhang,
 author={Zhang, Lu},
 title={The {Hadamard} variational formula for {Riesz} capacity and its applications},
 journal={Studia Math.}, volume={284}, number={3}, pages={201--227}, year={2025},
 doi={10.4064/sm240409-18-6},
 note={\url{https://doi.org/10.4064/sm240409-18-6}, \href{https://arxiv.org/abs/2404.04060v1}{arXiv:2404.04060v1}}
}

@article{Kwa,
 author={Kwa{\'s}nicki, Mateusz},
 title={Ten equivalent definitions of the fractional {Laplace} operator},
 journal={Fract. Calc. Appl. Anal.}, volume={20}, number={1}, pages={7--51}, year={2017},
 doi={10.1515/fca-2017-0002},
 note={\url{https://doi.org/10.1515/fca-2017-0002}, \href{https://arxiv.org/abs/1507.07356v2}{arXiv:1507.07356v2}}
}

@article{ROS,
 author={Ros-Oton, Xavier and Serra, Joaquim},
 title={The {Pohozaev} identity for the fractional {Laplacian}},
 journal={Arch. Ration. Mech. Anal.}, volume={213}, number={2}, pages={587--628}, year={2014},
 doi={10.1007/s00205-014-0740-2},
 note={\url{https://doi.org/10.1007/s00205-014-0740-2}, \href{https://arxiv.org/abs/1207.5986v2}{arXiv:1207.5986v2}}
}

@article{MNR,
 author={Muratov, Cyrill B. and Novaga, Matteo and Ruffini, Berardo},
 title={Conducting flat drops in a confining potential},
 journal={Arch. Ration. Mech. Anal.}, volume={243}, number={3}, pages={1773--1810}, year={2022},
 doi={10.1007/s00205-021-01738-0},
 note={\url{https://doi.org/10.1007/s00205-021-01738-0}, \href{https://arxiv.org/abs/2006.02839v1}{arXiv:2006.02839v1}}
}

@book{SerfatyBook,
 author={Serfaty, Sylvia},
 title={Lectures on {Coulomb} and {Riesz} Gases},
 series={American Mathematical Society Colloquium Publications},
 volume={70},
 publisher={American Mathematical Society},
 year={2026},
 doi={10.1090/coll/070},
 note={\url{https://doi.org/10.1090/coll/070}, \href{https://arxiv.org/abs/2407.21194v1}{arXiv:2407.21194v1}}
}

@article{CGZ,
 author={Chafa{\"i}, Djalil and Gozlan, Nathael and Zitt, Pierre-Andr{\'e}},
 title={First-order global asymptotics for confined particles with singular pair repulsion},
 journal={Ann. Appl. Probab.},
 volume={24},
 number={6},
 pages={2371--2413},
 year={2014},
 doi={10.1214/13-AAP980},
 note={\url{https://doi.org/10.1214/13-AAP980}, \href{https://arxiv.org/abs/1304.7569v4}{arXiv:1304.7569v4}}
}

@article{LebleSerfaty,
 author={Lebl{\'e}, Thomas and Serfaty, Sylvia},
 title={Large deviation principle for empirical fields of {Log} and {Riesz} gases},
 journal={Invent. Math.},
 volume={210},
 number={3},
 pages={645--757},
 year={2017},
 doi={10.1007/s00222-017-0738-0},
 note={\url{https://doi.org/10.1007/s00222-017-0738-0}, \href{https://arxiv.org/abs/1502.02970v3}{arXiv:1502.02970v3}}
}

@book{BHS,
 author={Borodachov, Sergiy V. and Hardin, Douglas P. and Saff, Edward B.},
 title={Discrete Energy on Rectifiable Sets},
 series={Springer Monographs in Mathematics},
 publisher={Springer},
 year={2019},
 doi={10.1007/978-0-387-84808-2},
 note={\url{https://doi.org/10.1007/978-0-387-84808-2}}
}

@book{Landkof,
 author={Landkof, N. S.},
 title={Foundations of Modern Potential Theory},
 series={Die Grundlehren der mathematischen Wissenschaften},
 volume={180},
 publisher={Springer-Verlag},
 year={1972},
 doi={10.1007/978-3-642-65183-0},
 note={\url{https://doi.org/10.1007/978-3-642-65183-0}}
}

@article{Agarwal,
 author={Agarwal, S. and Dhar, A. and Kulkarni, M. and Kundu, A. and Majumdar, S. N. and Mukamel, D. and Schehr, G.},
 title={Harmonically Confined Particles with Long-Range Repulsive Interactions},
 journal={Phys. Rev. Lett.},
 volume={123},
 number={10},
 pages={100603},
 year={2019},
 doi={10.1103/PhysRevLett.123.100603},
 note={\url{https://doi.org/10.1103/PhysRevLett.123.100603}}
}

@article{CSS,
 author={Caffarelli, Luis A. and Salsa, Sandro and Silvestre, Luis},
 title={Regularity estimates for the solution and the free boundary of the obstacle problem for the fractional {Laplacian}},
 journal={Invent. Math.},
 volume={171},
 number={2},
 pages={425--461},
 year={2008},
 doi={10.1007/s00222-007-0086-6},
 note={\url{https://doi.org/10.1007/s00222-007-0086-6}, \href{https://arxiv.org/abs/math/0702392v1}{arXiv:math/0702392v1}}
}

@article{ROSDirichlet,
 author={Ros-Oton, Xavier and Serra, Joaquim},
 title={The {Dirichlet} problem for the fractional {Laplacian}: Regularity up to the boundary},
 journal={J. Math. Pures Appl.},
 volume={101},
 number={3},
 pages={275--302},
 year={2014},
 doi={10.1016/j.matpur.2013.06.003},
 note={\url{https://doi.org/10.1016/j.matpur.2013.06.003}, \href{https://arxiv.org/abs/1207.5985v1}{arXiv:1207.5985v1}}
}

@article{Martin,
 author={Martin, Ph. A.},
 title={Sum rules in charged fluids},
 journal={Rev. Mod. Phys.},
 volume={60},
 number={4},
 pages={1075--1127},
 year={1988},
 doi={10.1103/RevModPhys.60.1075},
 note={\url{https://doi.org/10.1103/RevModPhys.60.1075}}
}
\end{document}